\documentclass[12pt, a4paper, reqno]{article}
\usepackage{amsmath, amssymb, amsthm}
\usepackage[margin=0.8in]{geometry}

\usepackage{nomencl}
\makenomenclature 

\usepackage{longtable}
\usepackage{float}
\restylefloat{table}
\usepackage[edges]{forest} 
\usepackage{mathtools}
\usepackage{booktabs}
\usepackage{marginnote}
\usepackage{tikz}
\usepackage{forest}
\usetikzlibrary{trees}
\usepackage{subcaption}  
\usepackage{wrapfig}
\usepackage{lscape}
\usepackage{rotating}

\usepackage{authblk}

\definecolor{darkmagenta}{rgb}{0.65,0.15,0}

\usepackage[dvipsnames]{xcolor}
\usepackage[colorlinks, breaklinks]{hyperref}
\hypersetup{
	linkcolor=darkmagenta,
	citecolor=darkmagenta,
	filecolor=black,
	urlcolor=blue}
\usepackage{colortbl}
\usepackage{multicol}
\usepackage{algorithm}
\usepackage{algpseudocode}
\usepackage[most]{tcolorbox}
\usepackage{supertabular}

\usepackage{tikz}
\usetikzlibrary{positioning,arrows.meta,shapes,calc}

\newtcolorbox[auto counter]{breakablealgo}[2][]{
	breakable,
	title={Algorithm \thetcbcounter: #2},
	colback=gray!5,
	colframe=black!95,
	fonttitle=\bfseries,
	arc=0pt,
	outer arc=0pt,
	#1
}
\usepackage{longtable}
\usepackage{booktabs}
\usepackage{changepage}
\definecolor{structcolor}{RGB}{46,204,113}
\definecolor{prodcolor}{RGB}{52,152,219}
\definecolor{memorycolor}{RGB}{155,89,182}

\definecolor{lightgray}{RGB}{230, 230, 230}
\definecolor{lightcyan}{RGB}{200, 230, 230}
\definecolor{lightpink}{RGB}{240, 200, 210}
\definecolor{lightpurple}{RGB}{210, 190, 210}
\definecolor{lightorange}{RGB}{250, 220, 200}
\definecolor{lightblue}{RGB}{190, 210, 230}
\definecolor{lightyellow}{RGB}{250, 245, 200}
\definecolor{lightgreen}{RGB}{200, 230, 200}
\definecolor{newgreen}{RGB}{50, 150, 50}

\usepackage[normalem]{ulem}
\definecolor{cvert}{RGB}{0,130,60}
\definecolor{cbleu}{RGB}{30,90,200}
\definecolor{cgris}{RGB}{150,150,150}
\definecolor{corange}{RGB}{215,110,0}
\definecolor{cviolet}{RGB}{130,50,170}
\definecolor{crouge}{RGB}{200,0,0}

\usepackage{cleveref}

\crefname{definition}{Definition}{Definitions}
\crefname{notation}{Notation}{Notations}
\crefname{example}{Example}{Examples}
\crefname{proposition}{Proposition}{Propositions}
\crefname{lemma}{Lemma}{Lemmas}
\crefname{remark}{Remark}{Remarks}
\crefname{corollary}{Corollary}{Corollaries}
\crefname{question}{Question}{Questions}
\crefname{any}{Paragraph}{Paragraphs}
\Crefname{any}{Paragraph}{Paragraphs}
\DeclareMathOperator{\ord}{ord}

\DeclareMathOperator{\supp}{supp}
\DeclareMathOperator{\den}{den}
\newcommand{\kro}[2]{\left(\frac{#1}{#2}\right)}
\newcommand{\Hup}{\mathbb{H}}
\newcommand{\vf}{v_\eta}

\definecolor{lightbrown}{RGB}{220, 200, 180}
\definecolor{lightlavender}{RGB}{220, 200, 240}

\theoremstyle{definition}

\newtheorem{theorem}{Theorem}[section]

\newtheorem{definition}[theorem]{Definition}
\newtheorem{notation}[theorem]{Notation}
\newtheorem{example}[theorem]{Example}
\newtheorem{proposition}[theorem]{Proposition}
\newtheorem{lemma}[theorem]{Lemma}
\newtheorem{remark}[theorem]{Remark}
\newtheorem{corollary}[theorem]{Corollary}

\newtheorem{any}[theorem]{}

\usepackage{cleveref}

\numberwithin{equation}{section}

\usepackage[all]{xy}
\usepackage{listings}

\definecolor{codegreen}{rgb}{0,0.6,0}
\definecolor{codegray}{rgb}{0.5,0.5,0.5}
\definecolor{codepurple}{rgb}{0.58,0,0.82}
\definecolor{backcolour}{rgb}{0.95,0.95,0.92}

\lstdefinestyle{mystyle}{
	backgroundcolor=\color{yellow!10},   
	commentstyle=\color{codegreen},
	keywordstyle=\color{magenta},
	numberstyle=\tiny\color{codegray},
	stringstyle=\color{codepurple},
	basicstyle=\ttfamily\bfseries\footnotesize,
	breakatwhitespace=false,         
	breaklines=true,                 
	captionpos=b,                    
	keepspaces=true,                 
	numbers=left,                    
	numbersep=5pt,                  
	showspaces=false,                
	showstringspaces=false,
	showtabs=false,                  
	tabsize=2,
	frame = single
}

\lstdefinestyle{mystyle1}{
	backgroundcolor=\color{nord6},
	basicstyle=\ttfamily\footnotesize\color{nord1},
	commentstyle=\color{nord14},
	keywordstyle=\color{nord9},
	stringstyle=\color{nord11},
	numberstyle=\color{nord15},
	showstringspaces=false,
	breaklines=true,
	frame=single,
	rulecolor=\color{nord3},
	frameround=tttt,
	framesep=3pt,
	xleftmargin=3pt,
	xrightmargin=3pt,
	numbers=left,
	numberstyle=\tiny\color{nord3},
	stepnumber=1,
	numbersep=10pt,
	tabsize=2,
	captionpos=b,
	escapeinside={(*@}{@*)},
	aboveskip=10pt,
	belowskip=10pt,
}

\DeclareMathOperator{\lcm}{\mathrm{lcm}}

\DeclareMathOperator{\I}{\mathrm{i}}
\DeclareMathOperator{\SL}{\mathrm{SL}}

\DeclareMathOperator{\Z}{\mathbb{Z}}
\DeclareMathOperator{\C}{\mathbb{C}}

\DeclareMathOperator{\uhp}{\mathbb{H}}
\DeclareMathOperator{\N}{\mathbb{N}}

\def\slz{\SL_2(\mathbb{Z})}

\title{\Huge Machine learning holomorphic modular forms via eta products}

\author[1]{Bastien Duboeuf\footnote{$\texttt{bastien.duboeuf@aei.mpg.de}$}}
\author[1,2]{Abhiram Kidambi\footnote{$\texttt{mkabhiram@duck.com}$}}
\author[2]{Axel Kleinschmidt\footnote{$\texttt{axel.kleinschmidt@aei.mpg.de}$}}

\affil[1]{Max Planck Institute for Gravitational Physics, Am M\"uhlenberg 1, 14476 Potsdam, Germany}
\affil[2]{Max Planck Institute for Mathematics in the Sciences, Inselstrasse 22, 04103 Leipzig, Germany}

\date{}
\definecolor{revred}{RGB}{200,0,0}

\begin{document}
	\maketitle
	\begin{abstract}
		
		We address the question of whether machines can learn to reconstruct holomorphic modular forms from a finite set of sequential Fourier coefficients. 
		Under the assumption of modularity, we show that a transformer architecture that we trained on a suitable dataset can reliably reproduce and predict eta products and sums of eta products. We discuss applications and extensions of our methods. We also provide explanations of classical arguments and algorithms for how one can do this exactly in simple cases, although the applicability of this method is soon overtaken by ML methods.
		
	\end{abstract}
	\newpage
	\tableofcontents

	\section{Introduction}
	\label{sec:intro}
	\begin{any}
		An important question in analysis with several important (real world) applications is to reconstruct a function $f$ \emph{in closed form from} a finite amount of information about said function, while assuming very little about the function $f$. 
		The finite amount of data pertaining to $f$ can be its (special) values, or moments, or series (Taylor, Fourier) coefficients.    
	\end{any}
	\begin{any}
		However, this is a difficult task and this question cannot have a complete answer, in general. For example, even if we restrict ourselves to entire functions, we still have an infinite number of functions that can interpolate between these ``data points". Unless one specifies or assumes more information about $f$, this is largely an impractical task. Interpolation of a function from its values by various methods can be a useful tool for practical purposes but does not guarantee an exact expression for $f$.
	\end{any}
	\begin{any}
		One such additional and important piece of information can be the knowledge of the \emph{function space} that $f$ belongs to. It turns out that in many problems one has some insight into this constraint based on the problem at hand. With a few assumptions made, one may then begin to tackle the problem. In certain simple cases, this can be done analytically. However, we are here interested in whether we can train machines to do this.   
	\end{any}
	
	\begin{any}[Choice of function space of $f$]
		{As a well-defined set-up, we assume that the} function $f$ belongs to the vector space of \emph{classical holomorphic modular forms} on some congruence subgroup of $\slz$.
		Modular forms are highly symmetric functions and are a vital corner-stone in several areas of mathematics with applications in physics.
		A function $f: \mathbb{H} \rightarrow \C$ is a holomorphic modular form for a congruence subgroup $\Gamma$ of $\slz$ if $f$ is holomorphic on $\mathbb{H}$ including its cusps and
		\begin{align}
			f(\gamma z) =  f\left( \frac{az+b}{cz+d}\right) = v_f(\gamma) (c z+d)^k f(z), 
			\quad\quad \gamma = \begin{pmatrix}a&b\\c&d\end{pmatrix} \in \ \Gamma\, ,
		\end{align}
		for some \emph{multiplier system} $v_f : \Gamma \to \mathbb{C}^\times$ and \emph{weight} $k$, and satisfies criteria on analytic properties of $f$ at \emph{cusps} that govern holomorphicity. When $k\in \mathbb{Z}$, the factor $(cz + d)^k$ is a cocycle so the multiplier $v_f$ is a homomorphism meaning it is a character for $\Gamma$.		 
	\end{any}
	
	\begin{any}
		All modular forms admit a Fourier expansion (up to a constant factor from the multiplier system) since they are periodic in the complex variable $z$ under $T^N: z\mapsto z+ N$ for some positive  integer~$N$.\footnote{In fact, modular forms can be viewed as  generalizations of trigonometric functions (functions that are periodic with period $2\pi$) to functions that are periodic with respect to the ratios of periods of elliptic curves. They are closely related to the theory of elliptic functions.} The space of all holomorphic modular forms on any congruence subgroup is graded by weight, with finite-dimensional graded vector subspaces which are expressible in terms of a well-defined basis of modular forms in that vector subspace. Therefore, to begin discerning a closed form expression for $f$ amounts to identifying $[\Gamma, \ k, \ v_f]$ as well as expressing $f$ in a known basis of modular forms. The finite data we use as input is a sequence of Fourier coefficients of $f$. Given the Fourier expansion of a holomorphic modular form $f(z) = q^h\sum_{n\ge 0} a(n) q^{n}$, where $h\in\frac1{24}\mathbb{Z}$ is the order of $f$ at $\infty$ and $a(0)\neq0$, a finite, ordered
		sequence of Fourier coefficients in this context refers to knowing the $M$ consecutive Fourier coefficients $[a(0),a(1),\dots,a(M-1)]$, starting from the first non-zero one, for $M$ a finite positive integer.

	\end{any}

	\begin{any}
		The question of how much arithmetic information determines a modular form has a long history, and the answer depends on the nature of the arithmetic information, and we have provided a short survey of this history in Appendix~\ref{sec:survey}.
		Our approach differs from previous ones in a number of aspects.
		The first difference is that we are interested in how machines approach this problem. Secondly, the restriction we place on the ML model is to not distinguish between forms in a space that is given in advance, i.e., we are blind to the knowledge of $[\Gamma, k, v_f$]. Instead we train it to search for an explicit closed form, a (linear combination of) eta quotient(s), that matches a finite list of integral Fourier coefficients. In a computational algorithm, once a candidate is found, its weight, level and character {can be determined and theorems about modular forms}
		turn the numerical match into a proof, as explained in \Cref{rmk:certification}.   
	\end{any}
	
	\begin{any}[Choice of basis]
		{The basic building block we choose for the function space} is \emph{Dedekind's eta function} defined for $z\in \uhp$ 
		\begin{equation}
			\label{eq:dedeintro}
			\eta(z) = q^{1/24} \prod_{n>0} (1-q^n) \quad\text{where } q=e^{2\pi \I z}\,.
		\end{equation}  
	\end{any}
	
	\begin{any}[Dedekind's eta function]
		The Dedekind eta function $\eta$ (or simply eta function) appears in several areas of mathematics. Since
		$\sum_{n\ge0}p(n)q^{n}=\prod_{n\ge1}(1-q^n)^{-1}=q^{1/24}/\eta(z)$, where $p(n)$ is the number of partitions of a positive integer $n$, $\eta$ serves as the starting point of the analytic and arithmetic theory of partitions \cite{andrews1976, ono2003}. For the same reason, $1/\eta$ appears as the partition function of a free boson in conformal field theory \cite{difrancesco1997} and of BPS states in heterotic string theory \cite{Dabholkar:1989jt}, while $1/\eta^{24}$ appears as the generating function of reduced genus-0 Gromov--Witten invariants (counts of rational curves) for K3 surfaces \cite{Yau:1995mv}. The Ramanujan discriminant $\Delta=\eta^{24}$ has coefficients $\tau(n)$ whose growth properties were proved by Deligne in his proof of the Weil conjectures \cite{ weil1}. A famous open problem, \emph{Lehmer's conjecture} \cite{lehmer1947} posits that $\tau(n)\neq 0$ for all $n \geq 1$. Conjugacy classes of the Mathieu group $M_{24}$ can also be attached to specific expressions of the form $\prod_\delta\eta(\delta z)^{r_\delta}$~\cite{mason1985, dkm1985}.  Similar expressions also arise in the mirror moonshine correspondence for Fano varieties \cite{galkin2018fanomathieucorrespondence}.
	\end{any}

	\begin{any}
		The eta function can be used to define \emph{eta quotients}, which are introduced in Definition~\ref{def:etaquo}, and many modular forms can be expressed as linear combinations of eta quotients as we will review below.
		{For this reason, they serve as a good starting point for} the function space for determining closed form expressions of modular forms using machine learning. 
		Due to restrictions arising from complexity, we train the ML system on \emph{eta products} only, as explained in \Cref{sec:ML}.
		For eta quotients and eta products, see \cite{kohler2011} for a comprehensive resource.     
	\end{any}

	\begin{any}[Why a machine learning approach]
		Over the past decade, machine learning has become an increasingly common tool in mathematical physics and pure mathematics, both for exploring large datasets of mathematical objects and for suggesting conjectures that can later be proven rigorously.\footnote{See \url{https://ramanujanmachine.com/}.} It is therefore reasonable to ask whether such approaches can predict and find patterns that have been missed in the study of modular forms, or patterns that need sifting through a larger amount of data than is humanly possible.
	\end{any}

	\begin{any}
		The original motivating problem here was to recognize patterns in affine characters appearing in Kac--Moody algebras where eta quotients are particularly relevant. Along similar lines, ML techniques have also been used in other areas of string theory and general overviews of related applications have been given for example in~\cite{He:CYlandscapeBook,He:MLPureMathBook,Ruehle:2020jrk}.
	\end{any}

	\begin{any}
		The problem we are considering is called \textit{Symbolic Regression} (SR) in the computer science community. Given a dataset $\{\vec{x}_i,y_i\}$, the task is to find a closed-form expression for a function $f$ such that $f(\vec{x}_i)=y_i$ for all $i$.
		Historically, this has been tackled with genetic programming \cite{koza1994genetic}. More recently, some deep neural network and transformer \cite{vaswani2017attention} approaches have been studied \cite{kamienny2022end,petersen2019deep,valipour2021symbolicgpt}. The transformer approach to SR has also been applied to integer sequences \cite{gauthier2023learning,zhu2025progressive}. Very recently, agentic approaches have been carried out \cite{yao2026symboliclm,zhao2026sr,IdeaSearch:2025uqx}.   
	\end{any}
	
	\begin{any}
		In this work, we use the transformer architecture and use it as a skeleton predictor for closed-form formulas. Given the first coefficients of a $q$-series, the question is to what extent the neural network is capable of extracting mathematical information i.e., extract closed form expressions of modular forms in a basis of eta structures, which are functions that have a basis in terms of eta functions and are defined in Notation \ref{additionalnotation}.
	\end{any}
	
	\noindent \paragraph{\bf Overview of the paper and main results}
	\noindent
	
	We will focus on the case of determining closed form expressions for holomorphic modular forms that are expressible as the sum of holomorphic eta products, since this makes the problem of determining a closed form expression from Fourier coefficients more tractable. We report on how ML methods are much better suited for these problems once a suitable training threshold is reached.

  \Cref{sec:etaprods}, \Cref{sec:computing}, and \Cref{sec:weights} contain a summary of classical results that are relevant for this paper.

    \Cref{sec:etaprods} explains background material and results on eta functions, eta quotients and modular forms needed for this paper. Readers familiar with this background may still benefit from reading this section for notational purposes. 
	
	In \Cref{sec:computing}, we direct ourselves towards estimating the closed form expressions for modular forms which are expressible in a basis of eta products. We review an algorithm which certifiably determines the closed form expression of an eta quotient from finitely many Fourier coefficients.
	
	In \Cref{sec:weights}, we explain how the weight of a modular form can be read off from the growth of its Fourier coefficients. We illustrate this with numerical weight estimates for several modular forms.
	
	In \Cref{sec:ML}, we explain the ML setup that we have used in the paper. We implement a transformer architecture that predicts skeletons for eta-structures with two or three summands, each an eta-product. The skeleton is the full formula without the coefficients of each summand. We show that ML trained on a constructed dataset can extract much of the mathematical information from the coefficients alone and make correct predictions on a large portion of the test set. We end by a few concluding remarks and a discussion of the approaches.
	
	Appendix~\ref{sec:survey} contains a survey of analytical approaches to the type of problem we are studying. Appendix~\ref{app:proofs} gives details of proofs of some statements and Appendix~\ref{app:transformer_details} gives details about our ML setup.

	\noindent\paragraph{Code repository.} All code for this project can be found on the following GitHub repository: \url{https://github.com/BastD/EtaProductsSR}
	
	\noindent\paragraph{Acknowledgements.} 
	We thank Anamar\'ia Font, Suresh Govindarajan and John Voight for discussions. Both the AK's are funded by the European Union (ERC, MaScAmp, 101167287). 
	Views and opinions expressed are, however, those of the authors only and do not necessarily reflect those of the European Union or the European Research Council. Neither the European Union nor the granting authority can be held responsible for them. The work of BD is supported by a Humboldt Research Fellowship of the Alexander von Humboldt Foundation.

	\noindent \paragraph{Declaration of AI usage.} We used Claude Opus via Claude Code to write, debug the training and analysis code, and to draft and edit the text. The pseudocode in \cref{sec:pseudocode} was generated by ChatGPT 5.6 based on old code written by AK (Kidambi) (which is not really a new result\footnote{The \texttt{mfisetaquo} function in \texttt{Pari/GP} also uses a similar algorithm but is more restricted in usage for better functionality. We were also made aware of similar code written by Brandon Williams (see \url{https://btw-47.github.io/programs.html}) during a reference check with \texttt{ChatGPT 5.6}.}). Pari/GP code has been written by AK (Kidambi) and has been beautified with ChatGPT 6.1. The authors reviewed all code, outputs, and text, and take full responsibility for the content.
	
	\section{A primer on eta products and eta quotients}
	\label{sec:etaprods}

	\subsection{Conventions and preliminaries}
	\label{sec:conventions}
	
	\begin{any}
		For $z\in \Hup$ we set $q\coloneqq e^{2\pi \I z}$ and for $x\in\mathbb{Q}$, $q^{x}\coloneqq e^{2\pi \I x z}$. For
		$
		\gamma=\begin{pmatrix} a&b\\ c&d\end{pmatrix}\in\slz
		$, 
		the function
		$z\mapsto (cz+d)^{1/2}$ is a holomorphic function on $\Hup$, where the branch cut is chosen along the negative real axis and we define arbitrary powers of complex numbers as follows. For $w\in\mathbb{C}^\times$ we use the principal argument
		$-\pi<\arg w\le \pi$, and for $s\in\mathbb{R}$ we set
		$w^{s}\coloneqq |w|^{s}e^{\I s\arg w}$.  Note that
		$(w_1w_2)^{1/2}=\pm w_1^{1/2}w_2^{1/2}$ with a sign that depends on
		$w_1,w_2$. We assume
		the basic theory of modular forms and refer the reader to standard references such as
		\cite{diamondshurman, miyake2006modular, cohen2017modular, serrestark1977}. For
		eta quotients specifically we refer the reader to \cite{ono2003, kohler2011, cohen2017modular}. We review only the relevant aspects of modular forms and eta quotients here.   
	\end{any} 
	
	\begin{any}[Congruence subgroups, levels and cusps]
		\label{any:csg}
		For an integer $N\ge 1$ let
		$\Gamma_0(N)=\{\gamma\in\slz : c\equiv 0 \pmod N\}$,
		$\Gamma_1(N)=\{\gamma\in\Gamma_0(N): a\equiv d\equiv 1\pmod N\}$ and
		$\Gamma(N)=\ker(\slz\to\SL_2(\mathbb{Z}/N\mathbb{Z}))=\{\gamma \in\slz: a\equiv d\equiv 1 \pmod N,\, b\equiv c\equiv 0\pmod N\}$. A subgroup
		$\Gamma\subseteq\slz$ is a \emph{congruence subgroup} if $\Gamma(N)\subseteq\Gamma$ for
		some $N$. The smallest possible $N$ is referred to as the \emph{level} of $\Gamma$. We focus on $\Gamma_0(N)$ in this paper. \\[0.2cm] 
		We denote the index of $\Gamma_0(N)$ by
		\begin{equation}
			\label{eq:index}
			\psi(N):=[\slz:\Gamma_0(N)] = N\prod_{p\mid N}\Bigl(1+\frac1p\Bigr),
		\end{equation}
		where the product is over primes $p$ dividing $N$.
		Every cusp of $\Gamma_0(N)$ is $\Gamma_0(N)$-equivalent to a rational number $a/c$ with
		$c\ge1$, $c\mid N$ and $\gcd(a,c)=1$. Two such rational numbers $a/c$ and $a'/c$ are $\Gamma_0(N)$-equivalent if and only if
		$a\equiv a'\pmod{\gcd(c,N/c)}$, and the cusp at $\infty$ corresponds to $c=N$
		\cite[Ch.~3]{diamondshurman}. 
		
		The \emph{width} of the cusp $a/c$ is
		\begin{equation}
			\label{eq:width}
			w_N(c) = \frac{N}{\gcd(c^2,N)} = \frac{N}{c\,\gcd(c,N/c)} .
		\end{equation}
		The width of the cusp is used to determine the order of vanishing of a modular form at a cusp.
	\end{any}

	\begin{definition}[Modular forms and multiplier systems]
		\label[definition]{def:multiplier}
		Let $\Gamma\subseteq\slz$ be a congruence subgroup and let $k\in\tfrac12\mathbb{Z}$.
		A map $v:\Gamma\to\{\zeta\in\mathbb{C}:|\zeta|=1\}$ is a \emph{multiplier system of
			weight $k$} on $\Gamma$ if $J_v(\gamma,z):=v(\gamma)(cz+d)^{k}$ satisfies the cocycle condition
		$J_v(\gamma_1\gamma_2,z)=J_v(\gamma_1,\gamma_2z)J_v(\gamma_2,z)$. For
		$k\in\mathbb{Z}$ the factor $(cz+d)^k$ is itself a cocycle, so a multiplier system
		is simply a character of $\Gamma$. For $k\in\tfrac12+\mathbb{Z}$ this fails, and $v$
		is in general not a character.
		
		On $\Gamma_0(N)$ we only use the characters $v(\gamma)=\chi(d)$, with $\chi$ a
		Dirichlet character modulo $N$. These are characters because
		$\gamma\mapsto d\bmod N$ is a homomorphism $\Gamma_0(N)\to(\mathbb{Z}/N\mathbb{Z})^\times$.
		This is a genuine restriction since $\chi(1)=1$, and thus such a $v$ is trivial on
		$T=\left(\begin{smallmatrix}1&1\\0&1\end{smallmatrix}\right)$, implying $f(z+1)=f(z)$ and
		$f$ has an expansion in integral powers of $q$. A general character need not be
		trivial on $T$. For example, $\eta(z)^4$ has weight $2$ on $\slz$ with multiplier
		$v_\eta^4$ (see~\eqref{eq:etamult} below), where $v_\eta^4(T)=e^{2\pi i/6}$, and its expansion
		$q^{1/6}(1-4q+\cdots)$ has non-integral exponents. Since $-I\in\Gamma_0(N)$, one has
		$M_k(\Gamma_0(N),\chi)=0$ unless $\chi(-1)=(-1)^k$. 
		\\[0.2cm]

	\end{definition}
	
	\begin{definition}[Order at a cusp]
		\label[definition]{def:ordcusp}
		Let $f$ be holomorphic on $\Hup$ and transform under
		$\Gamma\subseteq\slz$ as in \Cref{def:multiplier}. For a cusp $\mathfrak{s}=\alpha\infty$, $\alpha=\begin{pmatrix} *&*\\ \gamma_c&\gamma_d\end{pmatrix}\in\slz$,
		of width $w$, the function $(\gamma_c z+\gamma_d)^{-k}f(\alpha z)$ has a
		convergent Fourier-type expansion of the form $\sum_{\nu} b(\nu)q^{\nu}$, where $\nu$ runs through a
		set $\nu_0+\frac1{w}\mathbb{Z}_{\ge 0}$ with $\nu_0\in\mathbb{Q}$
		(possibly $\nu_0<0$). If $f\neq0$, we set
		\begin{equation}
			\ord_{\mathfrak{s}}(f):= w\cdot\min\{\nu : b(\nu)\neq 0\}\in\mathbb{Q},
		\end{equation}
		i.e.,\ the order in the local coordinate $q^{1/w}$ at $\mathfrak{s}$. Then $f$ is holomorphic at
		$\mathfrak{s}$ iff $\ord_{\mathfrak{s}}(f)\ge 0$, and vanishes there iff
		$\ord_{\mathfrak{s}}(f)>0$. 
		Note that this does not depend on the choice of $\alpha$. 
	\end{definition}
	
	A holomorphic function $f:\Hup\to\mathbb{C}$ is a \emph{modular form of weight $k$ for
		$\Gamma$ with multiplier system $v$} if $f(\gamma z)=J_v(\gamma,z)f(z)$ for
	all $\gamma\in\Gamma$ and $f$ is holomorphic at every cusp in the sense of
	\Cref{def:ordcusp}. $f$ is a \emph{cusp form} (short for cuspidal modular form) if it is a modular form that 
	vanishes at every cusp of $\Gamma$. If $f$ is only meromorphic at the cusps (but holomorphic on $\Hup$), $f$ is called \emph{weakly holomorphic}.  We say that a modular form \emph{has level $N$} if it is modular for a subgroup of level $N$ (usually $\Gamma_0(N)$ or $\Gamma_1(N)$).
	\\[0.2cm]
	
	\noindent We denote by $M_k(\Gamma,v)$ the vector space of modular forms of weight $k$ and multiplier system  $v$ on $\Gamma$. Similarly, $ S_k(\Gamma,v)$ (resp. $M^w_k(\Gamma,v)$) denotes the vector space of weight $k$ cuspidal (resp. weakly holomorphic) modular forms of weight $k$ with multiplier system  $v$ on $\Gamma$. The distinction between multiplier system and character should be clear from context.

	\begin{any}[Valence formula]
		\label{any:valence}
		With the above normalization as in \Cref{def:ordcusp} one has the valence
		formula for congruence subgroups given as follows. For $0\ne f\in M_k(\Gamma_0(N),\chi)$ for a Dirichlet character $\chi$, 
		\begin{equation}
			\label{eq:valence}
			\sum_{\mathfrak{s}\ \text{cusp}} \ord_{\mathfrak{s}}(f)
			+\sum_{P\in\Gamma_0(N)\backslash\Hup}\frac{\ord_P(f)}{e_P} = \frac{k\,\psi(N)}{12},
		\end{equation}
		where $e_P\in\{1,2,3\}$ is the order of the stabiliser of $P$ in
		$\Gamma_0(N)/\{\pm1\}$ and $\ord_P$ is the order of vanishing of $f$ at $P$.
	\end{any}
	\begin{any}
		The only (elliptic) points of $\Hup$ with non-trivial stabiliser in $\mathrm{PSL}_2(\mathbb{Z})$ are the $\slz$-translates of $\I$ and $\rho=e^{2\pi\I/3}$, with stabilisers of orders $2$ and $3$. The stabiliser of $P$ in $\Gamma_0(N)/\{\pm1\}$ is a subgroup of one of these, whence $e_P\in\{1,2,3\}$. Since every term on the left of \eqref{eq:valence} is non-negative, a non-zero $f\in M_k(\Gamma_0(N),\chi)$ satisfies $\ord_\infty(f)\le k\psi(N)/12$. This is the Sturm bound of \Cref{thm:sturm}, which says that $f$ is determined by its first $\lfloor k\psi(N)/12\rfloor+1$ Fourier coefficients, and in particular $\dim M_k(\Gamma_0(N),\chi)\le\lfloor k\psi(N)/12\rfloor+1$.
	\end{any}
	
	\begin{definition}[Dedekind's eta function]
		\label[any]{any:eta}
		Dedekind's eta function (henceforth referred to as the eta function) is one of the first modular forms one encounters and is defined as 
		\begin{equation}
			\label{eq:dedeta}
			\eta(z) = q^{1/24} \prod_{n=1}^\infty (1-q^n),
			\qquad z\in\Hup .
		\end{equation}
		The product converges on $\Hup$. $\eta$ is holomorphic and \emph{nowhere vanishing} on $\Hup$.
	\end{definition}
	
	\begin{proposition}[Transformation law of $\eta$]
		\label[proposition]{prop:etatransf}
		
		\leavevmode
		\begin{enumerate}
			\item Under $T:z\mapsto z+1$ we have $\eta(z+1)=e^{2\pi \I/24}\,\eta(z)$.
			\item Under $S:z\mapsto -1/z$ we have $\eta(-1/z)=(-\I z)^{1/2}\,\eta(z)$.
			\item For every $\gamma=\begin{pmatrix} a&b\\ c&d\end{pmatrix}\in\slz$,
			\begin{equation}
				\label{eq:etamult}
				\eta(\gamma z)=\vf(\gamma)\,(cz+d)^{1/2}\,\eta(z),
			\end{equation}
			where $\vf(\gamma)$ is a $24^{th}$ root of unity that depends only on $\gamma$.
		\end{enumerate}
	\end{proposition}
	See Appendix \ref{prf:etatransf} for the proof and the explicit form of $v_\eta(\gamma)$. 
	\begin{remark}
		\label[remark]{rmk:etaweight}
		\Cref{prop:etatransf} above implies that $\eta\in M_{1/2}(\slz,\vf)$ i.e., it has
		weight $\frac12$ (the power of $(cz+d)$ in \eqref{eq:etamult}), multiplier system
		$\vf$, and order $\frac1{24}>0$ at the unique cusp $\infty$ (of width $1$). In particular $\eta \in S_{1/2}(\slz, v_\eta)$. Here, $(cz+d)^{1/2}$ is not a cocycle of $\slz$, so $\vf(\gamma)$ is a multiplier system that compensates for the failure of the cocycle condition. 
	\end{remark}
	
	\subsection{Eta quotients}
	\begin{definition}[Eta quotient]
		\label[definition]{def:etaquo}
		We define an \emph{eta quotient} as 
		\begin{equation}
			\label{eq:etaquo}
			f(z)=\prod_{\delta\mid N}\eta(\delta z)^{r_\delta}, \ r_\delta \in \Z\,,
		\end{equation}
		where $N$ is some fixed positive integer. Eta quotients need to satisfy further conditions in order to be modular for
		some $\Gamma_0(M)$, see \Cref{thm:Ligozatcrit,thm:halfintegral} below. When they are modular,
		the weight $k_f$ and order at infinity (which we also refer to as \emph{valuation}) $h_f$ are given by
		\begin{equation}
			\label{eq:weightorder}
			k_f:=\frac12\sum_{\delta}r_\delta\in\tfrac12\mathbb{Z}
			,
			\ \ \ 
			h_f:=\frac1{24}\sum_{\delta}\delta\, r_\delta\in\tfrac1{24}\mathbb{Z}.
		\end{equation}
		An \emph{eta product} is an eta quotient with $r_\delta\ge0$ for all $\delta\mid N$ (not all zero).
	\end{definition}

	\begin{proposition}[Non-vanishing]
		\label[proposition]{prop:etaelementary}
		Let $f$ be an eta quotient as in \eqref{eq:etaquo}. Then $f$ is holomorphic and
		nowhere vanishing on $\Hup$, and
		\begin{equation}
			\label{eq:etaproductexp}
			f(z)=q^{h_f}\prod_{n=1}^\infty(1-q^n)^{c_n},
			\qquad c_n:=\sum_{\delta\mid n}r_\delta ,
		\end{equation}
		so that $f=q^{h_f}\bigl(1+\sum_{n\ge1}g_nq^n\bigr)$ with $g_n\in\mathbb{Z}$.
		In particular the leading coefficient of $f$ is $1$, and $f$ has a pole at
		$\infty$ (i.e.,\ negative powers of $q$ occur) if and only if $h_f<0$.
	\end{proposition}
	
	See Appendix \ref{sec:etaelementary} for proof.

	\begin{lemma}
		\label[lemma]{lem:etacong}
		Let $\delta\ge1$. For $\gamma=\begin{pmatrix} a&b\\ c&d\end{pmatrix}\in\Gamma_0(\delta)$, let
		$\gamma_\delta\coloneqq \begin{pmatrix} a&\delta b\\ c/\delta&d\end{pmatrix}\in\slz$. Then
		\begin{equation}
			\eta(\delta\,\gamma z)=\vf(\gamma_\delta)\,(cz+d)^{1/2}\,\eta(\delta z)\qquad(z\in\Hup).
		\end{equation}
		Consequently $\gamma\mapsto\vf^{(\delta)}(\gamma)\coloneqq \vf(\gamma_\delta)$ is a
		multiplier system of weight $\frac12$ on $\Gamma_0(\delta)$, and
		$\eta(\delta z)\in S_{1/2}(\Gamma_0(\delta),\vf^{(\delta)})$.
	\end{lemma}
	
	See Appendix \ref{prf:etacong} for proof.

	\begin{theorem}[Orders at  cusps, Ligozat \cite{Ligozat1975}]
		\label{thm:ordcusps}
		Let $f=\prod_{\delta\mid N}\eta(\delta z)^{r_\delta}$ and let $a/c$ be a cusp of
		$\Gamma_0(N)$ with $c\mid N$, $\gcd(a,c)=1$. Then, in the normalization of
		\Cref{def:ordcusp} for $\Gamma_0(N)$,
		\begin{equation}
			\label{eq:ordcusp}
			\ord_{a/c}(f)=\frac{N}{24}\sum_{\delta\mid N}\frac{\gcd(c,\delta)^2\,r_\delta}{\gcd(c,N/c)\,c\,\delta}
			= w_N(c)\cdot\frac1{24}\sum_{\delta\mid N}\frac{\gcd(c,\delta)^2\,r_\delta}{\delta}.
		\end{equation}
		In particular $\ord_{a/c}(f)$ depends only on $c$, and
		$\ord_\infty(f)=\ord_{1/N}(f)=h_f$ and $\ord_{0}(f)=\ord_{0/1}(f)=\frac{N}{24}\sum_\delta r_\delta/\delta$.
	\end{theorem}
	
	See Appendix \ref{prf:ordcusps} for proof.
	
	\begin{theorem}[Modularity of eta quotients of integral weight \cite{Ligozat1975}]
		\label{thm:Ligozatcrit}
		Let {$N>0$ and }$f=\prod_{\delta\mid N}\eta(\delta z)^{r_\delta}$ be an eta quotient with
		$k=k_f=\frac12\sum_\delta r_\delta\in\mathbb{Z}$, and suppose that
		\begin{align}
			\label{eq:Ligozatcrit1}
			\sum_{\delta\mid N}\delta\, r_\delta &\equiv 0 \pmod{24},\\
			\label{eq:Ligozatcrit2}
			\sum_{\delta\mid N}\frac{N}{\delta}\, r_\delta &\equiv 0 \pmod{24}.
		\end{align}
		Equations \eqref{eq:Ligozatcrit1} and \eqref{eq:Ligozatcrit2} are often
		called \emph{Ligozat's criteria}.
		Then for every $\gamma=\begin{pmatrix} a&b\\ c&d\end{pmatrix}\in\Gamma_0(N)$,
		\begin{equation}
			\label{eq:etaquotransf}
			f(\gamma z)=\chi_f(d)\,(cz+d)^{k}f(z),
			\qquad
			\chi_f(d):=\kro{(-1)^k s_f}{d},\quad s_f:=\prod_{\delta\mid N}\delta^{|r_\delta|},
		\end{equation}
		where $\kro{\cdot}{d}$ is the Kronecker symbol, and $\chi_f$ is a quadratic (or
		trivial) Dirichlet character modulo $N$. If moreover $\ord_{a/c}(f)\ge0$ for
		every $c\mid N$, where the orders are given by \eqref{eq:ordcusp}, then $f\in M_k(\Gamma_0(N),\chi_f)$.
		Conversely, if $f(\gamma z)=\chi(d)(cz+d)^kf(z)$ for all $\gamma\in\Gamma_0(N)$ and some Dirichlet character $\chi$ modulo $N$, then \eqref{eq:Ligozatcrit1} and \eqref{eq:Ligozatcrit2} hold. Thus, for integral weight, the two congruences are necessary and sufficient.
	\end{theorem}
	
	See Appendix \ref{prf:Ligozatcrit} for proof.
	
	\begin{theorem}[Eta quotients of half-integral weight]
		\label{thm:halfintegral}
		Let $N\ge1$ be an integer with $4\mid N$, and let
		$f(z)=\prod_{\delta\mid N}\eta(\delta z)^{r_\delta}$ with $r_\delta\in\mathbb{Z}$,
		some of which may be zero. Suppose that $\sum_{\delta\mid N}r_\delta$ is odd, and that
		$f$ and $N$ together satisfy \eqref{eq:Ligozatcrit1} and \eqref{eq:Ligozatcrit2}.
		Let $k_f=\frac12\sum_{\delta\mid N}r_\delta$ and
		$\theta(z)=\sum_{n\in\mathbb{Z}}q^{n^2}$, and let
		$j(\gamma,z)=\theta(\gamma z)/\theta(z)$ for $\gamma\in\Gamma_0(4)$. Then
		\begin{equation}
			f(\gamma z)=\kro{8\,s_f}{d}\,j(\gamma,z)^{2k_f}f(z)
			\qquad\text{for all }\gamma=\begin{pmatrix}a&b\\c&d\end{pmatrix}\in\Gamma_0(N),
		\end{equation}
		with $s_f$ as in \eqref{eq:etaquotransf}. Thus $f$ is a weakly holomorphic
		modular form of weight $k_f\in\frac12+\mathbb{Z}$ on $\Gamma_0(N)$ with character
		$\kro{8s_f}{\cdot}$, in the sense of Shimura \cite{shimura1973}. It is a holomorphic
		modular form (resp.\ a cusp form) if and only if $\ord_{a/c}(f)\ge0$
		(resp.\ $>0$) for every $c\mid N$, with the orders given by \eqref{eq:ordcusp}.
	\end{theorem}

	See Appendix \ref{prf:halfintegral} for proof.

	\begin{remark}
		\label[remark]{rmk:etanotcovered}
		The integer $N$ in \Cref{thm:halfintegral} is not determined by $f$. It must be a
		multiple of every $\delta$ with $r_\delta\neq0$, but it may have to be larger than their
		least common multiple. For example, $f(z)=\eta(24z)$ satisfies
		\eqref{eq:Ligozatcrit1}, but with $N=24$ the sum in \eqref{eq:Ligozatcrit2}
		equals $1$, so the theorem does not apply on $\Gamma_0(24)$. With $N=576$ that sum
		equals $24$, both congruences hold, and the theorem gives
		\begin{equation}
		\eta(24z)=\sum_{n\ge1}\kro{12}{n}q^{n^2}\in
		S_{1/2}\bigl(\Gamma_0(576),\kro{12}{\cdot}\bigr).
		\end{equation}
		The theorem never applies to $\eta(z)$ itself, since
		\eqref{eq:Ligozatcrit1} fails for every $N$. Instead, $\eta$ is a cusp form of
		weight $\frac12$ on $\mathrm{SL}_2(\mathbb{Z})$ whose multiplier takes values in
		the $24$th roots of unity.
	\end{remark}

	\begin{corollary}[Level, holomorphy and cuspidality of eta quotients]
		\label[corollary]{cor:level}
		Let $f$ be an eta quotient with $h_f\in\mathbb{Z}$, i.e.\ satisfying
		\eqref{eq:Ligozatcrit1}. The smallest $N$ for which
		\Cref{thm:Ligozatcrit}, or \Cref{thm:halfintegral} in half-integral weight, applies is
		\begin{equation}
			\label{eq:minimallevel}
			N_f=\lcm\Bigl(\lcm(\supp f),\ \den\Bigl(\frac1{24}\sum_\delta\frac{r_\delta}{\delta}\Bigr)\Bigr)
			\quad(\text{resp.\ }\lcm(N_f,4)),
		\end{equation}
		where $\mathrm{supp}(f)  = \{\delta \text{ such that } \delta | N\}$, $\den$ denotes the (positive) denominator of a rational number. Moreover
		$f\in M_{k_f}(\Gamma_0(N_f),\chi_f)$ iff
		$\sum_{\delta}\gcd(c,\delta)^2r_\delta/\delta\ge0$ for every $c\mid N_f$, and
		$f\in S_{k_f}(\Gamma_0(N_f),\chi_f)$ iff all these sums are $>0$. In particular,
		every eta product satisfying \eqref{eq:Ligozatcrit1}--\eqref{eq:Ligozatcrit2}
		is a cusp form.
	\end{corollary}

\begin{remark}
		\label[remark]{rmk:holomorphic}
		An eta quotient is always holomorphic and non-vanishing on $\Hup$, but it may
		have poles at cusps, including $\infty$. By \Cref{prop:etaelementary} its
		$q$-expansion starts with $q^{h_f}$, and $h_f$ can be negative (as for
		$\eta(2z)^{-12}$) or non-integral (as for $\eta(z)$). If $f$ is modular on
		$\Gamma_0(N)$ with some character, then $f(z+1)=f(z)$ since
		$\begin{psmallmatrix}1&1\\0&1\end{psmallmatrix}\in\Gamma_0(N)$, so
		$h_f\in\mathbb{Z}$. Moreover if $f$ is a cusp form, then $h_f\in \N$. Since the leading coefficient of an eta quotient is $1$ by \Cref{prop:etaelementary}, an eta quotient cusp form is \emph{normalized}, i.e.\ $a(1)=1$, if and only if $h_f=1$. For example, $\Delta^2=\eta(z)^{48}$ is a cusp form with $h_f=2$, so it is not normalized.
	\end{remark} 
	
	\begin{example}[Various examples of eta quotients]
		\label[example]{ex:basicetaquotients}
		\leavevmode
		\begin{enumerate}
			\item \textbf{Modular form on $\slz$.} For \emph{the discriminant} $\Delta(z)=\eta(z)^{24}$ we have $N_f=1$ and $r_1=24$.
			Both Ligozat criteria \eqref{eq:Ligozatcrit1} and \eqref{eq:Ligozatcrit2} give $24\equiv0\pmod{24}$.
			Moreover $k_f=12$, $s_f=1$, $\chi_f=\kro{1}{\cdot}$ is trivial, and $\ord_\infty\Delta=1$.
			Hence $\Delta\in S_{12}(\slz)$.
			\item \textbf{Modular form on $\Gamma_0(11)$.} For
			$f(z)=\eta(z)^2\eta(11z)^2$ we have $N_f=11$ and $r_1=r_{11}=2$. Moreover
			$\sum\delta r_\delta=2+22=24$ and $\sum\frac{N_f}{\delta}r_\delta=22+2=24$, and $k_f=2$.
			Further, $s_f=1^2\cdot11^2=121$ and $\chi_f(d)=\kro{121}{d}=1$ for $\gcd(d,11)=1$. The
			two cusps $\infty$ ($c=11$) and $0$ ($c=1$) both have order $1$ by
			\eqref{eq:ordcusp} (and $1+1=2\psi(11)/12$, as \eqref{eq:valence} predicts).
			Thus $f\in S_2(\Gamma_0(11))$. It is the newform attached to the elliptic curve
			$X_0(11)$, with $q$-expansion
			$q-2q^2-q^3+2q^4+q^5+2q^6-2q^7-2q^9-2q^{10}+q^{11}+O(q^{12})$
			and \texttt{LMFDB} label \href{https://www.lmfdb.org/ModularForm/GL2/Q/holomorphic/11/2/a/a/}{\texttt{11.2.a.a}} \cite{lmfdb}.\footnote{In fact this is an example of a \emph{Hecke} eigenform, see \Cref{subsec:hecke}. $\Delta(z)$ is also such a Hecke eigenform.}
			\item \textbf{Non-cuspidal.} For $f(z)=\eta(z)^{16}/\eta(2z)^{8}$ we have $N_f=2$, $\sum\delta r_\delta=16-16=0$,
			$\sum\frac {N_f}\delta r_\delta=32-8=24$, $k_f=4$, $s_f=2^{8}$, $\chi_f$ trivial. The
			orders at $c=1$ and $c=2$ are $1$ and $0$, so $f\in M_4(\Gamma_0(2))$ but $f$ is
			not a cusp form.
			\item \textbf{Weakly holomorphic.} For $f(z)=\eta(2z)^{-12}$, \eqref{eq:minimallevel} gives $N_f=\lcm(2,4)=4$, and $k_f=-6$.
			The orders at $c=1,2,4$ are all $-1$. So $f$ is weakly holomorphic of weight
			$-6$ on $\Gamma_0(4)$, with $f=q^{-1}+12q+90q^3+520q^5+2535q^7+10908q^9+O(q^{11})$.
			\item \textbf{Half integral weight.} Consider $f(z)=\eta(24z)$ and $g(z)=\eta(8z)^3$. From \Cref{thm:halfintegral} and
			\eqref{eq:minimallevel}, 
			$f(z) \in S_{1/2}\bigl(\Gamma_0(576),\kro{12}{\cdot}\bigr)$ and $g(z) \in S_{3/2}(\Gamma_0(64))$, respectively, as shown in \cite{serrestark1977}.
		\end{enumerate}
	\end{example}

	\subsubsection{Level one modular forms from eta quotients}
	\leavevmode
	\begin{theorem}[Rational structure of $M_*(\slz)$ via eta quotients]
		\label{thm:eisensteineta}
		Let $E_4(z)=1+240\sum_{n\ge1}\sigma_3(n)q^n$ and $E_6(z)=1-504\sum_{n\ge1}\sigma_5(n)q^n$ denote the holomorphic $\slz$ Eisenstein series of weights $4$ and $6$.\footnote{The divisor sigma function is defined by $\sigma_n(N)\coloneqq  \sum_{d|N}d^k$.}
		\begin{enumerate}
			\item The eta quotients $\eta(z)^{16}\eta(2z)^{-8}$ and $\eta(2z)^{16}\eta(z)^{-8}$ lie in
			$M_4(\Gamma_0(2))$, and
			\begin{equation}
				\label{eq:E4eta}
				E_4(z)=\frac{\eta(z)^{16}}{\eta(2z)^8}+2^8\,\frac{\eta(2z)^{16}}{\eta(z)^8}.
			\end{equation}
			\item The four eta quotients
			\begin{equation}
				\eta(z)^{24}\eta(2z)^{-12},\quad \eta(2z)^{12},\quad \eta(2z)^{12}\eta(4z)^{8}\eta(z)^{-8},\quad \eta(4z)^{24}\eta(2z)^{-12}
			\end{equation}
			lie in $M_6(\Gamma_0(4))$, and
			\begin{equation}
				\label{eq:E6eta}
				E_6(z)=\frac{\eta(z)^{24}}{\eta(2z)^{12}}-2^5\cdot3\cdot5\,\eta(2z)^{12}
				-2^9\cdot3\cdot11\,\frac{\eta(2z)^{12}\eta(4z)^8}{\eta(z)^8}
				+2^{13}\,\frac{\eta(4z)^{24}}{\eta(2z)^{12}}.
			\end{equation}
			\item Consequently, for every $k$, every $f\in M_k(\slz)$ is a finite
			$\mathbb{C}$-linear combination of eta quotients
			$\eta(z)^{r_1}\eta(2z)^{r_2}\eta(4z)^{r_4}$ of weight $k$, each lying in
			$M_k(\Gamma_0(4))$. If $f$ has rational Fourier coefficients, the linear
			combination can be taken with rational coefficients. In particular,
			\begin{align}
				\begin{split}
					M_*(\slz)\subseteq\mathbb{C}\bigl[\eta(z)^{\pm1},\eta(2z)^{\pm1},\eta(4z)^{\pm1}\bigr],
					\\
					M_*(\slz)\cap\mathbb{Q}[[q]]\subseteq\mathbb{Q}\bigl[\eta(z)^{\pm1},\eta(2z)^{\pm1},\eta(4z)^{\pm1}\bigr].
				\end{split}
			\end{align}
		\end{enumerate}
	\end{theorem}
	
	See Appendix \ref{prf:eisensteineta} for proof.

	For the general question of which spaces $M_k(\Gamma_0(N))$ are spanned by eta
	quotients see \cite{kilford2007, rousewebb2015}.

	\begin{corollary}[Corollary to \Cref{{thm:eisensteineta}}]
		\label[corollary]{cor:modfunctions}
		Every modular function on $\slz$ (meromorphic, including at $\infty$) is a
		rational function of $\eta(z)$ and $\eta(2z)$, with rational coefficients if
		its $q$-expansion has rational coefficients. Indeed the field of such functions
		is $\mathbb{C}(j)$, and by \eqref{eq:E4eta}
		\begin{equation}
			j(z)=\frac{E_4(z)^3}{\Delta(z)}
			=\frac{\bigl(\eta(z)^{24}+2^8\eta(2z)^{24}\bigr)^3}{\eta(z)^{48}\,\eta(2z)^{24}} .
		\end{equation}
	\end{corollary}

	\begin{remark}
		\label[any]{any:etaweights}
		By \Cref{thm:Ligozatcrit} and \Cref{thm:halfintegral}, eta quotients produce modular forms of integral and of half-integral weight,
		and this is the key to the problem already announced in the introduction, namely whether
		\textit{one can find a closed form
			for a modular form from its Fourier coefficients}.
		Modular forms of real weight
		$k\notin\frac12\mathbb{Z}$ also exist (for instance $\eta^{r}$ with
		$r\notin\mathbb{Z}$, of weight $r/2$ and multiplier $\vf^{\,r}$), but they are not
		eta quotients in the sense of \Cref{def:etaquo} and are not considered here. 
	\end{remark}

	\section{Eta quotients from Fourier coefficients}
	\label{sec:computing}
	
	\begin{any}
		Given the first coefficients of a $q$-series $f(z)=q^h\sum_{n\ge0}a(n)q^n$ with $h\in\frac1{24}\mathbb{Z}$ and $a(0)\neq0$ that
		is believed to be an eta quotient
		$f(z)=\prod_{\delta\mid N}\eta(\delta z)^{r_\delta}$, our aim is to determine
		the integer exponents $r_\delta$ from finitely many coefficients
		$a(0),a(1),\dots,a(M)$. Here $h$ lies in $\frac1{24}\mathbb{Z}$ because $\eta(\delta z)=q^{\delta/24}\prod_{n\ge1}(1-q^{\delta n})$, so an eta quotient has $h=\frac1{24}\sum_\delta\delta r_\delta$. In particular $\eta$ itself, with $h=\frac1{24}$, is included. We also normalize the first coefficient $a(0)$ to $1$ in the algorithm which is why we then need to consider coefficients until $a(M)$.
		
	\end{any}

	\begin{proposition}
		\label[proposition]{prop:productexp}
		Let $g=1+\sum_{n\ge1}g_nq^n\in\mathbb{C}[[q]]$. There are unique
		$c_1,c_2,\ldots\in\mathbb{C}$ such that
		\begin{equation}
			\label{eq:productexp}
			g=\prod_{n=1}^\infty(1-q^n)^{c_n}\ \in \ \mathbb{C}[[q]],
		\end{equation}
		where $(1-q^n)^{c}:=\sum_{j\ge0}\binom{c}{j}(-q^n)^j$. For every $M$, the
		numbers $c_1,\dots,c_M$ depend only on $g_1,\dots,g_M$. If all $g_n\in\mathbb{Z}$
		then all $c_n\in\mathbb{Z}$.
	\end{proposition}
	
	See Appendix \ref{prf:productexp} for proof.
	
	\begin{lemma}[Logarithmic derivative]
		\label[lemma]{lem:logder}
		In the situation of \Cref{prop:productexp}, define $b_K$ such that
		$q\frac{d}{dq}\log g=\frac{q\,g'}{g}=\sum_{K\ge1}b_Kq^K$, or equivalently if 
		$\log g=\sum_{K\ge1}\ell_Kq^K$ then $b_K=K\ell_K$. Then
		\begin{equation}
			\label{eq:bK}
			b_K=Kg_K-\sum_{i=1}^{K-1}b_i\,g_{K-i},
			\ \
			b_K=-\sum_{n\mid K}n\,c_n,
			\ \ 
			\ell_K=-\frac1K\sum_{n\mid K}n\,c_n ,
		\end{equation}
		and by M\"obius inversion we get
		\begin{equation}
			\label{eq:cn}
			c_n=-\frac1n\sum_{d\mid n}\mu\Bigl(\frac nd\Bigr)b_d .
		\end{equation}
	\end{lemma}

	See Appendix \ref{prf:logder} for proof.
	
	\begin{theorem}[Characterization of eta quotients]
		\label{thm:characterisation}
		Let $f=q^h\sum_{n\ge0}a(n)q^n$ with $h\in\frac{1}{24}\mathbb{Z}$ and $a(0)\neq0$, and let
		$c_n$ be the exponents of $g\coloneqq f/(a(0)q^h)$ from \Cref{prop:productexp}. Set
		\begin{equation}
			\label{eq:rn}
			r_n\coloneqq \sum_{d\mid n}\mu\Bigl(\frac nd\Bigr)c_d\ , \, (n\ge1),
		\end{equation}
		so that $c_n=\sum_{d\mid n}r_d$. Then $f$ is an eta quotient if and only if
		(i) $a(0)=1$, (ii) all $r_n$ are integers and only finitely many are non-zero
		and (iii) $\sum_n n\,r_n=24h$. In that case
		$f=\prod_{n}\eta(nz)^{r_n}$.
	\end{theorem}

	See Appendix \ref{prf:characterisation} for proof. 
	
	\subsection{Certification via Sturm bound}
	
	\begin{theorem}[Sturm bound]
		\label{thm:sturm}
		Let $k\in\frac12\mathbb{Z}$ and $f=\sum_{n\ge0}a(n)q^n\in M_k(\Gamma_0(N),\chi)$, where
		$\chi$ is a quadratic or trivial character (in the half-integral weight case,
		$4\mid N$ and the transformation law is that of \Cref{thm:halfintegral}). If
		$a(n)=0$ for all 
		\begin{equation}
			\label{eq:sturmbound}
			n\le B:=\Bigl\lfloor\frac{k\,\psi(N)}{12}\Bigr\rfloor,
		\end{equation}
		then $f=0$. Here, $\psi(N)$ is the index defined in \eqref{eq:index}.
	\end{theorem}
	See Appendix \ref{prf:sturm} for proof.

	\begin{corollary}
		\label[corollary]{cor:sturm}
		If $f,g\in M_k(\Gamma_0(N),\chi)$ have the same Fourier coefficients $a(n)$ for
		$0\le n\le B$, with $B$ as in \eqref{eq:sturmbound}, then $f=g$.
	\end{corollary}
	
	\begin{remark}
		\label[remark]{rmk:certification}
		We now combine \Cref{thm:characterisation} with \Cref{cor:sturm}. By
		\Cref{prop:productexp}, the coefficients $a(0),\dots,a(M)$  determine
		$r_1,\dots,r_M$ exactly. If $\sum_{n\le M}nr_n=24h$, then
		$F_M=\prod_{n\le M}\eta(nz)^{r_n}$ is the unique eta quotient with support in
		$\{1,\dots,M\}$ that agrees with $f$ to this precision. Otherwise more
		coefficients are needed, since a factor $\eta(\delta z)^r$ with $\delta>M$ is
		visible only through $h$. From $F_M$ one reads off its weight, its level
		\eqref{eq:minimallevel}, its character and, by \Cref{cor:level}, whether it is
		holomorphic. If $f$ is known to lie in $M_k(\Gamma_0(N),\chi)$, $F_M$ lies in the
		same space, and $h+M\ge B$, then \Cref{cor:sturm} gives $f=F_M$.
	\end{remark}
	
	\begin{any}
		In the algorithm below we assume \eqref{eq:Ligozatcrit1}, which is necessary
		for modularity on $\Gamma_0(N)$ with a character $\chi$. The matrix
		$T=\begin{psmallmatrix}1&1\\0&1\end{psmallmatrix}$ lies in $\Gamma_0(N)$ and has
		$d=1$, so the transformation law of \Cref{def:multiplier} gives $f(z+1)=f(z)$.
		Since $f=q^h\sum_{n\ge0}a(n)q^n$ also satisfies $f(z+1)=e^{2\pi\I h}f(z)$, we
		get $h\in\mathbb{Z}$. For an eta quotient $h=\frac1{24}\sum_\delta\delta r_\delta$,
		so this is exactly \eqref{eq:Ligozatcrit1}. For a general multiplier system $v$,
		such as that of $\eta$, the value $v(T)$ need not be $1$, and then $h$ need not
		be an integer.
		
	\end{any}
	\subsection{Algorithm to determine eta quotients from Fourier coefficients}
	\label{sec:pseudocode}
	\begin{breakablealgo}{Eta-quotient identification}
		\begin{algorithmic}[1]
			\Procedure{GetEtaQuotient}{$h$, $a(0),\dots,a(M)$}
			\State \textbf{Step 1 (normalisation)}
			\State $C\gets a(0)$ \Comment{$f=q^h\sum_{n\ge0}a(n)q^n$, $a(0)\neq0$}
			\If{$C\neq1$} \State record that $f$ is at most $C$ times an eta quotient, and continue with $f/C$ \EndIf
			\State $g_n\gets a(n)/C$ for $0\le n\le M$ \Comment{$g_0=1$}
			\State \textbf{Step 2 (logarithmic derivative)} \Comment{\eqref{eq:bK}, exact arithmetic}
			\For{$K=1$ \textbf{to} $M$}
			\State $b_K\gets K g_K-\sum_{i=1}^{K-1}b_i\,g_{K-i}$
			\EndFor
			\State \textbf{Step 3 (product exponents)} \Comment{\eqref{eq:cn}}
			\For{$n=1$ \textbf{to} $M$}
			\State $c_n\gets-\frac1n\sum_{d\mid n}\mu(n/d)\,b_d$
			\EndFor
			\State \textbf{Step 4 (eta exponents)} \Comment{\eqref{eq:rn}}
			\For{$n=1$ \textbf{to} $M$}
			\State $r_n\gets\sum_{d\mid n}\mu(n/d)\,c_d$
			\EndFor
			\State $I\gets\{n\le M : r_n\neq0\}$
			\If{some $r_n\notin\mathbb{Z}$ \textbf{or} $\sum_{n\in I}n\,r_n\neq24h$}
			\State \textbf{return} ``not an eta quotient with support in $[1,M]$''
			\EndIf
			\State \textbf{Step 5 (modular form data)}
			\State $k\gets\frac12\sum_{n\in I}r_n$ \Comment{weight}
			\State $N\gets\lcm\bigl(\lcm(I),\den(\frac1{24}\sum_{n\in I}r_n/n)\bigr)$\quad \textbf{if} $k\notin\mathbb{Z}$ \textbf{then} $N\gets\lcm(N,4)$ \Comment{\eqref{eq:minimallevel}}
			\State $D\gets(-1)^k\prod_{n\in I}n^{|r_n|}$ if $k\in\mathbb{Z}$, else $D\gets8\prod_{n\in I}n^{|r_n|}$ \Comment{character $\kro{D}{\cdot}$}
			\State $\mathrm{hol}\gets\bigl[\sum_{n\in I}\gcd(c,n)^2r_n/n\ge0$ for all $c\mid N\bigr]$ \Comment{\Cref{cor:level}}
			\State $B\gets\lfloor k\,N\prod_{p\mid N}(1+1/p)/12\rfloor$ \Comment{Sturm bound, meaningful if $k>0$ and hol}
			\State \textbf{Step 6 (output)}
			\State \textbf{Return} $\{(n,r_n)\}_{n\in I}$, $k$, $N$, $D$, hol, $B$, and whether $h+M\ge B$
			\EndProcedure
		\end{algorithmic}
	\end{breakablealgo}
	
	The algorithm needs $O(M^2)$ arithmetic operations, coming from the recursion in Step~2. Steps~3 and~4 need only $\sum_{n\le M}d(n)=O(M\log M)$ operations. If $k\le0$ and $F_M$ is not constant, then $F_M$ is not a
	holomorphic modular form, as $M_k=0$ for $k<0$ and $M_0=\mathbb{C}$.
	
	\begin{example}
		\label[example]{ex:worked}
		Consider $h=1$ and the coefficients
		\begin{equation}
			[a(0),a(1),\dots,a(19)]
			=[1,-2,-2,4,0,4,0,-8,-5,0,14,-8,0,0,0,16,2,10,-34,0],
		\end{equation}
		i.e.\ the $q$-series
		\begin{equation}
			\begin{aligned}
				F(z) ={}& q-2q^2-2q^3+4q^4+4q^6-8q^8-5q^9+14q^{11}-8q^{12}\\
				&+16q^{16}+2q^{17}+10q^{18}-34q^{19}+O(q^{21}).
			\end{aligned}
		\end{equation}
		We look for exponents $r_\delta$ with $F(z)=\prod_\delta\eta(\delta z)^{r_\delta}$.
		
		\textbf{Step 1.} Here $C=a(0)=1$, so
		$F=qG$ with
		\begin{equation}
			G=1-2q-2q^2+4q^3+4q^5-8q^7-5q^8+14q^{10}-8q^{11}+16q^{15}+2q^{16}+10q^{17}-34q^{18}+O(q^{20}),
		\end{equation}
		and $M=19$. From this we can determine $r_1,\dots,r_{19}$.
		
		\textbf{Step 2.} The recursion \eqref{eq:bK} gives, for $K=1,\dots,19$,
		\begin{align}
			(b_K)=(-2,-8,-8,-24,-12,-32,-16,-72,-26,-48,\\-24,-96,-28,-64,-48,-168,-36,-104,-40).
		\end{align}
		
		\textbf{Step 3.} By \eqref{eq:cn}, for $n=1,\dots,19$,
		$
		(c_n)=(2,3,2,4,2,3,2,6,2,3,2,4,2,3,2,6,2,3,2).
		$
		(One can check directly that $b_K=-\sum_{n\mid K}nc_n$.  E.g.\
		$b_4=-(1\cdot2+2\cdot3+4\cdot4)=-24$.)
		
		\textbf{Step 4.} By \eqref{eq:rn},
		$
		r_1=2,\quad r_2=1,\quad r_4=1,\quad r_8=2,\quad r_n=0$ for all other $n \leq 19$.
		For instance $r_8=c_8-c_4=6-4=2$ and $r_{16}=c_{16}-c_8=0$. The consistency
		condition $\sum nr_n=2+2+4+16=24=24h$ holds.
		
		\textbf{Step 5.} Hence the eta quotient/product candidate is
		\begin{equation}
			F(z)=\eta(z)^2\,\eta(2z)\,\eta(4z)\,\eta(8z)^2 .
		\end{equation}
		Its
		weight is $k=\frac12(2+1+1+2)=3$. Since
		$\frac1{24}\sum r_n/n=\frac1{24}(2+\frac12+\frac14+\frac14)=\frac18$, the level is
		$N=\lcm(8,8)=8$, and indeed $\sum\frac8\delta r_\delta=16+4+2+2=24$. The character
		is $\kro{-2\cdot4\cdot8^2}{\cdot}=\kro{-512}{\cdot}=\kro{-8}{\cdot}$. By
		\eqref{eq:ordcusp} the orders at the cusps $c=1,2,4,8$ of $\Gamma_0(8)$ are
		$1,\frac12,\frac12,1$, all positive (and summing to $3=k\psi(8)/12$, in
		accordance with \eqref{eq:valence}). Thus
		$\eta(z)^2\eta(2z)\eta(4z)\eta(8z)^2\in S_3\bigl(\Gamma_0(8),\kro{-8}{\cdot}\bigr)$.\\[0.3cm]
		\textbf{Certification.} The Sturm bound is $B=\lfloor3\cdot12/12\rfloor=3\le h+M=20$. So if
		the given series is known to be the expansion of an element of
		$M_3(\Gamma_0(8),\kro{-8}{\cdot})$, \Cref{cor:sturm} proves that it equals
		$\eta(z)^2\eta(2z)\eta(4z)\eta(8z)^2$. This is  \href{https://www.lmfdb.org/ModularForm/GL2/Q/holomorphic/8/3/d/a/}{\texttt{Newform 8.3.d.a}} on the \texttt{LMFDB} \cite{lmfdb}.
	\end{example}
	
	\section{Weight of modular forms from Fourier coefficients}
	\label{sec:weights}
	
	\begin{any}
		Verification that a function is a modular form i.e. that it belongs to a space of modular forms determined by a weight, a level and a multiplier system or character cannot be certified from finitely many Fourier coefficients alone. Instead, we proceed in three steps.
		\begin{itemize}
			\item[(a)] We estimate the weight $k$ from the growth of the Fourier coefficients, which is the subject of this section.
			\item[(b)] We determine the unique eta quotient that matches the given coefficients, if there is one, with the algorithm of \Cref{sec:computing}.
			\item[(c)] We certify the identification with the Sturm bound of \Cref{thm:sturm} once the space $M_k(\Gamma_0(N),\chi)$ is known.
		\end{itemize}
	\end{any}
	\begin{remark}
		Note that Step (b) does not need (a), since the exact algorithm returns the weight of the eta quotient it finds. Step (a) is needed whenever the data do not come from a single eta quotient, for example in the following cases.
		\begin{itemize}
			\item The eta structures of \Cref{additionalnotation}, which are linear combinations of eta quotients.
			\item The Eisenstein series $E_4$, which by \eqref{eq:E4eta} is a sum of two eta quotients.
		\end{itemize}
	\end{remark}
	\begin{any}
		Not all eta products and eta quotients are modular forms, but all of them have $q$-expansions, and for those that are not modular it makes no sense to speak of weight in the sense of \Cref{def:multiplier}. Even then, the growth of the Fourier coefficients is a good indicator of the weight. For modular forms the growth determines the weight, as we review in \Cref{subsec:growthgeneral} and \Cref{subsec:DelignBound}, and for every eta quotient \Cref{thm:etagrowth} computes it exactly from the exponents $r_\delta$. This growth is the notion of weight we work with in this section.
	\end{any}
	\subsection{Growth of Fourier coefficients of modular forms}
	\label{subsec:growthgeneral}
	
	\begin{any}[Growth regimes]
		Throughout this section let  $f=\sum_{n\geq h}a(n)q^n$, for some integer $h$. For holomorphic modular forms $h \geq 0$. Let
		\begin{equation}
			\label{eq:S2}
			Q(f;X)\coloneqq \sum_{0<n\le X}|a(n)|^2,\ \
			\sigma(f)\coloneqq \lim_{X\to\infty}\frac{\log Q(f;X)}{\log X}
		\end{equation}
		denote the mean square of the coefficients and its growth exponent, when the limit exists.\footnote{The mean square of the coefficients is technically $Q(f;X)/X$, which has growth exponent
			$\sigma(f)-1$, but we work with the un-normalized sum $Q(f;X)$, so that $\sigma(f)=k$
			for cusp forms.}
	\end{any}
	
	\begin{theorem}[Growth of coefficients of holomorphic modular forms]
		\label{thm:growthhol}
		Let $\Gamma\subseteq\slz$ have finite index, let $k>0$ and let
		$0\neq f\in M_k(\Gamma,v)$ with a unitary multiplier system $v$. Let $a(n)$ denote the coefficients of the expansion at $\infty$.
		\begin{enumerate}
			\item[(1)] \textbf{(Hecke bound)} If $f$ is a cusp form, then $a(n)=O(n^{k/2})$.
			\item[(2)] \textbf{(Rankin--Selberg)} If $f$ is a cusp form, then
			$Q(f;X)=c_f\,X^{k}\,(1+o(1))$ with $c_f>0$ proportional to the Petersson norm of $f$. In particular $\sigma(f)=k$. For $\Gamma=\slz$ the error term is $O(X^{k-\frac25})$.
			\item[(3)] \textbf{(Eisenstein part)} If $\Gamma=\Gamma_0(N)$, $v=\chi$ is a character, $k\ge1$ is an integer and $f$ is not a cusp form, let $f=E+F$ with $E\neq 0$ in the Eisenstein subspace and $F\in S_k(\Gamma_0(N),\chi)$. Then $a(n)=O(n^{k-1+\varepsilon})$ for every $\varepsilon>0$ (and $O(n^{k-1})$ if $k>2$), and for $k>2$ one has $|a(n)|\gg n^{k-1}$ for infinitely many $n$ and $Q(f;X)\asymp X^{2k-1}$, so $\sigma(f)=2k-1$.\footnote{For positive functions $A(X)$ and $B(X)$, we say that $A(X)\asymp B(X)$ (or $A(X)$ has order of magnitude $B(X)$) if there are
				constants $c_1,c_2>0$, independent of $X$, such that $c_1B(X)\le A(X)\le c_2B(X)$
				for all sufficiently large $X$.}
		\end{enumerate}
	\end{theorem}
	
	See Appendix \ref{prf:growthhol} for proof.

	Statements (1) and (2) hold for every congruence subgroup. Statement (3) is stated for $\Gamma_0(N)$ with a character because the Eisenstein subspace is then spanned by explicit series whose coefficients are twisted divisor sums. It extends to every congruence subgroup. If $\Gamma\supseteq\Gamma(N)$ and $f=\sum a(n)q^{n/N}$, then $f(Nz)=\sum a(n)q^n$ lies in $M_k(\Gamma_1(N^2))=\bigoplus_\chi M_k(\Gamma_0(N^2),\chi)$. The upper bound then follows by applying (3) to each character component. For $k>2$ the lower bound follows from $Q(f;X)\asymp X^{2k-1}$, which holds for any nonzero Eisenstein part by the regularised Rankin--Selberg method, because together with $a(n)=O(n^{k-1})$ it forces $|a(n)|\gg n^{k-1}$ infinitely often.
	
	\begin{corollary}
		\label[corollary]{cor:weightdichotomy}
		Let $f\in M_k(\Gamma_0(N),\chi)$ be non-zero with $k>2$ (or $f$ a cusp form). Then the mean-square exponent $\sigma=\sigma(f)$ of \eqref{eq:S2} exists and
		\begin{equation}
			k=\sigma\quad\text{if $f$ is a cusp form},\ \
			k=\frac{\sigma+1}2\quad\text{otherwise}.
		\end{equation}
		In particular, from the coefficients alone one always has $k\in\{\sigma,\frac{\sigma+1}2\}$. If $\sigma\ge1$ this gives $\frac{\sigma+1}{2}\le k\le\sigma$.
	\end{corollary}
	
	\begin{remark}
		\label[remark]{rmk:dichotomy}
		\begin{enumerate}
			\item The ambiguity in \Cref{cor:weightdichotomy} at the level of growth rates is due to the fact that a cusp form of weight $2k-1$ and an Eisenstein series of weight $k$ have coefficients of the same size $n^{k-1}$. It is resolved by the \emph{fluctuations} of the normalised prime coefficients. For an Eisenstein series these converge to finitely many values (e.g.\ $a(p)/(a(1)p^{3})=240(1+p^{-3})/240\to1$ for $E_4$), whereas for a cuspidal eigenform $a(p)/p^{(k-1)/2}=2\cos\theta_p$ is equidistributed with respect to the Sato--Tate measure, as proven in \cite{blght2011} for forms without CM. Moreover only cusp forms have infinitely many sign changes in $a(p)$ for real coefficients and trivial character.
			\item The quantity $\sigma$ is a property of the whole sequence and is insensitive to linear combinations. Unlike the prime-by-prime Deligne estimate of \Cref{subsec:DelignBound}, it gives the exact weight also for cusp forms that are not eigenforms, and for forms whose prime coefficients vanish identically, such as the forms $\eta(8z)^3$ and $\eta(24z)$ of \Cref{ex:basicetaquotients}. In practice we estimate $\sigma$ by the local slope $\log\bigl(Q(f;X)/Q(f;X/4)\bigr)/\log 4$. See \Cref{tab:weightestimates}.
			\item The restriction $k>2$ is needed for the Eisenstein part. For $k=1$ both regimes give $\sigma=1$, and for $k=\frac12$ every form is a linear combination of unary theta series by the theorem of Serre and Stark \cite{serrestark1977}, and the coefficients of these series are bounded and supported on (multiples of) squares, so $\sigma=\frac12=k$ although $\theta(z)=\sum_{n\in\Z}q^{n^2}$ is not cuspidal.
			\item For half-integral weight cusp forms the coefficients are not multiplicative, and pointwise bounds are much harder. The best known bound is $a(n)\ll n^{k/2-1/4-1/28+\varepsilon}$ for squarefree $n$ \cite{iwaniec1987}, while the conjectured bound is $n^{k/2-1/2+\varepsilon}$. The mean square $\sigma=k$ of \Cref{thm:growthhol}(2) is unaffected.
		\end{enumerate}
	\end{remark}
	
	The third regime is that of functions with poles at cusps. If $f$ is weakly holomorphic in the sense of \Cref{def:multiplier} with a pole at some cusp, then its coefficients grow like $\exp(C\sqrt n)$ for some $C>0$. This is the Hardy--Ramanujan--Rademacher circle method \cite{hardyramanujan1918, rademacher1937}, extended to subgroups of $\slz$ by Zuckerman \cite{zuckerman1939}. The prototypical case is the partition function, $1/\eta(z)=q^{-1/24}\sum_{n\ge0}p(n)q^n$, where \cite{hardyramanujan1918, andrews1976}
	\begin{equation}
		\label{eq:hardyramanujan}
		p(n)\sim\frac{1}{4\sqrt3\,n}\exp\Bigl(\pi\sqrt{\tfrac{2n}{3}}\Bigr).
	\end{equation}
	In the next subsection we make this explicit for every eta quotient. The upshot is the following trichotomy', which we use as the functional definition of ``weight from data''.
	\begin{center}
		\resizebox{\linewidth}{!}{%
			\begin{tabular}{|l|l|l|}
				\hline
				\textbf{Type of $\boldsymbol{f}$} & \textbf{Growth of $\boldsymbol{a(n)}$} & \textbf{Weight from Data}\\
				\hline
				cusp form & $\sigma(f)=k$, for eigenforms $|a(p)|\le 2p^{(k-1)/2}$ & $k=\sigma$\\
				\hline
				holomorphic, not cuspidal ($k>2$) & $|a(n)|\ll n^{k-1}$, $\sigma(f)=2k-1$ & $k=(\sigma+1)/2$\\
				\hline
				pole at a cusp & $\log|a(n)|\sim4\pi\sqrt{\mu n}$, see \eqref{eq:etaasymp} & $k$ from the power $n^{k/2-3/4}$\\
				\hline
		\end{tabular}}
	\end{center}
	
	\subsection{Growth of the Fourier coefficients of eta quotients}
	\label{subsec:etagrowth}

	Every eta quotient $f=\prod_{\delta\mid N}\eta(\delta z)^{r_\delta}$ transforms like a modular form of weight $k_f=\frac12\sum_\delta r_\delta$ for $\Gamma_0(N)$. It is weakly holomorphic in the sense of \Cref{def:multiplier}, and its multiplier system is the product of the multipliers $\vf^{(\delta)}$ of \Cref{lem:etacong}. This holds whether or not it satisfies the conditions of \Cref{thm:Ligozatcrit,thm:halfintegral}, which are only needed to make the multiplier a character on $\Gamma_0(N)$. So the size of its coefficients is governed by its behaviour at the cusps, and this is computable from the exponents. For $c\ge1$ let\footnote{Here we assume that $N$ is minimal, i.e. $N=N_f$, the one associated with the modularity of $f$ from~\eqref{eq:minimallevel}.}
	\begin{equation}
		\label{eq:nuc}
		\nu_c(f)\coloneqq \frac1{24}\sum_{\delta\mid N}\frac{\gcd(c,\delta)^2\,r_\delta}{\delta},
		\qquad
		\mu(f)\coloneqq \max_{c\mid N}\Bigl(-\frac{\nu_c(f)}{c^2}\Bigr).
	\end{equation}
	By \eqref{eq:ordcusp}, $\ord_{a/c}(f)=w_N(c)\,\nu_c(f)$ for $c\mid N$, so $\nu_c(f)$ is the order of $f$ at the cusp $a/c$ up to the positive width factor. In particular $\nu_N(f)=h_f$. Since $\nu_c$ only depends on $\gcd(c,N)$, the maximum over all $c\ge1$ equals the maximum over $c\mid N$.
	
	\begin{theorem}[Growth of the coefficients of an eta quotient]
		\label{thm:etagrowth}
		Let $f=\prod_{\delta\mid N}\eta(\delta z)^{r_\delta}$ be an eta quotient of weight $k=k_f$, with expansion $f=\sum_{n\in h_f+\Z}a(n)q^n$, and let $\mu=\mu(f)$ be as in \eqref{eq:nuc}.
		\begin{enumerate}
			\item If $\mu\le0$, i.e.\ $\nu_c(f)\ge0$ for all $c\mid N$, then $f$ is holomorphic at all cusps and has polynomially bounded coefficients. In this case $f$ is a holomorphic modular form of weight $k$ and \Cref{thm:growthhol} applies. If $\nu_c(f)>0$ for all $c$, $f$ is a cusp form and $\sigma(f)=k$. If $\nu_c(f)=0$ for some $c$ (and $k>2$, and $f$ satisfies the hypotheses of \Cref{thm:Ligozatcrit}, so that \Cref{thm:growthhol}(3) applies), then $\sigma(f)=2k-1$. In particular $\mu\le0$ forces $k>0$ unless $f=1$, as $M_k=0$ for $k<0$ and $M_0=\mathbb{C}$.
			\item If $\mu>0$, then
			\begin{equation}
				\limsup_{n\to\infty}\frac{\log|a(n)|}{\sqrt n}=4\pi\sqrt{\mu}.
			\end{equation}
			If moreover the maximum in \eqref{eq:nuc} is attained only at $c=1$, i.e.\ $\mu=-\nu_1(f)=-\frac1{24}\sum_\delta r_\delta/\delta$, then
			\begin{equation}
				\label{eq:etaasymp}
				a(n)\;\sim\;2\pi\prod_{\delta}\delta^{-r_\delta/2}\Bigl(\frac{n}{\mu}\Bigr)^{\frac{k-1}2}I_{k-1}\bigl(4\pi\sqrt{\mu n}\bigr)
				\;\sim\;\frac{\prod_\delta\delta^{-r_\delta/2}}{\sqrt2}\;\mu^{\frac14-\frac k2}\;n^{\frac k2-\frac34}\;e^{4\pi\sqrt{\mu n}},
			\end{equation}
			where $I_\nu$ is the modified Bessel function of the first kind and $n$ runs over $h_f+\Z$. If the maximum is attained at some $c>1$, the leading terms come with roots of unity $e^{-2\pi\I nh/c}$ (Kloosterman-type sums), so $a(n)$ oscillates in sign with the same exponential envelope.
		\end{enumerate}
	\end{theorem}
	
	\begin{proof}
		Sketched in Appendix \ref{prf:etagrowth}.
	\end{proof}
	
	\begin{remark}
		\label[remark]{rmk:etagrowth}
		\begin{enumerate}
			\item \Cref{thm:etagrowth} is a test of holomorphy at \emph{all} cusps that only uses the coefficients at $\infty$. Polynomial growth means that $f$ is holomorphic at all cusps, and growth like $\exp(C\sqrt n)$ means that $f$ has a pole at some cusp. For eta quotients satisfying \Cref{thm:Ligozatcrit} it agrees with \Cref{cor:level}, since $\ord_{a/c}(f)$ and $\nu_c(f)$ have the same sign. For instance the eta quotient $\eta(2z)^{24}/\eta(z)^{24}=q+24q^2+300q^3+\dots$ from \Cref{additionalnotation} is holomorphic at $\infty$ but $\nu_1=\frac1{24}(12-24)<0$, and its coefficients grow like $e^{4\pi\sqrt{n/2}}$.
			\item Even in the exponential regime, the weight is visible in the power $n^{k/2-3/4}$ of \eqref{eq:etaasymp}. If $\mu$ is known, fitting $\log|a(n)|-4\pi\sqrt{\mu n}\approx B\log n+C$ gives $k\approx2B+\frac32$, and \Cref{tab:weightestimates} lists the resulting estimates.
			\item The growth of the coefficients of an \emph{eta structure} $\sum_ia_if_i$ is the maximum of the growths of its summands, unless there are cancellations. For example, by \eqref{eq:E4eta}, $E_4$ is a sum of two eta quotients with $\nu_c\ge0$ which both have order $0$ at some cusp, and $\sigma(E_4)=7$, i.e.\ $k=4$ by \Cref{cor:weightdichotomy}.
		\end{enumerate}
	\end{remark}
	
	\begin{example}[Partitions and relatives]
		\label[example]{ex:partitions}
		\begin{enumerate}
			\item For $f=1/\eta(z)$ we have $k=-\frac12$, $N=1$ and $\nu_1=-\frac1{24}$, so $\mu=\frac1{24}$, and \eqref{eq:etaasymp} reduces to the Hardy--Ramanujan formula \eqref{eq:hardyramanujan}, since $\frac1{\sqrt2}(\frac1{24})^{1/2}=\frac1{4\sqrt3}$ and $4\pi\sqrt{n/24}=\pi\sqrt{2n/3}$.
			\item $f=\eta(2z)/\eta(z)^2=\prod_n\frac{1+q^n}{1-q^n}$ is the generating function of overpartitions \cite{corteellovejoy2004}. Here $k=-\frac12$, $\nu_1=\frac1{24}(\frac12-2)=-\frac1{16}$, $\nu_2/4=0$, so $\mu=\frac1{16}$ (attained at $c=1$), and \eqref{eq:etaasymp} gives $\bar p(n)\sim\frac{1}{8n}e^{\pi\sqrt n}$, where  $\bar{p}(n)$ the $n$th coefficient of $f$.
			\item For $f=\eta(z)/\eta(2z)=q^{-1/24}\prod_n(1+q^n)^{-1}$ we have $k=0$, $\nu_1=\frac1{48}>0$ but $\nu_2/4=-\frac1{96}$, so $\mu=\frac1{96}$ is attained at $c=2$. The coefficients alternate in sign, $a(n) = (-1)^n\,|a(n)|$, with $\log|a(n)|\sim4\pi\sqrt{n/96}=\pi\sqrt{n/6}$.
			\item For $f=\eta(2z)^{-12}$ we have $k=-6$, $\nu_1/1=-\frac14$ and $\nu_2/4=-\frac14$, so the maximum $\mu=\frac14$ is attained at $c=1$ and $c=2$. The two contributions add up for odd $n$ and cancel for even $n$, which explains why the coefficients are supported on odd exponents, as observed in \Cref{ex:basicetaquotients}.
		\end{enumerate}
	\end{example}
	
	\subsection{Growth of coefficients of Hecke eigenforms}
	\label{subsec:hecke}
	\begin{any}[$T_p$ Hecke operator]
		The spaces $M_k(\Gamma_0(N),\chi)$ are finite-dimensional, but a priori they have no preferred basis, and the Fourier coefficients of an arbitrary element need not have any arithmetic meaning. Hecke operators single out a canonical basis. Let $k\in\mathbb{Z}$. For a prime $p\nmid N$ the \emph{Hecke operator} $T_p$ acts on $M_k(\Gamma_0(N),\chi)$ by
		\begin{equation}
			\label{eq:heckeTp}
			T_p\Bigl(\sum_{n\ge0}a(n)q^n\Bigr)=\sum_{n\ge0}\bigl(a(pn)+\chi(p)\,p^{k-1}a(n/p)\bigr)q^n,
		\end{equation}
		where $a(n/p):=0$ if $p\nmid n$. For a prime $p\mid N$ we have $\chi(p)=0$, so the second term is absent, and the resulting operator is \emph{Atkin's operator} $U_p\bigl(\sum_{n\ge0}a(n)q^n\bigr)=\sum_{n\ge0}a(pn)q^n$. It also maps $M_k(\Gamma_0(N),\chi)$ and $S_k(\Gamma_0(N),\chi)$ to themselves and is given by the same double coset as $T_p$ below. 
	\end{any}
	
	\begin{any}[$U_p$ Hecke operator]
		Unlike $T_p$, however, $U_p$ is in general not normal on $S_k(\Gamma_0(N),\chi)$ and need not be diagonalisable on the oldforms, which is why eigenforms of the $U_p$ are described through the theory of newforms below.     
	\end{any}
	
	\begin{any}
		Conceptually, $T_p$ is the double coset operator of $\Gamma_0(N)\bigl(\begin{smallmatrix}1&0\\0&p\end{smallmatrix}\bigr)\Gamma_0(N)$. It averages $f$ over the finitely many cosets of an ``almost symmetry'' of $\Gamma_0(N)$ and produces a new modular form of the same weight and level \cite[Ch.~5]{diamondshurman}. The operators $T_p$, $p\nmid N$, commute with each other, preserve $S_k(\Gamma_0(N),\chi)$ and the Eisenstein subspace, and are normal with respect to the Petersson inner product on $S_k$. Hence both subspaces have bases of simultaneous eigenforms. If $F=\sum_{n\ge0}a(n)q^n$ is an eigenform with $a(1)=1$ (a \emph{normalised eigenform}), then $T_pF=a(p)F$, and for $p\nmid N$
		\begin{align}
			\label{eq:heckemult}
			a(mn)&=a(m)a(n)\ \text{ if }\gcd(m,n)=1,\ \gcd(mn,N)=1,\nonumber\\ 
			a(p^{r+1})&=a(p)a(p^r)-\chi(p)\,p^{k-1}a(p^{r-1}).
		\end{align}    
	\end{any}
	
	\begin{any}
		For newforms in the sense of Atkin--Lehner theory \cite{atkinlehner1970}, which are in addition eigenforms of the operators $U_p$, $p\mid N$, multiplicativity holds for all coprime $m,n$. Multiplicativity can be tested on finitely many coefficients and gives a quick necessary test for an eta quotient to be a Hecke eigenform. The forms $\Delta=\eta(z)^{24}$ and $\eta(z)^2\eta(11z)^2$ of \Cref{ex:basicetaquotients} pass it, and are indeed eigenforms. For half-integral weight the relevant operators are the $T(p^2)$ \cite{shimura1973}.   
	\end{any}

	\begin{example}[The two kinds of eigenforms on $\slz$]
		\label[example]{ex:heckeslz}
        \mbox{}\\[-7mm]
		\begin{enumerate}
			\item $E_k=1-\frac{2k}{B_k}\sum_{n\ge1}\sigma_{k-1}(n)q^n$ ($k\ge4$ even) is an eigenform with eigenvalues $\sigma_{k-1}(p)=1+p^{k-1}$. Normalised, its prime coefficients have size $p^{k-1}$.
			\item $\Delta(z)=\eta(z)^{24}=q-24q^2+252q^3-1472q^4+4830q^5-6048q^6+O(q^7)$ is the non-zero cusp form of smallest weight on $\slz$ ($S_k(\slz)=0$ for $k<12$) and an eigenform. Its coefficients $\tau(n)$ are multiplicative by a theorem of Mordell, and $|\tau(p)|\le2p^{11/2}$ by Deligne's theorem, stated as \Cref{thm:deligne}.
		\end{enumerate}
	\end{example}
	
	So the Eisenstein eigenforms have prime coefficients of size $p^{k-1}$ and the cuspidal ones of size at most $2p^{(k-1)/2}$. The following makes precise the statement that \emph{Hecke eigenforms, more precisely cuspidal ones, have the slowest growth among holomorphic modular forms of a given weight}.
	
	\begin{proposition}[Slowest growth of cuspidal eigenforms]
		\label[proposition]{prop:slowest}
		Let $k\ge2$ be an integer and $0\neq f=\sum a(n)q^n\in M_k(\Gamma_0(N),\chi)$.
		\begin{enumerate}
			\item If $f\in S_k(\Gamma_0(N),\chi)$, then $a(n)=O(n^{\frac{k-1}2+\varepsilon})$ for every $\varepsilon>0$. If $f\notin S_k$ and $k>2$, then $|a(n)|\gg n^{k-1}$ for infinitely many $n$. So for $k>2$, $f\in S_k$ if and only if $a(n)=O(n^{\frac{k-1}2+\varepsilon})$.
			\item Let $k>2$. No non-zero $f\in M_k(\Gamma_0(N),\chi)$ has smaller coefficients on average than a cusp form, that is, $Q(f;X)\gg X^{k}$, with equality of exponents exactly for cusp forms.
			\item For a normalised cuspidal eigenform without complex multiplication, the exponent $\frac{k-1}2$ is attained, in the sense that $|a(p)|\ge p^{(k-1)/2}$ for a set of primes of natural density $\frac23-\frac{\sqrt3}{2\pi}\approx0.391$.
		\end{enumerate}
	\end{proposition}
	
	See Appendix \ref{prf:slowest} for proof.
	
	\begin{any}
		Consequently, the weight estimates from growth come in two kinds. \emph{Assuming that the data come from a cuspidal eigenform}, every single prime coefficient gives a lower bound for $k$ through Deligne's bound, and this bound is sharp by \Cref{prop:kmin}. This is the content of \Cref{subsec:DelignBound}. \emph{Without} any assumption, \Cref{cor:weightdichotomy} confines the weight to $\{\sigma,\frac{\sigma+1}2\}$, the value $\sigma$ (slowest growth) being realised by cusp forms and $\frac{\sigma+1}2$ by forms with an Eisenstein component. If one wrongly assumes a cusp form, the estimate overshoots. For $\eta(z)^{16}/\eta(2z)^8\in M_4(\Gamma_0(2))$ the Deligne estimate gives $k_{\min}(3)=11$, as recorded in \Cref{tab:weightestimates}.    
	\end{any}
	
	\subsubsection{Determining weights using Deligne's bound}
	\label{subsec:DelignBound}
	\begin{theorem}[Deligne, Deligne--Serre]
		\label{thm:deligne}
		Let $k\ge1$ be an integer and let $F=\sum_{n\ge1}a(n)q^n\in S_k(\Gamma_0(N),\chi)$
		be a normalised eigenform of the Hecke operators $T_p$, $p\nmid N$. 
		Then
		\begin{equation}
			\label{eq:deligne}
			|a(p)|\le 2p^{(k-1)/2}\qquad\text{for all primes }p\nmid N.
		\end{equation}
	\end{theorem}
	
	See Appendix \ref{prf:deligne} for proof.

	\begin{remark}[Linear combinations of eigenforms]
		\label[remark]{rmk:delignecomb}
		Given the Hecke operators of \Cref{subsec:hecke}, $S_k(\Gamma_0(N),\chi)$ has a basis of normalized eigenforms of the $T_p$, $p\nmid N$, so the statement presented in \Cref{thm:deligne} is no restriction on the space. It does pose a restriction on the individual form in the following sense. For $F=\sum_ic_iF_i$ with normalized eigenforms $F_i$, \eqref{eq:deligne} only gives $|a(p)|\le2\bigl(\sum_i|c_i|\bigr)p^{(k-1)/2}$. Cancellations among the $c_ia_i(p)$ can make $|a(p)|$ much smaller than $p^{(k-1)/2}$, and large $|c_i|$ can make it larger for small $p$. This happens for instance for combinations of eigenforms with complex multiplication by the same field, whose prime coefficients all vanish at the inert primes. The weight estimates below are therefore guaranteed only for eigenforms. For general cusp forms the mean-square exponent of \Cref{cor:weightdichotomy} is the robust replacement, since it is insensitive to such cancellations.
	\end{remark}

	\begin{definition}
		\label[definition]{def:kmin}
		For $F$ as in \Cref{thm:deligne} and a prime $p\nmid N$ with $a(p)\neq0$, let
		$k_{\min}(p)$ be the least integer $\kappa$ with $|a(p)|\le2p^{(\kappa-1)/2}$, i.e.
		\begin{equation}
			\label{eq:kmin}
			k_{\min}(p)=\Bigl\lceil 1+\frac{2\log\bigl(|a(p)|/2\bigr)}{\log p}\Bigr\rceil 
			{\leq k}.
		\end{equation}
	\end{definition}
	
	\begin{proposition}
		\label[proposition]{prop:kmin}
		In the situation of \Cref{def:kmin}, we set $a(p)=2p^{(k-1)/2}\cos\theta_p$ with
		$\theta_p\in[0,\pi]$, which is possible by \eqref{eq:deligne}. Then
		\begin{equation}
			k_{\min}(p)=k-\Bigl\lfloor\frac{-2\log|\cos\theta_p|}{\log p}\Bigr\rfloor\le k,
		\end{equation}
		and $k_{\min}(p)<k$ if and only if $|\cos\theta_p|\le p^{-1/2}$, equivalently
		$|a(p)|\le2p^{(k-2)/2}$. In particular $k=\max_{p}k_{\min}(p)$, the maximum being
		attained at every prime with $|\cos\theta_p|>p^{-1/2}$.
	\end{proposition}

	See Appendix \ref{prf:kmin} for proof.

	\begin{remark}
		\Cref{prop:kmin} suggests using $\max_{p\le X}k_{\min}(p)$, rather than an
		average, as the estimator of the weight since it never overshoots (for an eigenform)
		and it is exact as soon as one prime with $|\cos\theta_p|>p^{-1/2}$ has been seen.    
	\end{remark}
	
	\begin{example}[$\Delta(z)=\eta(z)^{24}$]
		\label[example]{ex:deltakmin}
		For $\Delta$ ($k=12$, $N=1$) the first prime coefficients give \Cref{tab:deltakmin}.
		Among the first $100$ primes, $11$ have $k_{\min}(p)<12$ and the mean of
		$k_{\min}(p)/12$ is $0.9875$. For the first $1000$ primes the figures are $36$
		and $0.9967$, and for the first $5000$ primes ($p\le48611$) they are $76$ and
		$0.9987$. In all cases $\min_p k_{\min}(p)=9$ (attained at $p=2$).
	\end{example}
	
	\begin{table}[h]
		\centering
		\begin{tabular}{|c|r|c|}
			\hline
			$p$ & $\tau(p)$ & $k_{\min}(p)$ \\ \hline
			2 & $-24$ & 9 \\ \hline
			3 & $252$ & 10 \\ \hline
			5 & $4830$ & 11 \\ \hline
			7 & $-16744$ & 11 \\ \hline
			11 & $534612$ & 12 \\ \hline
			13 & $-577738$ & 11 \\ \hline
			17 & $-6905934$ & 12 \\ \hline
			19 & $10661420$ & 12 \\ \hline
			23 & $18643272$ & 12 \\ \hline
			29 & $128406630$ & 12 \\ \hline
		\end{tabular}
		\caption{Weights from Deligne's bound for $\Delta(z)$.}
		\label{tab:deltakmin}
	\end{table}
	
	\begin{example}[Eigenform eta products]
		\label[example]{ex:deligneetaprods}
		For the eta products of integral weight that are Hecke eigenforms, \Cref{tab:deligne} lists the first prime $p\nmid N$ with $k_{\min}(p)=k$. In all but two cases this happens for $p\le17$, so a small number of
		coefficients suffices for a correct first estimate of the weight.\footnote{For $\eta(4z)\eta(20z)$ (level $80$) and $\eta(3z)\eta(21z)$ (level $63$) one has $k_{\min}(5)=1$, resp.\ $k_{\min}(7)=1$, but these primes divide the level, where \eqref{eq:deligne} is not asserted. The first primes $p\nmid N$ with $k_{\min}(p)=k$ are $29$ and $37$.} We give two typical cases.
		\begin{enumerate}
			\item $\eta(z)^2\eta(11z)^2\in S_2(\Gamma_0(11))$ has $a(2)=-2$, $a(3)=-1$, $a(5)=1$, $a(7)=-2$, so $k_{\min}=1,0,1,1$, and $a(13)=4$ gives $k_{\min}(13)=2=k$.
			\item The CM form $\eta(z)^2\eta(2z)\eta(4z)\eta(8z)^2\in S_3(\Gamma_0(8),\kro{-8}{\cdot})$ of \Cref{ex:worked} has $a(p)=0$ for $p\equiv5,7\pmod8$, and $k_{\min}(3)=k_{\min}(17)=1$, but $k_{\min}(11)=3=k$.
		\end{enumerate}
		The method requires an eigenform of \emph{integral} weight. For $\eta(8z)^3$ and $\eta(24z)$ all prime coefficients vanish, and the mean-square exponent of \Cref{cor:weightdichotomy} has to be used instead, as in \Cref{tab:weightestimates}.
	\end{example}

	\begin{longtable}{|c|c|c|}
		\caption{\textit{Deligne bounds and Eta Products}}
		\label{tab:deligne}\\
		\hline
		\textbf{Eta Product} & \textbf{Weight} & $\min\{p\nmid N : k_{min}(p) = k\}$ \\
		\hline
		\endfirsthead
		
		\multicolumn{3}{c}%
		{{\tablename\ \thetable{} -- continued from previous page}} \\
		\hline
		\textbf{Eta Product} & \textbf{Weight} & $\min\{p\nmid N : k_{min}(p) = k\}$ \\
		\hline
		\endhead
		
		\hline
		\multicolumn{3}{r}{{Continued on next page}} \\
		\endfoot
		
		\hline
		\endlastfoot
		
		$\eta(z)^{24}$ & 12 & 11 \\
		\hline
		$\eta(z)^8 \eta(2z)^8$ & 8 & 7 \\
		\hline
		$\eta(2z)^{12}$ & 6 & 5 \\
		\hline
		$\eta(z)^6 \eta(3z)^6$ & 6 & 11 \\
		\hline
		$\eta(3z)^8$ & 4 & 7 \\
		\hline
		$\eta(z)^4 \eta(2z)^2 \eta(4z)^4$ & 5 & 13 \\
		\hline
		$\eta(2z)^4 \eta(4z)^4$ & 4 & 7 \\
		\hline
		$\eta(4z)^6$ & 3 & 5 \\
		\hline
		$\eta(z)^4 \eta(5z)^4$ & 4 & 11 \\
		\hline
		$\eta(z)^2 \eta(2z)^2 \eta(3z)^2 \eta(6z)^2$ & 4 & 7 \\
		\hline
		$\eta(2z)^3 \eta(6z)^3$ & 3 & 13 \\
		\hline
		$\eta(6z)^4$ & 2 & 7 \\
		\hline
		$\eta(z)^3 \eta(7z)^3$ & 3 & 2 \\
		\hline
		$\eta(z)^2 \eta(2z) \eta(4z) \eta(8z)^2$ & 3 & 11 \\
		\hline
		$\eta(4z)^2 \eta(8z)^2$ & 2 & 13 \\
		\hline
		$\eta(3z)^2 \eta(9z)^2$ & 2 & 13 \\
		\hline
		$\eta(2z)^2 \eta(10z)^2$ & 2 & 17 \\
		\hline
		$\eta(z)^2 \eta(11z)^2$ & 2 & 13 \\
		\hline
		$\eta(2z) \eta(4z) \eta(6z) \eta(12z)$ & 2 & 11 \\
		\hline
		$\eta(12z)^2$ & 1 & 13 \\
		\hline
		$\eta(z) \eta(2z) \eta(7z) \eta(14z)$ & 2 & 13 \\
		\hline
		$\eta(z) \eta(3z) \eta(5z) \eta(15z)$ & 2 & 11 \\
		\hline
		$\eta(8z) \eta(16z)$ & 1 & 17 \\
		\hline
		$\eta(6z) \eta(18z)$ & 1 & 7 \\
		\hline
		$\eta(4z) \eta(20z)$ & 1 & 29 \\
		\hline
		$\eta(3z) \eta(21z)$ & 1 & 37 \\
		\hline
		$\eta(2z) \eta(22z)$ & 1 & 5 \\
		\hline
		$\eta(z) \eta(23z)$ & 1 & 13 \\
		
	\end{longtable}
	
	We now estimate weights from the first $4000$ Fourier coefficients (resp.\ $3000$ in the exponential regime) of the examples of \Cref{sec:etaprods}, using only the coefficients. All numbers in this subsection were computed in exact integer arithmetic, and are collected in \Cref{tab:weightestimates}.
	
	\begin{example}[$E_4$]
		\label[example]{ex:E4weight}
		Consider $E_4=1+240\sum\sigma_3(n)q^n$ which is not a cusp form. After normalising by the first coefficient, $1+\log(a(p)/a(1))/\log p=1+\log(1+p^3)/\log p$ equals $4.005$ for $p=5$ and $4.000$ for $p=101$, i.e.\ $k-1=3$ is the exponent of $|a(p)|$. Without normalising, $1+\log a(n)/\log n$ is still $4.68$ at $n=4000$, since the constant $240$ decays only like $1/\log n$. Growth exponents should therefore be computed from ratios (slopes) rather than single coefficients. The mean square gives $\sigma=6.998$ for $X=4000$, so $k=\frac{\sigma+1}2=4.00$ by \Cref{cor:weightdichotomy}, whereas if one assumed that $E_4$ were a cusp form, \Cref{cor:weightdichotomy} would give $k=\sigma\approx7$. This is excluded by the clustering $a(p)/(240p^3)\to1$ discussed in \Cref{rmk:dichotomy}. Exactly the same values are obtained for its two eta quotient summands $\eta(z)^{16}/\eta(2z)^8$ and $\eta(2z)^{16}/\eta(z)^8$ in \eqref{eq:E4eta}, both with $\mu=0$ (order $0$ at one cusp).
	\end{example}
	
	\begin{example}[$\eta$ and $1/\eta$]
		\label[example]{ex:etaweight}
		\begin{enumerate}
			\item By Euler's pentagonal number theorem \cite{andrews1976},
			\begin{equation}
				\label{eq:etapentagonal}
				\eta(z)=q^{1/24}\sum_{m\in\Z}(-1)^mq^{m(3m-1)/2}    
			\end{equation}
			has coefficients in $\{0,\pm1\}$, supported on a set of density zero. No prime coefficient carries information (in the variable $q^{1/24}$, i.e.\ for $\eta(24z)$, all $a(p)$ vanish). Yet $Q(\eta;X)$ counts the pentagonal numbers up to $X$, which is $\sim\sqrt{8X/3}$, so $\sigma=\frac12=k$ exactly as for a cusp form, in accordance with \Cref{rmk:etaweight}. Numerically $\sigma\approx0.507$ at $X=4000$.
			\item By \Cref{ex:partitions}, $1/\eta(z)$ has $\mu=\frac1{24}>0$, so it is not holomorphic at the cusp, and \Cref{cor:weightdichotomy} does not apply. The ratio of $p(n)$ to the Bessel form of \eqref{eq:etaasymp} is $1.000002$ at $n=100$ and $1$ to six digits at $n=1000$. Fitting the residual $\log p(n)-4\pi\sqrt{n/24}$ against $\log n$ gives $k\approx-0.49$. This is close to the true value $k=-\frac12$.
		\end{enumerate}
	\end{example}
	
	\begin{table}[h]
		\centering
		\resizebox{\linewidth}{!}{%
			\begin{tabular}{|l|l|c|c|c|c|}
				\hline
				$\boldsymbol{f}$ & \textbf{Type} & $\boldsymbol{k}$ & $\boldsymbol{\mu(f)}$ & \textbf{Estimator} & \textbf{Estimate}\\
				\hline
				$E_4$ & Eisenstein & $4$ & -- & $(\sigma+1)/2$ & $3.999$\\
				\hline
				$\eta(z)^{16}\eta(2z)^{-8}$ & holomorphic, non-cuspidal & $4$ & $0$ & $(\sigma+1)/2$ & $3.999$\\
				& & & & $\max_{p\le 400} k_{\min}(p)$ & $11$ (wrong)\\
				\hline
				$\eta(z)$ & cusp form & $\frac12$ & $-\frac1{24}$ & $\sigma$ & $0.507$\\
				\hline
				$\eta(8z)^3$ & cusp form, $a(p)=0$ & $\frac32$ & $-\frac{1}{64}$ & $\sigma$ & $1.501$\\
				\hline
				$\eta(z)^{24}=\Delta$ & cuspidal eigenform & $12$ & $-1$ & $\sigma$, $\max k_{\min}$ & $12.05$, $12$ ($p=11$)\\
				\hline
				$\eta(z)^2\eta(11z)^2$ & cuspidal eigenform & $2$ & $-\frac{1}{121}$ & $\sigma$, $\max k_{\min}$ & $1.999$, $2$ ($p=13$)\\
				\hline
				$\eta(2z)^{12}$ & cuspidal eigenform & $6$ & $-\frac14$ & $\sigma$, $\max k_{\min}$ & $5.965$, $6$ ($p=5$)\\
				\hline
				$\eta(z)^2\eta(2z)\eta(4z)\eta(8z)^2$ & CM eigenform & $3$ & $-\frac1{64}$ & $\sigma$, $\max k_{\min}$ & $2.969$, $3$ ($p=11$)\\
				\hline
				$\eta(4z)^3\eta(12z)$ & cusp form, not eigenform & $2$ & $-\frac{1}{144}$ & $\sigma$, $\max k_{\min}$ & $2.011$, $2$ ($p=5$)\\
				\hline
				$1/\eta(z)$ & pole at $\infty$ & $-\frac12$ & $\frac1{24}$ & fit, $\mu$ known & $-0.49$\\
				\hline
				$\eta(2z)/\eta(z)^2$ & pole at $0$ & $-\frac12$ & $\frac1{16}$ & fit, $\mu$ known & $-0.49$\\
				\hline
				$\eta(z)/\eta(2z)$ & pole at $\infty$ ($c=2$) & $0$ & $\frac1{96}$ & fit, $\mu$ known & $0.01$\\
				\hline
				$\eta(2z)^{-12}$ & poles, tie $c=1,2$ & $-6$ & $\frac14$ & fit, $\mu$ known & $-5.91$\\
				\hline
				$\eta(z)^{-24}=1/\Delta$ & pole at $\infty$ & $-12$ & $1$ & fit, $\mu$ known & $-11.84$\\
				\hline
		\end{tabular}}
		\caption{Weight estimates from Fourier coefficients. $\sigma$ is the local slope $\log(Q(X)/Q(X/4))/\log4$ at $X=4000$, and $\max k_{\min}$ is over primes $p\le400$, $p\nmid N$, with the first prime attaining it in brackets. In the exponential regime, ``fit, $\mu$ known'' fits $\log|a(n)|-4\pi\sqrt{\mu n}\approx B\log n+C$ for $1000\le n\le3000$, and then $k=2B+\frac32$.}
		\label{tab:weightestimates}
	\end{table}
	
	\begin{example}[Eta quotients]
		\label[example]{ex:etaquoweight}
		\Cref{tab:weightestimates} illustrates the three regimes of \Cref{thm:etagrowth}.
		\begin{enumerate}
			\item \textbf{Cusp forms} ($\mu<0$). For the eigenforms $\Delta$, $\eta(z)^2\eta(11z)^2$, $\eta(2z)^{12}$ and the CM form of \Cref{ex:worked}, both the Deligne estimate and the mean square recover $k$. For $\eta(4z)^3\eta(12z)\in S_2(\Gamma_0(144),\kro{12}{\cdot})$, which is \emph{not} an eigenform ($a(5)=-3$ and $a(25)=-13\neq a(5)^2-\chi(5)\cdot5=14$), the Deligne estimate happens to give the right answer but is not guaranteed to, as explained in \Cref{rmk:delignecomb}, while $\sigma=2.01$ is. For $\eta(8z)^3$ the Deligne estimate is not available at all and $\sigma=1.501$.
			\item \textbf{Holomorphic, non-cuspidal} ($\mu=0$). For $\eta(z)^{16}/\eta(2z)^8$ we have $\nu_1=\frac12$, $\nu_2=0$, and $\sigma=6.998$ gives $k=4$. Applying the cusp-form estimate of \Cref{subsec:DelignBound} to this form gives $k_{\min}(3)=11$, which shows that the hypothesis of \Cref{thm:deligne} cannot be dropped.
			\item \textbf{Poles at cusps} ($\mu>0$). For the five weakly holomorphic examples the coefficients grow like $e^{4\pi\sqrt{\mu n}}$, and the subleading power $n^{k/2-3/4}$ still determines $k$ to within about $0.2$ if $\mu$ is known, and $\mu$ can be computed from the exponents by \eqref{eq:nuc}. For $\eta(2z)^{-12}$ the two cusps $c=1,2$ tie, and $a(n)$ is twice the single-cusp prediction \eqref{eq:etaasymp}, as explained in \Cref{ex:partitions}. For $\eta(z)/\eta(2z)$ the dominant cusp is $c=2$ and $a(n)$ alternates in sign.
		\end{enumerate}
	\end{example}

	\subsection{Towards machine learning modular forms with eta functions}
	
\begin{figure}[ht]
		\centering
		\includegraphics[width=1.\linewidth]{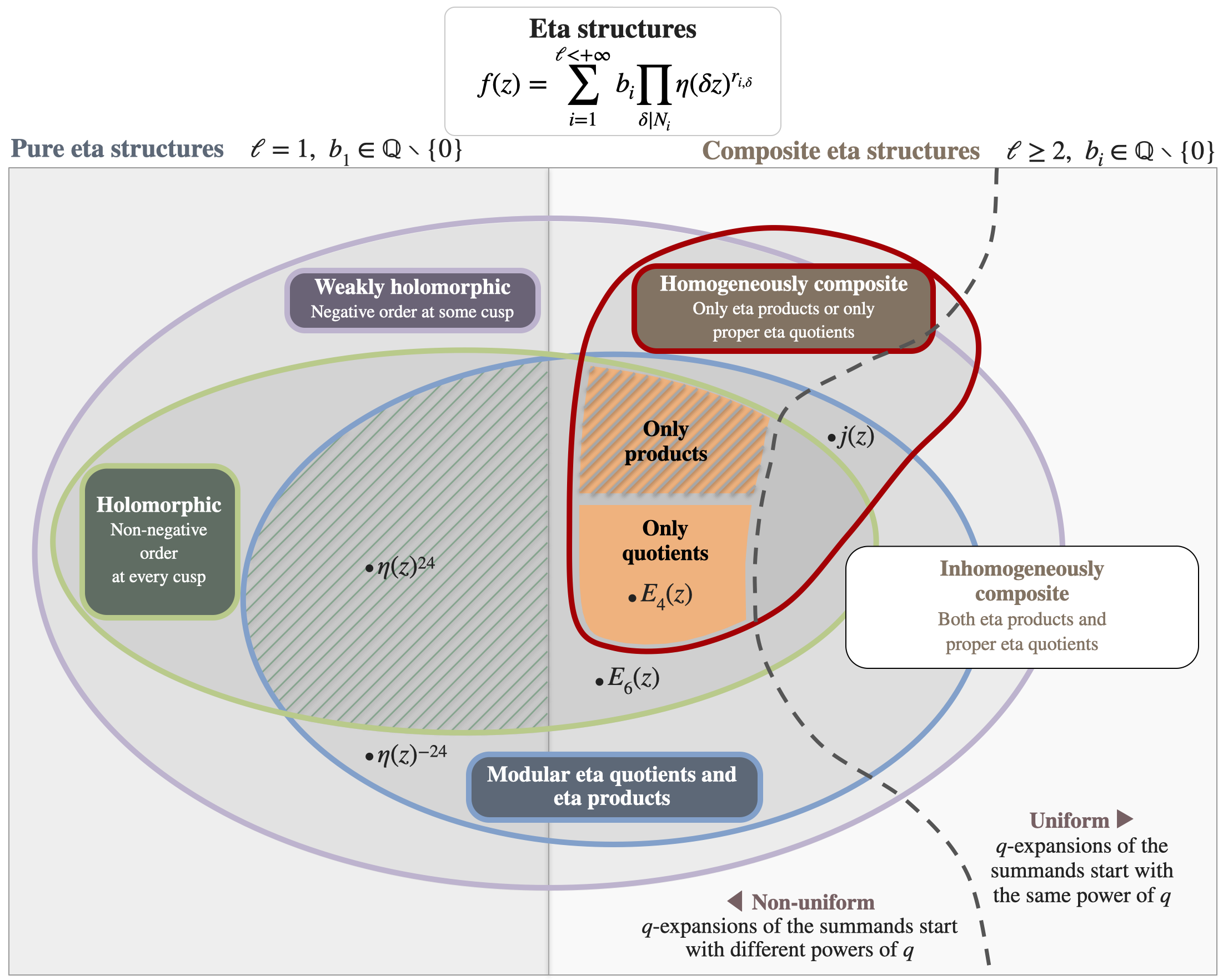}
		\caption{Landscape of the problem. The hatched regions represent the scope of this paper.}
		\label{fig:bigpicture}
	\end{figure}

	\begin{notation}
		\label[notation]{additionalnotation}
		In view of the machine learning applications of this project, we introduce the
		following terminology.
		\begin{enumerate}
			\item An \emph{eta structure} is a finite linear combination
			\begin{equation}
				\label{eq:etastructure}
				f(z)=\sum_{i=1}^{\ell}b_i\,f_i(z),\qquad
				f_i(z)=\prod_{\delta\mid N_i}\eta(\delta z)^{r_{i,\delta}},\qquad
				b_i\in\mathbb{Q}\smallsetminus\{0\},\ 1\leq\ell<\infty,
			\end{equation}
			of distinct eta quotients $f_1,\dots,f_\ell$. This does not include any modularity condition.
			
			\item An eta structure is \emph{pure} if $\ell=1$. These are the eta quotients of
			\Cref{def:etaquo} (up to the constant $b_1$). It is \emph{composite} if $\ell\ge2$.
			\item An eta structure is \emph{modular of level $N$ and weight $k$} if it lies
			in $M_k(\Gamma_0(N),v)$
			\footnote{or $M_k(\Gamma_1(N))$, but we have chosen to work only with $\Gamma_0(N)$ here.} for some character $v$.
			For example, $\eta(z)^{24}\in M_{12}(\slz)$.
			\item An eta structure is meromorphic on  $\Hup$. If the eta structure is modular, it is \emph{weakly holomorphic} with at most finitely many poles. 
			Example: $\eta(2z)^{-12}=q^{-1}+12q+90q^3+520q^5+2535q^7+10908q^9+O(q^{11})$
			from \Cref{ex:basicetaquotients}. 
			We say that the eta structure is \emph{holomorphic} if it is modular and has non-negative order at \emph{every} cusp. Holomorphy at
			$\infty$ alone, i.e.\ the absence of negative powers of $q$ in the
			$q$-expansion, is necessary but not sufficient. For example, $\eta(2z)^{24}/\eta(z)^{24}
			=q+24q^2+300q^3+2624q^4+O(q^5)$ is a modular function on $\Gamma_0(2)$ with a
			pole of order $1$ at the cusp $0$. For pure eta structures, holomorphy is
			decided by \Cref{cor:level}. An example is
			$\eta(2z)^{12}=q-12q^3+54q^5-88q^7-99q^9+O(q^{11})\in S_6(\Gamma_0(4))$.
			
			\item A composite eta structure is \emph{homogeneously composite} if it
			involves the sum of only either eta products or eta quotients. An example is $E_4$ expressed as
			\eqref{eq:E4eta}. Otherwise, we refer to it as \emph{inhomogeneously composite}
			An example is $E_6$ expressed as
			\eqref{eq:E6eta}. In Figure \ref{fig:bigpicture}, composite and homogeneously composite eta structures are labeled and it should be understood that inhomogeneously composite eta structures are the appropriate complement of the set of homogeneneously composite eta structures. 
			\item A composite eta structure is \emph{uniform} if all $f_i$ have the same
			order at infinity, $h_{f_1}=\dots=h_{f_\ell}$, i.e.\ all their $q$-expansions
			start with the same power of $q$. An example is $f=\eta(2z)^{12}+\eta(z)^6\eta(3z)^6$,
			where
			\begin{equation}
				\eta(2z)^{12}=q-12q^3+54q^5+O(q^7),\qquad
				\eta(z)^6\eta(3z)^6=q-6q^2+9q^3+4q^4+6q^5+O(q^6).
			\end{equation}
			Here both summands are cusp forms of weight $6$ (on $\Gamma_0(4)$ and
			$\Gamma_0(3)$), so $f\in S_6(\Gamma_0(12))$.
			\item A composite eta structure is \emph{non-uniform} if the $h_{f_i}$ are not
			all equal. An example is $E_4$ as in \eqref{eq:E4eta}, where
			\begin{equation}
				\frac{\eta(z)^{16}}{\eta(2z)^8}=1-16q+112q^2+O(q^3),\qquad
				\frac{\eta(2z)^{16}}{\eta(z)^8}=q+8q^2+28q^3+O(q^4),
			\end{equation}
			both summands lie in $M_4(\Gamma_0(2))$, but their leading exponents differ. 
		\end{enumerate}
		This is summarised in \Cref{fig:bigpicture}, where we highlight the functions targeted in this paper in the hatched regions. Finding an
		Eisenstein basis in general lies beyond the scope of this paper.
	\end{notation}

	\begin{any}[Statement of the problem]
		\label[any]{statement}
		We restrict to $\slz$ and the congruence subgroups $\Gamma_0(N)$ since all $\Gamma_1(N)$ forms pass to $\Gamma_0(N)$ forms with characters \cite{miyake2006modular}. Non-congruence
		subgroups need not be considered either, since an eta structure has rational
		Fourier coefficients with bounded denominators, and by the unbounded
		denominators theorem of Calegari--Dimitrov--Tang \cite{unboundeddenom}, which was conjectured in \cite{atkinswd1971},
		a modular form on a finite-index subgroup of $\slz$
		with this property is modular for a congruence subgroup.
	\end{any}
	In this paper we consider the following problems.
	\begin{any}
		Given the first $n$ Fourier coefficients (in sequence) of a function $f$ assumed to
		be holomorphic modular form, can a machine recognize $f$ 
		in terms of an eta structure?\footnote{This problem can be attacked by lattice reduction methods, but these methods become inefficient quickly because of the basis size and this is why we turn to more efficient machine learning methods in section~\ref{sec:ML}.}
	\end{any}
	
	
	\section{Learning the structure of eta products}
	\label{sec:ML}

	In the previous sections, we have reviewed established methods to reconstruct and certify the exact form of a single eta quotient given only its Fourier coefficients.
	These methods cannot predict when the Fourier coefficients come from sums of eta quotients, even assuming modularity. They could in principle be used in conjunction with shortest vector problems to find candidate sums but the set of eta quotients to consider scales considerably with valuation at infinity. 
		
		In this section, we therefore test whether a data-driven ML approach could work, and we restrict our case study to homogeneoulsy holomorphic modular composite eta structures made up of sums of eta products.
		Our tools rely on the multiplicative structure of a single product: the logarithm of a product is a sum, but the logarithm of a \emph{sum} of products is not.

		Our aim is \emph{not} to present a solver that competes with exact methods, even though the methods can do so in some cases. The question we ask is different. We want to know \emph{what mathematical structure a sequence-to-sequence model can extract from $q$-series coefficients alone, and how close its candidates are to the true formula of the form~\eqref{eq:etastructure}}.
		Rational linear combinations of eta products are an ideal testbed for this question. Once the ranges of the parameters (number of summands, number of factors, arguments and exponents) are fixed, the set of possible formulas is finite and explicitly parametrised.
		The modularity conditions are known in closed form, and any candidate can be checked by computing its $q$-expansion exactly and comparing it with the input coefficients. We can therefore measure precisely what the network has learned, which is impossible on a genuinely open problem.
			
			To this end, we observe that a linear combination of eta products, like any mathematical expression, can be represented as a sequence of symbols drawn from a finite vocabulary and constrained by a set of syntactic rules.  Given a sequence of $q$-series coefficients, we seek to predict the corresponding sequence of symbols. This is a sequence-to-sequence learning problem, which we address with a Transformer~\cite{vaswani2017attention}, the class of architectures underlying modern large language models.
			
			\subsection{Problem setup}
			\label{sec:MLproblem}
            
			For the ML implementation, we restrict to eta structures from Notation~\ref{additionalnotation}, which we rewrite as
			\begin{equation}\label{eq:formula}
				f(z) = \sum_{i=1}^{\ell} b_i \prod_{\delta | N_i} \eta(\delta z)^{r_{i,\delta}} = \sum_{i=1}^{\ell} b_i \prod_{\alpha=1}^{F_i} \eta(\delta_{i,\alpha} z)^{r_{i,\alpha}}\,,
			\end{equation}
			where $\ell$ is the number of summands, $F_i$ is the number of factors of the $i$-th summand, i.e.\ the number of divisors $\delta\mid N_i$ with $r_{i,\delta}\neq0$. 
			For the $\alpha$-th factor within the $i$-th summand we denote by $\delta_{i,\alpha}\in\mathbb{N}$ the multiple of the argument $z$ and by $r_{i,\alpha}$ the corresponding exponent.  
			The quantity $b_i$ is the coefficient of the $i$th eta product appearing in the eta structure~\eqref{eq:formula}.
			In the notation of Section~\ref{sec:etaprods}, each summand is an eta product $f_i$ with support $\{\delta_{i,\alpha}\}_{\alpha}$ and weight $\kappa_i = \tfrac12\sum_\alpha r_{i,\alpha}$.

			For the implementation, the parameters appearing in~\eqref{eq:formula} are restricted to finite ranges. Writing $[\![n_{\min},n_{\max}]\!]$ for the integers between and including $n_{\min}$ and $n_{\max}$, we take $\ell \in \{2,3\}$, $F_i \in [\![2,F_{\max}]\!]$ with $F_{\max}=4$, distinct arguments $\delta_{i,\alpha} \in [\![1,\delta_{\max}]\!]$ with $\delta_{\max}=12$, exponents $r_{i,\alpha}\in[\![1,r_{\max}]\!]$ with $r_{\max}=6$, and $b_i \in [\![1,b_{\max}]\!]$ with $b_{\max}=20$, normalised by $b_1=1$. \textit{For the ML implementation, we restrict to eta products for complexity reasons, i.e.\ integer $r_{i,\alpha}>0$.} This  guarantees holomorphy at $i\infty$ and all cusps.
			
			We impose two modularity constraints at the level of the dataset, both coming from Ligozat's criteria (Theorem~\ref{thm:Ligozatcrit}): each product satisfies $\sum_\alpha \delta_{i,\alpha} r_{i,\alpha} \equiv 0 \pmod{24}$, so that its valuation (cf. \Cref{thm:ordcusps})
	  $v_\infty(f_i)=h_{f_i}=\frac{1}{24}\sum_\alpha \delta_{i,\alpha}r_{i,\alpha}$, is an integer. We write $v_\infty(f)=\min_i v_\infty(f_i)$ for the valuation of $f$. The second constraint is that all summands share the same weight $\kappa=\kappa_i$ for all $i$.  
	In addition, the summands of every generated formula have pairwise distinct valuations and are ordered by increasing valuation (Appendix~\ref{app:encoding}), so that $v_\infty(f)=v_\infty(f_1)$. 
			This is a restriction of our dataset, made so that the canonical ordering is unique and $c_0=1$. These constraints are imposed only on the 
			data and are \emph{not} enforced by the architecture: a priori, the network can output any sequence of tokens.\footnote{What we mean by this statement is that we construct an artificial dataset satisfying those properties, but we never hard code them in the architecture. The network can output any sequence of tokens, even those that do not make a syntactically correct mathematical formula, see Section \ref{sec:architecture}. The only way those constraints enter the network is through the training process.} Whether it respects them is therefore a test of what it has learned as we discuss in Section~\ref{sec:whatlearned}. A typical example is		\begin{equation}\label{eq:formulaexample}
				f(z) = \eta(z)^4\eta(5z)^4 + 5\,\eta(2z)^4\eta(10z)^4 = q + q^2 + 2q^3 - 12q^4 - 5q^5 + 2q^6 + 6q^7 + 40q^8 - 23q^9 + \dots
			\end{equation}
			which gives the coefficient list $[1,1,2,-12,-5,2,6,40,-23,\dots]$. Both summands have weight $4$, with valuations $1$ and $2$; the first is the newform of level $5$, the second its image under $z\mapsto 2z$ is a modular form of level $10$.
			
			\paragraph{Skeleton and coefficients.} Recovering~\eqref{eq:formula} splits into two sub-problems: \emph{structure prediction} (the number of summands, the arguments $\delta_{i,\alpha}$ and the exponents $r_{i,\alpha}$) and \emph{coefficient resolution} (the values of the $b_i$). The network predicts only the \emph{skeleton}, in which each $b_i$ is replaced by a placeholder \texttt{PH}. Once the skeleton is fixed, the $b_i$ are obtained by solving a linear system on the coefficients. For a correct skeleton, the solution is integral; a non-integral or inconsistent solution signals a wrong skeleton. This separation is motivated by two observations: the $b_i$ can be large and are better treated as continuous unknowns than as classification targets, and, given the correct skeleton, recovering them is computationally trivial. With this convention, the example~\eqref{eq:formulaexample} has skeleton
			\begin{equation}
				\texttt{PH} \cdot \eta(z)^4\eta(5z)^4 + \texttt{PH} \cdot \eta(2z)^4\eta(10z)^4\,.
			\end{equation}
			
			In summary, the network is never told the rules explicitly. The modularity constraints, the equality of weights and the canonical ordering of factors and summands (Appendix~\ref{app:encoding}) are present only in the training data, from which they have to be learned.
			
			\subsection{Architecture}
			\label{sec:architecture}
			
			The network receives  $L$ consecutive Fourier coefficients $(c_0,\ldots,c_{L-1})$ such that $c_0\neq 0$ and we think of $c_0$ as the first non-vanishing Fourier coefficient of a function $f$ as an input.
			The output is a sequence of \emph{tokens} encoding the skeleton. 
				Each token is an elementary building block of the formula. It can be a function symbol $\eta(\delta z)$, an integer exponent $r$, a structural operator (\texttt{MUL}, \texttt{ADD}, \texttt{POW}), the placeholder \texttt{PH} that stands for a coefficient $b_i$, or a special marker such as \texttt{START} and \texttt{END}.
			The vocabulary $\mathcal{V}$ is given in Appendix~\ref{app:encoding}. 
			The output is produced \emph{autoregressively}, which means that tokens are generated one at a time and that each one depends on the input and on all the tokens generated before it.
				For instance, the skeleton $\texttt{PH}\cdot\eta(z)^2\eta(11z)^2$ corresponds to the sequence (powers are written in prefix form, products and sums between their operands; we omit the purely syntactic markers \texttt{COEFF} and \texttt{SHIFT}, see Appendix~\ref{app:encoding})
				\begin{equation*}
					\texttt{START} \to \texttt{PH} \to \texttt{POW} \to \eta(z) \to 2 \to \texttt{MUL} \to \texttt{POW} \to \eta(11 z) \to 2 \to \texttt{END}\,.
				\end{equation*}
				
				We use a standard encoder--decoder Transformer~\cite{vaswani2017attention}. The encoder reads an embedding of the input coefficients (Section~\ref{app:embedding}) and produces a contextualised memory $\mathbf{m}$ through self-attention, a mechanism that re-expresses each position as a learned, input-dependent weighted combination of all other positions. The decoder generates the skeleton token by token, conditioned on $\mathbf{m}$ and on the tokens already produced. Technical details are deferred to Appendix~\ref{app:transformer_details}.
				
				The model is trained by minimizing the standard cross-entropy loss
				\begin{equation}\label{eq:losscrossentropy}
					\mathcal{L} = -\frac{1}{T} \sum_{t=1}^{T} \log p(y_{t} \mid y_{<t}, \mathbf{m})\,,
				\end{equation}
				where $y_t$ is the correct token at position $t$, $y_{<t}$ the preceding tokens, $\mathbf{m}$ the encoder memory and $T$ the length of the target sequence. In practice, $\mathcal{L}$ is averaged over all tokens of a batch. 
				Training uses \emph{teacher forcing}, which means that the decoder predicts each token from the correct preceding tokens and not from its own predictions. This parallelises training and stabilises optimisation, but it creates a mismatch between training and inference known as \emph{exposure bias}~\cite{bengio2015scheduled,ranzato2015sequence}. At inference time the model relies on its own output, so an early error leads to a prefix never seen in training, and errors may compound.
					In our setting, the effect is limited by the short target sequences and partially mitigated by beam search. Since a single wrong token already yields a wrong skeleton, alternatives such as scheduled sampling, which help a model recover from its own mistakes, are of limited benefit for exact recovery; they could matter for partially correct predictions, which we leave for future work.
					
\begin{figure}[h]
						\centering
						\includegraphics[width=0.90\textwidth]{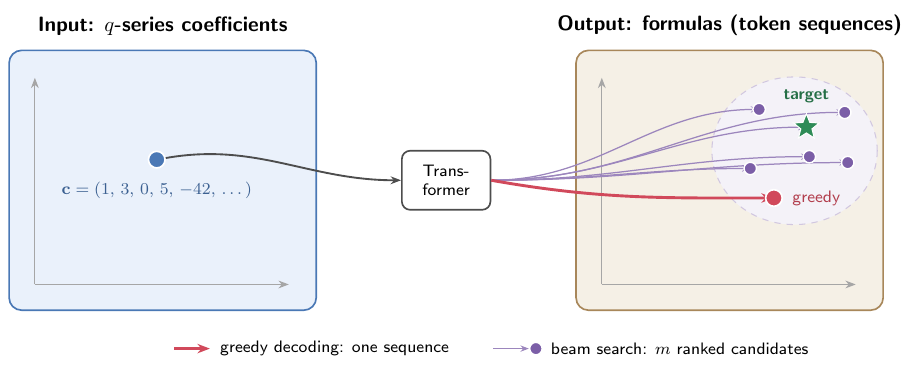}
						\caption{Illustration of greedy vs.\ beam search. The transformer receives a list of coefficients $\mathbf{c}$ and can be viewed as a map from the space of inputs to the space of token sequences. Greedy decoding produces a single output (red), whereas beam search returns $m$ ranked candidates (purple), more likely to contain the target (green star). In the example shown, the greedy point is part of the beam search results. This is a typical but not necessary feature of the method.}
						\label{fig:greedyvsbeamillustration}
					\end{figure}

					\paragraph{Decoding strategies.}
					\label{sec:decoding}
					At inference time, the model emits one token at a time until the special token $\texttt{END}$ is produced. The choice of which token to emit at each step is governed by a \emph{decoding strategy}. We compare two of them, see also Figure~\ref{fig:greedyvsbeamillustration}:
					\begin{itemize}
						\item \emph{Greedy decoding:} at each step, the most likely next token is selected. This is fast, but the choice is only locally optimal, since the most likely token at one step may lead to a sequence whose overall probability is low.
						\item \emph{Beam search of width $m$:} at each step, the $m$ partial sequences with the highest cumulative log-probability are retained, and each is extended by every possible next token; only the top $m$ are kept. Beam search returns the $m$ resulting complete sequences, ranked by log-probability.
					\end{itemize}
					Beam search is more expensive, but it returns several high-probability candidates instead of a single one. This is particularly useful when the model assigns similar probabilities to several candidates, which happens frequently here (Section~\ref{sec:whatlearned}). Checking a candidate only requires expanding it and solving for the $b_i$. We can therefore test all $m$ candidates and keep those that reproduce the input.
					
					\subsection{Coefficient embedding}
					\label{app:embedding}
		
					Rather than feeding the raw coefficients to the encoder, we extract a fixed-dimensional feature vector $\mathbf{z} \in \mathbb{R}^{d_{\mathrm{model}}}$ through a hand-crafted embedding\footnote{By this we mean a fixed set of predefined features, followed by a learned projection}. Three reasons motivate this choice. First, raw coefficients span many orders of magnitude, so the largest entries would dominate the activations. Second, a fixed feature dimension decouples the architecture from $L$. Third, the embedding lets us give the network quantities that the previous sections show to be informative, such as the growth rate of the coefficients and their periodicities. Without them, the network would have to discover these quantities by itself. These are sometimes referred to as `heuristic priors' in ML.

					We fit the growth of the coefficients by least squares,
					\begin{equation}
						\log |c_n| \approx \alpha + \beta \sqrt{n} + \gamma \log n\,.
					\end{equation}
					Here $\alpha$ is the logarithm of the overall prefactor.
					The $\sqrt{n}$ term reflects the  exponential growth (similar to the Hardy--Ramanujan--Rademacher growth)~\cite{hardyramanujan1918, rademacher1937, zuckerman1939}, see also  \eqref{eq:hardyramanujan} and \Cref{thm:etagrowth},  while the $\log n$ term captures the polynomial growth $c_n = {O}(n^{\kappa-1/2})$ or ${O}(n^{(\kappa-1)/2+\epsilon})$ of holomorphic forms of weight $\kappa$. 
					For eta products the coefficients grow polynomially, so there is no $\sqrt n$ term asymptotically, although the value of $\beta$ fitted on finitely many coefficients need not vanish. We keep the general ansatz so that the same embedding can be used for eta quotients, which would require a new training.
				
					The triple $(\alpha,\beta,\gamma)$ gives a coarse signature of the growth, and the residuals $r_n = \log(|c_n| + \epsilon) - (\alpha + \beta\sqrt{n} + \gamma \log n)$ encode the fine structure. We add $\epsilon=10^{-8}$ because many coefficients vanish and $\log 0$ is not defined.
					
					From the raw coefficients $c_n$ we extract:
					\begin{itemize}
						\item the raw residuals $(r_0, \ldots, r_{L-1})$;
						\item the amplitudes of the discrete Fourier transform of $(r_n)$ at the frequencies $j/L$, $1\leq j\leq L/2$. A factor $\eta(\delta z)^r$ is, up to a power of $q$, a series in $q^\delta$, and can therefore leave a pattern of period $\delta$ in the coefficients;
						\item second differences $r_{n+2} - 2 r_{n+1} + r_n$, capturing local curvature;
						\item periodic differences $r_{(j+1)s}-r_{js}$ for $j\in\{0,\ldots,3\}$ and $2\leq s\leq L/2$, set to zero when $(j+1)s\geq L$;
						\item statistical moments (first four moments).
					\end{itemize}
					We additionally include a second, cruder growth estimate. Eta products vanish at all cusps, so $f$ is a cusp form of integral weight $\kappa$, and its coefficients, defined by $f=\sum_{n\geq1}a(n)q^n$, satisfy $|a(n)|=O(n^{(\kappa-1)/2+\varepsilon})$ for every $\varepsilon>0$. The input list starts at the first non-zero coefficient, so that $c_n=a(n+v_\infty(f))$, but this shift does not change the exponent. We therefore include the slope of a linear fit of $\log(|c_p|+\epsilon)$ against $\log p$, taken over the primes $p<L$. Since the bound holds for all $n$, the restriction to primes plays no particular role and only selects a subset of the coefficients. The bound constrains the growth from above and the fit uses finitely many coefficients, so this slope is not an estimate of $(\kappa-1)/2$ in a strict sense. It should be read as a heuristic indicator of the weight $\kappa$, in the spirit of the growth-based notion of weight discussed at the beginning of the previous section. All features are concatenated and projected to $\mathbb{R}^{d_{\mathrm{model}}}$ by a fully-connected network with  
					GELU activation \cite{hendrycks2016gaussian},
					\begin{equation}
						\left\{
						\begin{aligned}
							&\mathrm{GELU}(x) = x \Phi(x)\,, \\
							&\Phi(x) = \frac12\Big(1+\mathrm{erf}\Big(\frac{x}{\sqrt{2}}\Big)\Big) \\
							&\mathbf{z} = W_2\, \mathrm{GELU}(W_1 \mathbf{x} + \mathbf{b}_1) + \mathbf{b}_2\,.
						\end{aligned}
						\right.
					\end{equation}
					
					The Transformer encoder expects a \emph{sequence} of input vectors, not a single one. We expand $\mathbf{z}$ into $n_{\text{tokens}}$ vectors via independent linear projections with learned positional encodings:
					\begin{equation}
						\mathbf{x}_i = W_i\, \mathbf{z} + \mathbf{p}_i\,, \qquad i \in \{1, \ldots, n_{\text{tokens}}\}\,.
					\end{equation}
					All weights ($W_1, W_2, W_i, \mathbf{b}_j, \mathbf{p}_i$) are learned jointly with the rest of the model. The sequence $(\mathbf{x}_1,\ldots,\mathbf{x}_{n_{\text{tokens}}})$ is the input of the encoder.
					
					Since every feature is computed from $\log(|c_n|+\epsilon)$, the embedding discards the \emph{signs} of the coefficients. As a consequence, the network cannot distinguish two inputs that differ only by signs. All results below are obtained under this restriction, which we come back to in Section~\ref{sec:MLlimits}.
					\subsection{Results}
					\label{sec:MLresults}
					\noindent
					\paragraph{Dataset.} We generate the training data synthetically rather than taking formulas from a database such as the \texttt{LMFDB}~\cite{lmfdb}. Each element is a pair $(\mathbf{c}, \mathcal{F})$, where $\mathcal{F}$ is an eta-product formula sampled at random under the constraints of Section~\ref{sec:MLproblem} and $\mathbf{c} = (c_0, \ldots, c_{L-1})$ the first $L=100$ coefficients of its $q$-expansion, starting from the first non-zero one. For example, both $q^2+2q^3+\dots$ and $q+2q^2+\ldots$ give the list $[1,2,\dots]$, i.e.\ the sequence does not retain information about the exponent of the first term. In other words, the valuation $v_\infty(f)$ is therefore \emph{not} given to the network. The network is trained to invert the map $\mathcal{F}\mapsto\mathbf{c}$. The training and validation sets have no formula and no coefficient list in common. Further details on the generation procedure are given in Appendix~\ref{app:training}.
					
					\paragraph{Test sets.} The validation set is used to select the model (we keep the checkpoint with the lowest validation loss); it is therefore not used to measure performance. After training, we generate new formulas with the same generator and the same parameters, but with a different random seed, and keep only those whose formula and coefficient list appear neither in the training nor in the validation set. Since the network predicts skeletons, the following further distinction matters. A formula of the test set may be new while its skeleton is not, so that it contains the same eta products as a member of the training set but with different coefficients $b_i$. This happens for $52\%$ ($\ell=2$) and $36\%$ ($\ell=3$) of the generated formulas. We therefore build two test sets of $20{,}000$ formulas for each $\ell$:
					\begin{itemize}
						\item the \emph{standard} test set, drawn from the same distribution as the validation set. Its formulas, coefficients $b_i$ included, are new, but their skeletons may occur in the training set with other coefficients;
						\item the \emph{strict} test set, in which no skeleton occurs in the training or the validation set.
					\end{itemize}
					The standard set measures the performance on the distribution the network was trained for; the strict set measures how well it generalises to skeletons it has never seen. The details are given in Appendix~\ref{app:evaluation}.
					
\begin{figure}[h!]
						\includegraphics[width=0.95\linewidth]{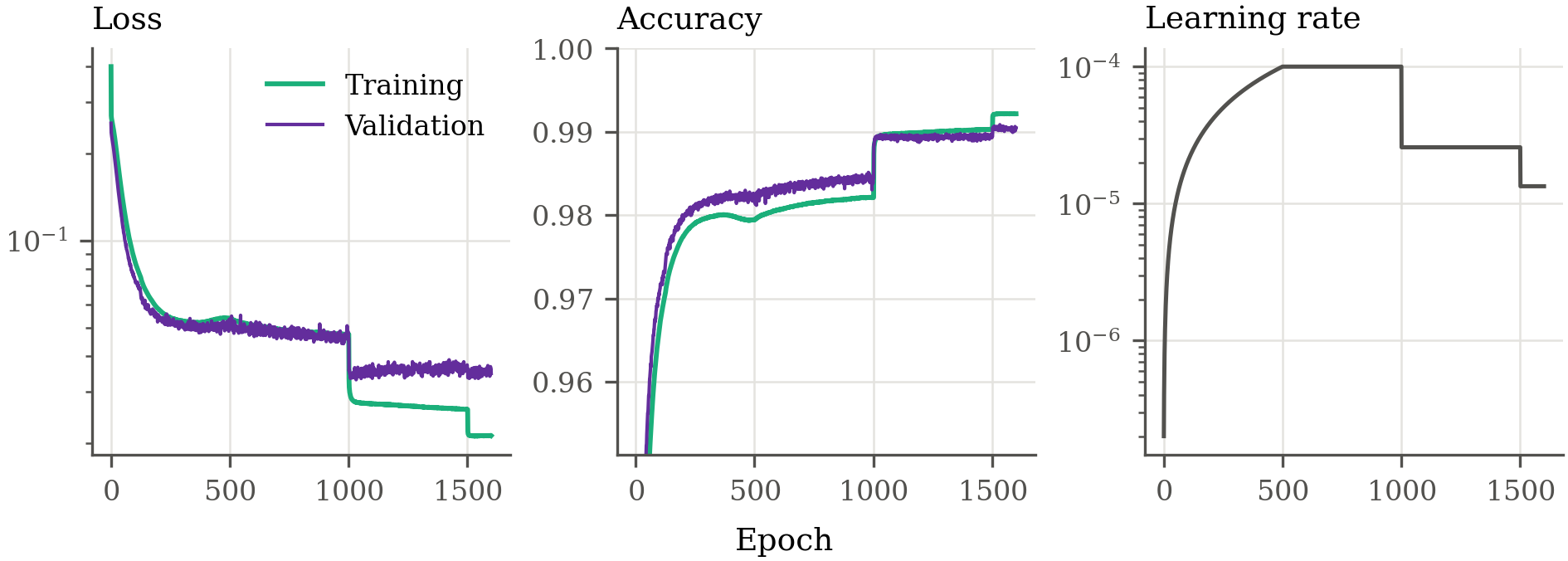}
						\includegraphics[width=0.95\linewidth]{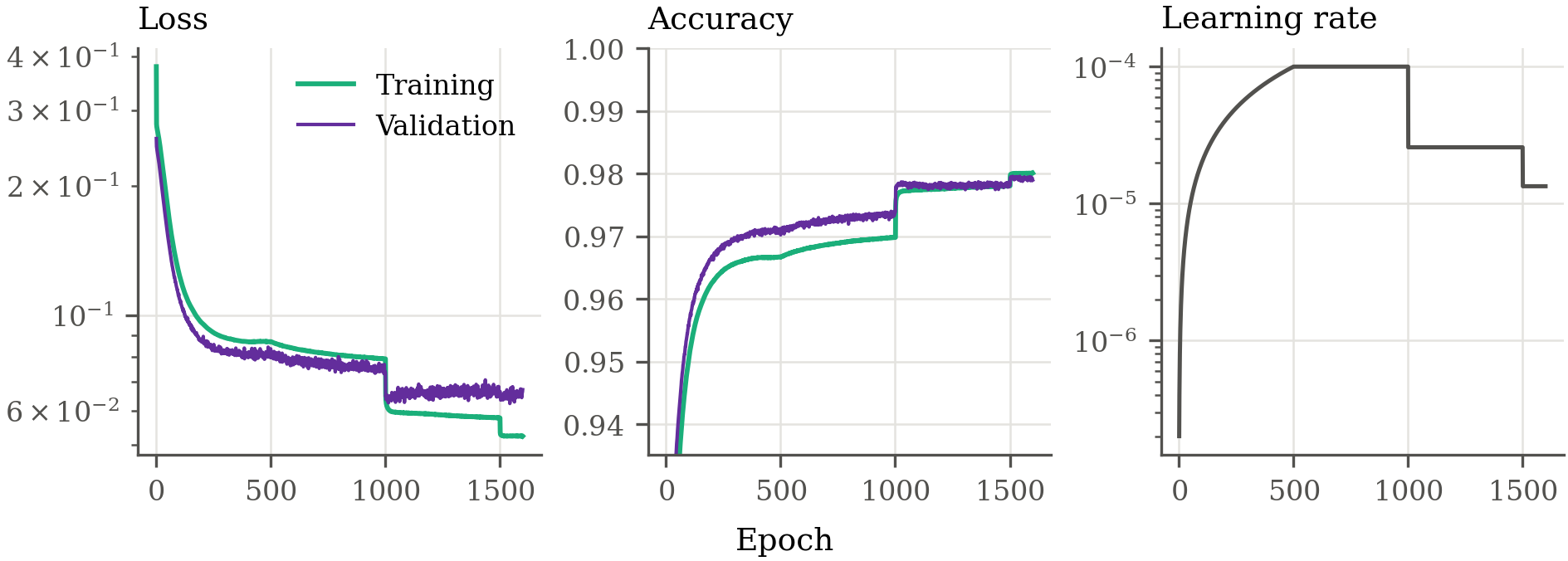}
						\caption{Training curves for $\ell = 2$ (top) and $\ell=3$ (bottom). Green: training loss and accuracy; purple: validation loss and accuracy. Right: learning-rate schedule.}
						\label{fig:training_curves}
					\end{figure}

					\paragraph{Setup of the simulation.} We trained two networks with the same architecture, one for $\ell = 2$ and one for $\ell = 3$, with the ranges of Section~\ref{sec:MLproblem}. The hyperparameters, i.e.\ the parameters that are fixed before training and not learned, are given in Tables~\ref{table:architectureTFmainexp} and~\ref{table:trainConfigTFmainexp}. Each training set contains $2{,}000{,}000$ formulas, with $200{,}000$ for validation. The learning rate is warmed up over the first $500$ epochs, held constant until epoch $1000$, reduced and held until epoch $1500$, then reduced again for a final $100$ epochs (Figure~\ref{fig:training_curves}). Further training at lower learning rates did not improve the results. For $\ell=3$, the validation loss rises slightly after the first reduction while the training loss keeps decreasing, a sign of mild overfitting; the validation accuracy is nonetheless stable.
					
					\begin{table}[htbp]
						\centering\small
						\caption{Model architecture (left) and dataset parameters (right), identical for $\ell=2$ and $\ell=3$ except for $\ell$ itself. The entries are defined in Appendix~\ref{app:transformer_details}.}
						\label{table:architectureTFmainexp}
						\begin{minipage}[t]{0.45\textwidth}
							\centering
							\begin{tabular}[t]{l|c}
								\hline
								Architecture & Value \\
								\hline
								$d_{\mathrm{model}}$ & 256 \\
								$n_{\mathrm{head}}$ & 8 \\ 
								$d_{\mathrm{feed\,forward}}$ & 1024 \\
								dropout & 0.2 \\
								encoder layers & 4 \\
								decoder layers & 4 \\
								$n_{\mathrm{tokens}}$ & 16 \\
								vocab size & 54 \\
								total parameters & $8{,}843{,}365$ \\
								\hline
							\end{tabular}
						\end{minipage}\hfill
						\begin{minipage}[t]{0.45\textwidth}
							\centering
							\begin{tabular}[t]{l|c}
								\hline
								Dataset & Value \\
								\hline
								$|\text{train\,set}|$ & $2{,}000{,}000$ \\
								$|\text{validation\,set}|$ & $200{,}000$ \\
								$|\text{test\,sets}|$ & $2\times 20{,}000$ \\
								$\ell$ & $2$ or $3$ \\
								$F_{\max}$ & $4$ \\ 
								$\delta_{\max}$ & $12$ \\
								$r_{\max}$ & $6$ \\
								$b_{\max}$ & $20$ \\
								\hline
							\end{tabular}
						\end{minipage}
					\end{table}
					
					\begin{table}[htbp]
						\centering\small
						\caption{Training configuration, identical for $\ell=2$ and $\ell=3$. The entries are defined in Appendix~\ref{app:training}.}
						\label{table:trainConfigTFmainexp}
						\begin{tabular}{l|c}
							\hline
							Parameter & Value \\
							\hline
							epochs & 1000-500-100 \\
							batch size & 64 \\
							{peak} learning rate & $1 \times 10^{-4}$ \\
							warmup epochs & 500 \\
							optimizer & AdamW \\
							number of coef.\ $L$ & 100
						\end{tabular}
					\end{table}
					
\begin{figure}
						\centering
						\includegraphics[width=0.5\textwidth]{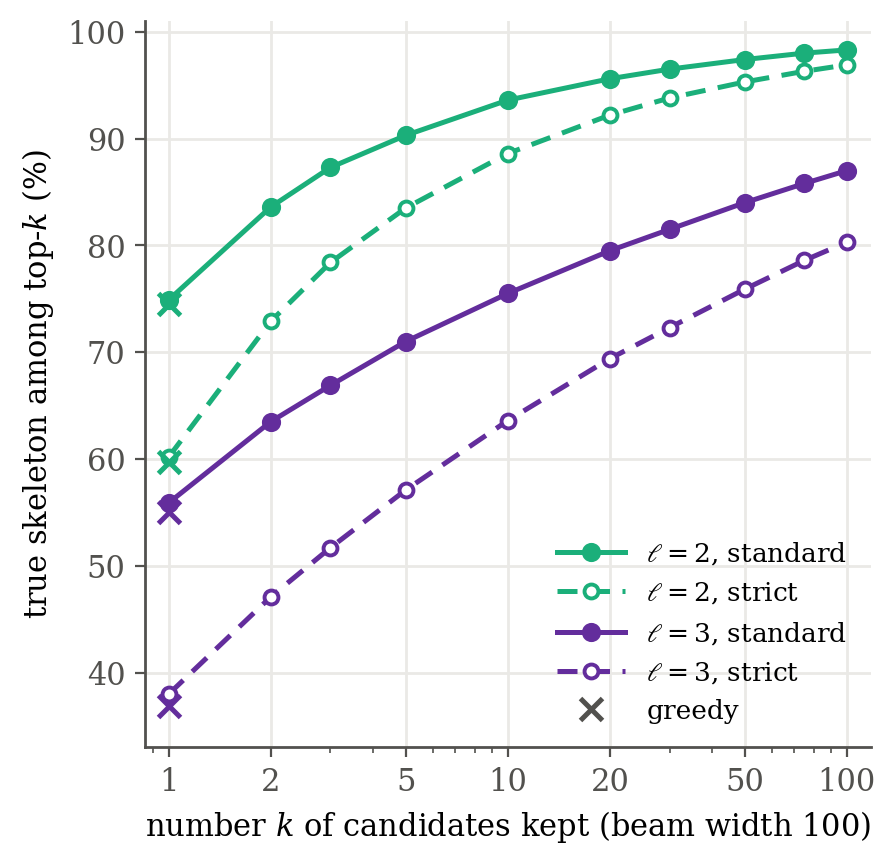}
						\caption{Rate at which the true skeleton is among the first $k$ candidates of a beam of width $100$, on the standard (solid) and strict (dashed) test sets. The markers at $k=1$ are the greedy rates.}
						\label{plot:exactmatchvsbeamwidth}
					\end{figure}

					\paragraph{Exact recovery.} We evaluate both models on the two test sets, with greedy decoding and with beam search of width $m=100$. The beam returns $100$ candidates ranked by log-probability, and we report the rate at which the true skeleton is among the first $k$ of them. Two skeletons are considered equal if they contain the same eta products, irrespective of their order. Table~\ref{tab:results} and Figure~\ref{plot:exactmatchvsbeamwidth} summarise the results.
					
					On the standard test set, greedy decoding recovers the skeleton in $74.5\%$ ($\ell=2$) and $55.0\%$ ($\ell=3$) of cases. These rates agree, within statistical uncertainty, with those measured on the validation set ($75.1\%$ and $55.7\%$), so model selection did not bias them. With beam search, the true skeleton is among the $100$ candidates in 98.3\% and 87.0\% of cases. On the strict test set, where no skeleton has been seen during training, greedy decoding drops to $59.7\%$ ($\ell=2$) and $36.9\%$ ($\ell=3$), and the beam reaches 96.9\% and 80.3\%. Part of the performance on the standard distribution therefore comes from skeletons that occur in the training set with other coefficients $b_i$. We see the same effect on the validation set when we separate the formulas whose skeleton occurs in the training set from the others. For $\ell=2$, the greedy prediction is correct for $89.6\%$ of the former and $59.6\%$ of the latter. For $\ell=3$, the rates are $88.9\%$ and $37.3\%$. The rates on unseen skeletons, which are those of the strict set, measure the ability of the network to produce formulas it has never seen; they remain far above what a retrieval of the training set achieves (Section~\ref{sec:whatlearned}).
					
					In practice, the true skeleton is unknown, so a candidate is accepted only if it can be verified. For each candidate we solve for the $b_i$ by least squares and call the candidate \emph{verified} if the solution is integral, with no vanishing $b_i$, and reproduces all $L=100$ input coefficients exactly. This check uses only the input, and it turns out to be a perfect filter on our test sets. Over the four test sets ($\ell=2$ and $\ell=3$, standard and strict, $80{,}000$ formulas in total), a verified candidate is always the true skeleton or a trivial rewriting of it, up to the two exceptions discussed below. In such a rewriting, one factor $\eta(\delta\tau)^{r}$ is split into $\eta(\delta\tau)^{r'}\eta(\delta\tau)^{r-r'}$. Such rewritings almost always rank below the true skeleton in the beam. A verified candidate that is a genuinely different formula occurs in only $2$ of the $80{,}000$ formulas. Keeping the first verified candidate of the beam therefore recovers the skeleton exactly as often as the oracle top-$100$ rate, namely 98.3\% (standard) and 96.9\% (strict) for $\ell=2$, and 87.0\% and 80.3\% for $\ell=3$, without using the answer. In the remaining cases no candidate is verified, so the procedure reports a failure instead of returning a wrong formula. Beam search followed by verification thus turns the network into a solver whose output, when it returns one, is the true formula in all but $2$ of the $80{,}000$ test cases, at the price of $100$ least-squares checks per input. Most of the gain from beam search comes from the first candidates. The largest improvement is between $k=1$ and $k=10$ (Figure~\ref{plot:exactmatchvsbeamwidth}), and the curves still rise slowly at $k=100$.
					
					\begin{table}[ht]
						\centering
						\caption{Exact recovery of the skeleton (\%) on the two test sets ($20{,}000$ formulas each). \emph{Greedy}: greedy decoding. \emph{Top-$k$}: the true skeleton is among the first $k$ candidates of a beam of width $100$. For every $k$, keeping the first of the $k$ candidates that reproduces the $100$ input coefficients with integer $b_i$ gives the same rate without using the answer (see text). The $95\%$ confidence intervals are below $\pm0.7$ points.}
						\label{tab:results}
						\begin{tabular}{ll|c|ccccccc}
							\toprule
							& \textit{Test set} & \textit{Greedy} & \multicolumn{7}{c}{\textit{Top-$k$ of a beam of width $100$}} \\
							& & & 1 & 2 & 5 & 10 & 20 & 50 & 100 \\ \hline
							$\ell=2$ & standard & 74.5 & 74.9 & 83.6 & 90.3 & 93.6 & 95.6 & 97.4 & 98.3 \\
							& strict & 59.7 & 60.2 & 72.9 & 83.5 & 88.6 & 92.2 & 95.3 & 96.9 \\
							$\ell=3$ & standard & 55.0 & 55.9 & 63.5 & 71.0 & 75.5 & 79.5 & 84.0 & 87.0 \\
							& strict & 36.9 & 38.0 & 47.1 & 57.1 & 63.6 & 69.4 & 75.9 & 80.3 \\
							\bottomrule
						\end{tabular}
					\end{table}
					
					\paragraph{Per-token accuracy and the autoregressive gap.} The validation per-token accuracy reaches $0.9904$ for $\ell = 2$ and $0.9794$ for $\ell = 3$. This is computed under teacher forcing, i.e.\ given the true preceding tokens. If token errors were independent, a sequence of $M$ tokens would be fully correct with probability $p^M$. With roughly $20$ and $30$ non-trivial tokens, this gives $0.9904^{20} \approx 0.82$ and $0.9794^{30} \approx 0.54$, to be compared with the greedy exact-match rates of $0.745$ and $0.550$ on the standard test set. The estimate is of the right order but not exact. Under free-running generation an early error can derail the rest of the sequence (exposure bias). Moreover, token errors are not independent. The modularity constraints correlate them strongly, as we show in the paragraph ``Structure of the errors'' of Section~\ref{sec:whatlearned}. The growth of the error with the length of the sequence accounts for much of the gap between $\ell=2$ and $\ell=3$.
					
					\subsection{Understanding what the network learns}
					\label{sec:whatlearned}
					Exact-match rates measure whether the network finds the answer. We now turn to a different question:   what has the network learned about the structure of the problem, and what do its errors look like?
					
					We use three tools. First, we compare structural invariants of the predicted and true formulas, which can be correct even when the formula is not. Second, we compare the network with two references that learn no structure: a retrieval of the training set, and the network itself fed with uninformative inputs. Third, we probe the internal representation of the encoder. The protocols are detailed in Appendix~\ref{app:evaluation}.
					
					\paragraph{Admissible formulas.} On the standard test set, $99.8\%$ ($\ell=2$) and $99.4\%$ ($\ell=3$) of the greedy predictions satisfy the per-product condition $\sum_\alpha \delta_{i,\alpha} r_{i,\alpha} \equiv 0 \pmod{24}$ for every $i$, and $99.4\%$ and $99.3\%$ have summands of equal weight $\kappa_i=\tfrac12\sum_\alpha r_{i,\alpha}$. Neither constraint is hard-coded in the decoder but is instead learned during training. This also holds for the \emph{wrong} predictions, of which $97.1\%$ ($\ell=2$) and $97.3\%$ ($\ell=3$) satisfy both constraints simultaneously. To appreciate these numbers, compare with a formula drawn uniformly in the same ranges. Among the $691{,}416$ products with two to four distinct arguments in $[\![1,12]\!]$ and exponents in $[\![1,6]\!]$, only $29{,}927$ ($4.3\%$) satisfy the mod-$24$ condition. A random $\ell=2$ formula satisfies both constraints with probability $\approx 1.4\times10^{-4}$, and a random $\ell=3$ formula with probability $\approx 5\times10^{-7}$.\footnote{For uniformly distributed exponents and arguments modulo $24$, it tends to $1/24$ as the number of factors grows.} The network has thus learned to generate within the space of admissible formulas, which reduces the effective search space by several orders of magnitude and keeps the beam focused on admissible candidates.
					
					This property, however, belongs to the decoder rather than to the reading of the input. We fed the network with lists that are not the $q$-expansion of any formula of the dataset, by drawing the coefficient at each position $n$ independently from a different test formula. The predictions are still admissible in $83\%$ ($\ell=2$) and $86\%$ ($\ell=3$) of cases. For the input $(1,0,0,\ldots)$, which does not correspond to any formula of the dataset, the prediction is admissible as well. The decoder has learned a strong prior over the language of the training set. This is learned structure, since all training formulas satisfy the constraints by construction, but it does not show that the network \emph{infers} the constraints from the coefficients. To test what is read from the input, we need invariants that depend on the input.
					
					\paragraph{Structural invariants and baselines.} 
					The exact-match rate is an all-or-nothing criterion. A prediction with a single wrong exponent counts as a failure, in the same way as a prediction that has nothing in common with the true formula. To see what the network gets right even when the formula is wrong, we compare the predicted and the true formulas through a list of invariants, ordered roughly from the coarsest to the finest: 
					\begin{itemize}
						\item the weight $\kappa$ of the formula;
						\item the valuation $v_\infty(f)$, i.e.\ the order in $q$ of the first non-zero coefficient;
						\item the relative valuations $v_\infty(f_i)-v_\infty(f_1)$, which fix how the $q$-expansions of the summands are shifted with respect to one another;
						\item the number of factors $\eta(\delta z)^r$ in each summand;
						\item the set of arguments $\{\delta_{i,\alpha}\}$ that occur in the formula;
						\item the level $N=\operatorname{lcm}\{\delta_{i,\alpha}\}$;
						\item the skeleton itself, i.e.\ exact recovery.
					\end{itemize} 
					We also record the fraction of summands that are predicted exactly. A prediction can have the right weight and the right arguments while being wrong, so these invariants measure partial knowledge that the exact-match rate does not see. Table~\ref{tab:invariants} reports how often each of them is correct on the strict test set. Since no skeleton of this set has been seen during training, a correct answer cannot come from memorising the formula.
					
					A percentage alone is hard to interpret. If, for instance, most formulas of the dataset had the same weight, a network that always outputs this weight would score well without having learned anything. We therefore compare the network with two reference procedures, or \emph{baselines}, that involve no understanding of the structure and measure the agreement that is obtained for free.
					\begin{itemize} 
						\item \emph{Nearest neighbour.} Given the input coefficients, we search the $2{,}000{,}000$ training formulas for the one whose coefficients are closest to the input, and return it as the prediction. The distance is the Euclidean distance between the vectors $\big(\operatorname{sign}(c_n)\log(1+|c_n|)\big)_n$; the logarithm prevents the largest coefficients from dominating. This is the simplest way of using the training data, since it only looks up the closest entry in a table of known expansions. Whatever it recovers is what can be obtained from the training set by retrieval alone, without any generalisation. On the strict set it can never return the exact skeleton, since that skeleton is not in the table, but it can return a formula with the right weight, level or arguments.
						\item \emph{Prior.} We give the network the coefficients of a \emph{different} formula of the test set, chosen without regard to the original one, and compare its prediction with the original formula. The prediction then carries no information about the formula it is compared with, and any agreement is due to chance, i.e.\ to the fact that some values of the invariants are more frequent than others among the formulas the network tends to produce.
					\end{itemize}
					An invariant is evidence that the network has extracted structure from the input only if the network does clearly better than both baselines.
					
					The comparison separates two kinds of invariants. The first kind consists of the weight and the valuation. The network recovers them in $96\%$ to $98\%$ of cases, far above the prior ($20\%$ to $33\%$), which shows that the prediction does depend on the input. But the nearest neighbour does almost as well ($95\%$ to $96\%$). These are coarse properties of the $q$-series. They are reflected in global features of the coefficient list, for example in the growth of $|c_n|$, which is governed by the weight. Formulas with similar coefficient lists therefore tend to share them. Their recovery is therefore not evidence that the network has learned the structure of eta products.
					
					The finer invariants behave differently. The network finds the exact set of arguments in $66\%$ ($\ell=2$) and $46\%$ ($\ell=3$) of cases, against $6\%$ and $4\%$ for the nearest neighbour and essentially $0\%$ for the prior; it finds the level in $70\%$ and $56\%$ of cases, against $23\%$ and $20\%$ for the nearest neighbour. The numbers of factors ($87\%$ and $65\%$, against $57\%$ and $34\%$) and the relative valuations ($98\%$ and $94\%$, against $84\%$ and $74\%$) show the same gap. Two formulas can have very similar coefficients and still be built from different eta factors, so these invariants cannot be read off by comparing coefficient lists, and retrieval fails on them. The network recovers them on formulas it has never seen, so it must combine pieces learned from different training formulas into a new one. The same conclusion holds for the skeleton itself on the standard test set, where retrieval can succeed because some skeletons also occur in the training set. There, the nearest neighbour finds the exact skeleton in $42.5\%$ ($\ell=2$) and $24.2\%$ ($\ell=3$) of cases, against $74.5\%$ and $55.0\%$ for the network. In short, the network does not merely retrieve formulas it has seen: it assembles new formulas whose fine structure is largely correct.
					
					The wrong predictions are themselves close to the truth. The column \emph{wrong} of Table~\ref{tab:invariants} restricts the statistics to the predictions whose skeleton is wrong. On the strict set, the relative valuations of these predictions are still correct in $95\%$ ($\ell=2$) and $90\%$ ($\ell=3$) of cases, and the weight in $91\%$ and $96\%$. On average, $76\%$ of the arguments are shared with the true formula, as measured by the Jaccard index $|A\cap B|/|A\cup B|$ of the predicted and true sets of arguments $A$ and $B$, and $41\%$  ($\ell=2$) and $50\%$ ($\ell=3$) of the summands are exactly right. A typical failure is therefore a neighbour of the true formula, differing in a few exponents or arguments, rather than an unrelated formula. This also explains why beam search is effective, since the correct formula is usually among the most probable alternatives to the greedy prediction.
					\begin{table}[ht]
						\centering\small
						\caption{Structural invariants of the greedy prediction that agree with the true formula (\%), on the strict test set ($\,20{,}000$ formulas whose skeleton never occurs in training). \emph{Network}: all predictions; \emph{wrong}: predictions with a wrong skeleton only. \emph{Neighbour}: nearest training formula in coefficient space. \emph{Prior}: prediction made from the coefficients of another test formula. The last row is the average fraction of summands predicted exactly. The $95\%$ confidence intervals are below $\pm0.7$ points (below $\pm1.1$ for the column \emph{wrong}).}
						\label{tab:invariants}
						\hspace*{-0.75cm}
                        \begin{tabular}{l|cccc|cccc}
							\toprule
							& \multicolumn{4}{c|}{$\ell=2$} & \multicolumn{4}{c}{$\ell=3$} \\
							& Network & wrong & Neighbour & Prior & Network & wrong & Neighbour & Prior \\ \hline
							weight $\kappa$ & 96.2 & 90.6 & 94.8 & 19.9 & 97.6 & 96.2 & 95.8 & 26.8 \\
							valuation $v_\infty(f)$ & 96.5 & 91.3 & 95.1 & 27.9 & 97.9 & 96.7 & 96.3 & 33.2 \\
							relative valuations & 97.9 & 94.8 & 84.4 & 48.3 & 93.6 & 89.9 & 73.5 & 50.3 \\
							numbers of factors & 86.6 & 66.7 & 57.2 & 47.5 & 64.7 & 44.1 & 34.2 & 14.8 \\
							set of arguments & 66.0 & 15.6 & 6.4 & 0.0 & 46.1 & 14.5 & 3.6 & 0.0 \\
							level $N$ & 70.4 & 26.6 & 23.4 & 3.5 & 55.6 & 29.6 & 20.2 & 5.1 \\
							skeleton & 59.7 & 0 & 0 & 0 & 36.9 & 0 & 0 & 0 \\ \hline
							summands exact & 76.3 & 41.1 & 46.8 & 0.0 & 68.1 & 49.5 & 50.3 & 0.4 \\
							\bottomrule
						\end{tabular}
					\end{table}
					
					\paragraph{Probing the encoder.} 
					The previous tests concern the output of the network, i.e.\ the formula it writes. We now ask where the structure is located inside the network, and in particular whether the encoder, which reads the coefficients, already represents the modular invariants before the decoder starts writing. Recall that the encoder turns the input into a memory $\mathbf{m}$, a list of $n_{\text{tokens}}$ vectors of dimension $d_{\text{model}}$, from which the decoder generates the formula. In principle the coefficients determine the formula, so every invariant is a function of the input, and hence of $\mathbf{m}$. The question is whether this function is \emph{simple}, i.e.\ whether the invariant is stored explicitly in $\mathbf{m}$, or whether it would require further complicated processing to extract.
					
					The standard tool to answer this question is a \emph{linear probe}. We freeze the network, compute the representation of each formula, and fit a logistic regression that predicts a given invariant from it. A logistic regression is the simplest classifier: it assigns to each possible value of the invariant a linear function of the representation and outputs the value whose function is largest. If such a linear classifier predicts the invariant accurately on formulas it was not fitted on, the invariant is linearly readable from the representation. Each probe is fitted on $100{,}000$ training formulas and evaluated on the strict test set. We apply the same probe to several representations, which follow the path of the information through the network:
					\begin{itemize}
						\item the input coefficients themselves, $\big(\operatorname{sign}(c_n)\log(1+|c_n|)\big)_n$;
						\item the hand-crafted features of Section~\ref{app:embedding}, computed from the coefficients before any learned operation;
						\item the embedding $\mathbf{z}$, i.e.\ the output of the learned coefficient embedding, which is the input of the encoder;
						\item the encoder memory $\mathbf{m}$;
						\item the encoder memory of an \emph{untrained} network, with the same architecture and random weights.
					\end{itemize}
					Two references calibrate the results. The \emph{majority} rate is the accuracy obtained by always predicting the most frequent value of the invariant; a probe that does not beat it has learned nothing. The untrained network separates the effect of training from that of the architecture. This reference is needed because even a large random network computes many functions of its input, and some of them may correlate with the invariants by chance.
					
					Table~\ref{tab:probes} shows the results. The weight and the valuation are read from the memory with an accuracy of $93\%$ to $99\%$, whereas from the coefficients, as from the untrained memory, the probe reaches at most $53\%$, close to the majority rate. These invariants are thus present in the input only in a form that a linear classifier cannot use, and the trained encoder turns them into an explicit one. The accuracy increases from the features to $\mathbf{z}$ and from $\mathbf{z}$ to $\mathbf{m}$, which shows that the information is built step by step by the trained layers and not merely transported from the input. The relative valuation is an exception: it is already linearly readable from the coefficients ($90\%$ and $91\%$), less so from the features, and again best from the memory ($98\%$ and $97\%$). The presence of a given argument $\delta$ is also encoded, more  clearly for small arguments than for large ones, in line with Section~\ref{sec:struggles}; for $\delta=1$, the untrained network and the features already do well, so this case reflects the input more than training. The level is harder: it takes $88$ ($\ell=2$) and $76$ ($\ell=3$) possible values, and is read correctly in $27\%$ and $20\%$ of cases, against $5\%$ and $9\%$ for the majority rate. By contrast, the number of distinct  arguments is not linearly readable from any representation (not shown: accuracy at the level of the majority rate). The encoder thus represents the modular invariants, weight and valuation, explicitly, and partially the arguments and the level. The rest of the structure, which the decoder does recover (Table~\ref{tab:invariants}), is presumably assembled during the generation of the formula, token by token.
					
					\begin{table}[ht]
						\centering\small
						\caption{Accuracy (\%) of linear probes on the strict test set, for $\ell=2$ / $\ell=3$. \emph{Majority}: frequency of the most common value. \emph{Coefficients}: the input $\big(\operatorname{sign}(c_n)\log(1+|c_n|)\big)_n$. \emph{Features}: hand-crafted features of Section~\ref{app:embedding}. $\mathbf{z}$: coefficient embedding. $\mathbf{m}$: encoder memory. \emph{Untrained}: encoder memory of a network with random weights. The relative valuation is that of the second summand, $v_\infty(f_2)-v_\infty(f_1)$.}
						\label{tab:probes}
						\begin{tabular}{l|cccccc}
							\toprule
							Target & Majority & Coefficients & Features & $\mathbf{z}$ & $\mathbf{m}$ & Untrained \\ \hline
							weight $\kappa$ & 23 / 42 & 26 / 44 & 51 / 62 & 74 / 83 & \textbf{94 / 99} & 29 / 45 \\
							valuation $v_\infty(f)$ & 38 / 46 & 36 / 51 & 49 / 62 & 64 / 77 & \textbf{93 / 98} & 39 / 53 \\
							relative valuation & 64 / 81 & 90 / 91 & 76 / 85 & 82 / 88 & \textbf{98 / 97} & 75 / 86 \\
							level $N$ & 5 / 9 & 9 / 10 & 10 / 11 & 11 / 12 & \textbf{27 / 20} & 9 / 9 \\
							$\delta=1$ present & 48 / 63 & 76 / 72 & 86 / 80 & 89 / 84 & \textbf{98 / 94} & 85 / 80 \\
							$\delta=6$ present & 48 / 61 & 58 / 60 & 59 / 60 & 63 / 62 & \textbf{79 / 73} & 59 / 60 \\
							$\delta=12$ present & 57 / 71 & 59 / 69 & 61 / 70 & 62 / 70 & \textbf{81 / 76} & 60 / 67 \\
							\bottomrule
						\end{tabular}
					\end{table}
					
\begin{figure}[ht]
						\centering
						\begin{subfigure}{0.40\textwidth}
							\centering
							\includegraphics[width=\textwidth]{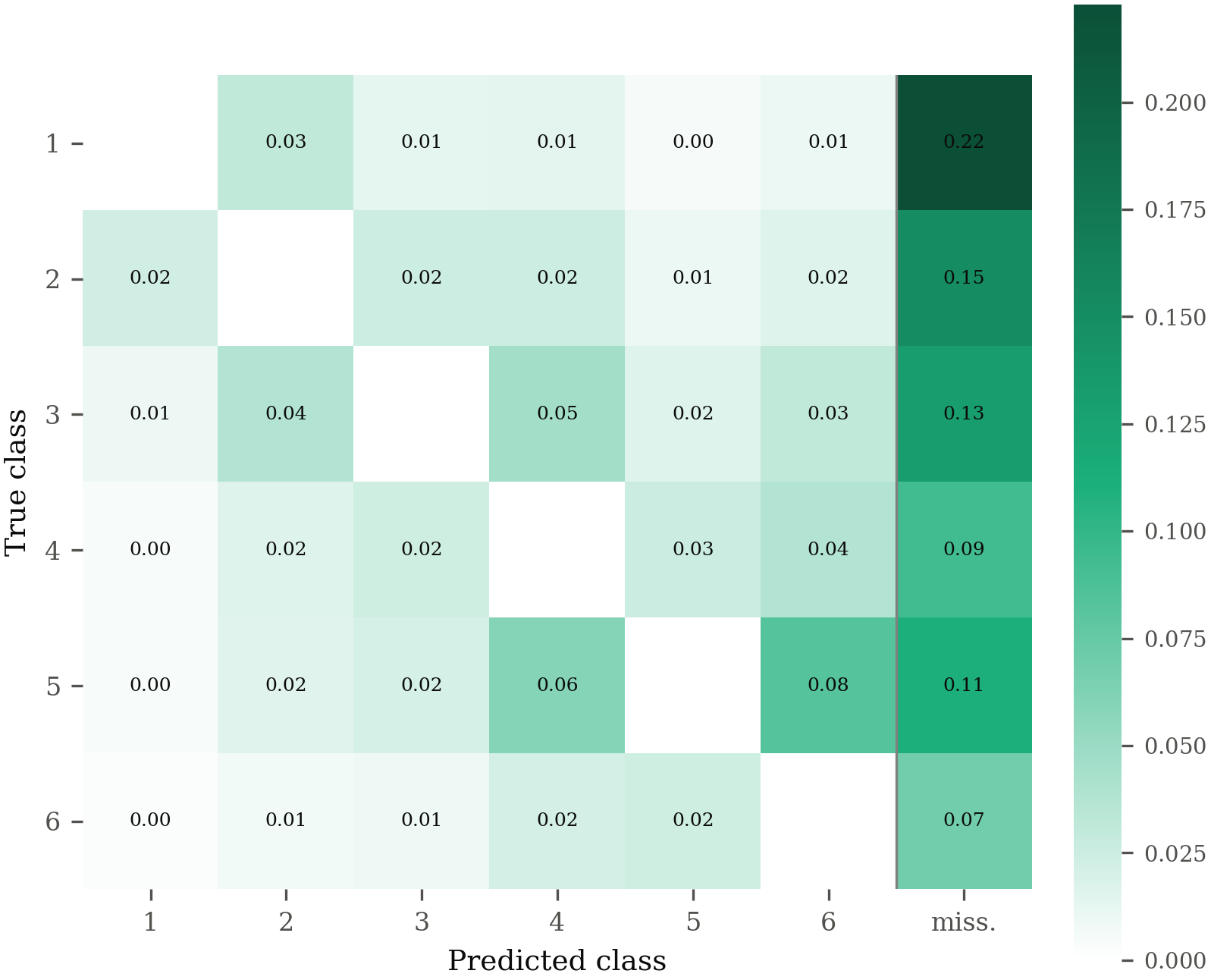}
							\caption{Exponent $r$}
						\end{subfigure}
						\hfill
						\begin{subfigure}{0.56\textwidth}
							\centering
							\includegraphics[width=\textwidth]{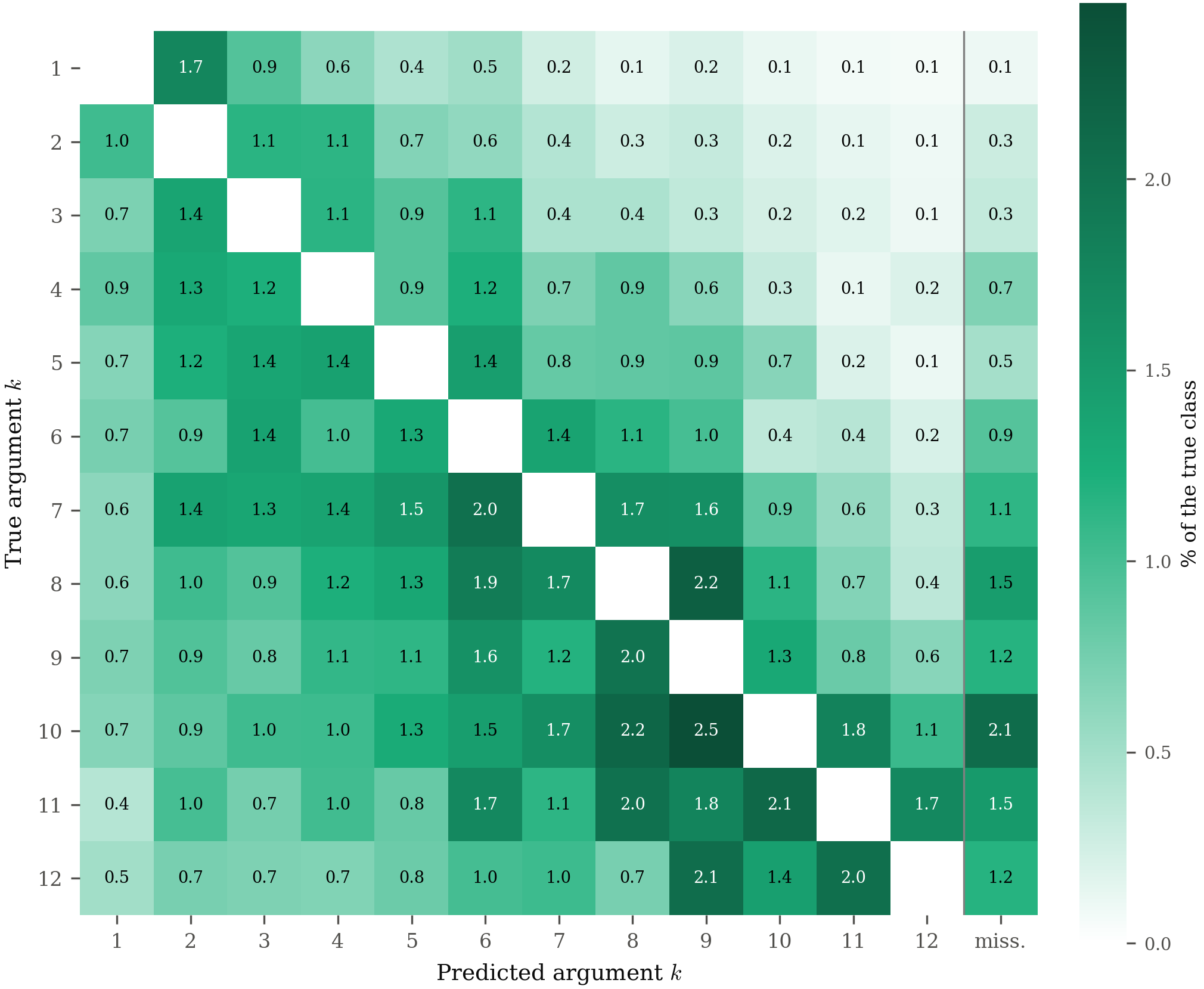}
							\caption{Argument $\delta$}
						\end{subfigure}
						\caption{Row-normalised confusion matrices of the predicted exponents $r$ and arguments $\delta$ in $\eta(\delta z)^r$ on the first $20{,}000$ formulas of the validation set. This is computed for greedy search on $\ell = 3$. The diagonal is masked to make the errors visible; the per-class accuracies range from $78\%$ to $94\%$ for $r$ and from $79\%$ to $93\%$ for $\delta$. Missing rows explain when matching was not possible. For example, for target $\eta(2z)^3\eta(5z)$ and predicted $\eta(2z)^3$, then the argument 5 will be ``missing''.}
						\label{fig:confusion}
					\end{figure}

					\paragraph{Structure of the errors.} Failed predictions are not random. Figure~\ref{fig:confusion} shows the confusion matrices for the exponents $r$ and the arguments $\delta$. We quote shares of the \emph{errors}, i.e.\ of the off-diagonal entries of each row, averaged over rows. For the exponents, $51\%$ of the errors are off by $\pm1$ and $78\%$ by at most $\pm2$, against $33\%$ and $60\%$ for errors spread uniformly over the other values. The errors are also biased upwards: the largest exponent $r=6$ acts as an attractor, receiving $39\%$ and $47\%$ of the errors made on $r=4$ and $r=5$. For the arguments, the localisation is weaker but present: $28\%$ of the errors are off by $\pm1$ and $48\%$ by at most $\pm2$, against $17\%$ and $32\%$ for uniform errors. Errors on small arguments mostly stay among small arguments ($68\%$ of the errors on $\delta\leq 6$ land on $\delta\leq6$, against $45\%$ for uniform errors), whereas large arguments are confused more broadly, presumably because they affect fewer of the first $L$ coefficients (see the discussion around~\eqref{eq:eta12}). We see no confusion pattern between $\delta$ and its multiples or divisors.
					
					The modularity constraints explain why the errors are correlated. Changing a single exponent $r_{i,\alpha}$ changes the weight of one summand only, which violates the equality of weights. Replacing a single argument $\delta_{i,\alpha}$ by $\delta_{i,\alpha}+t$ shifts $\sum_\alpha \delta_{i,\alpha}r_{i,\alpha}$ by $t\, r_{i,\alpha}$, which violates the mod-$24$ condition unless $24 \mid t\, r_{i,\alpha}$, a handful of cases in our ranges. Since almost all wrong predictions satisfy both constraints, isolated errors are essentially impossible: the network modifies several tokens in a coordinated way. In other words, it stays within the space of admissible formulas and errs in locating the target inside it.
					
					\paragraph{A worked example.} The following $\ell=2$ example from the validation set illustrates both what the network gets right and what it misses:
					\[
					\hspace{-.5cm}
					\begin{aligned}
						\textbf{Truth:}\;&
						\eta(z)^6 \eta(2 z)^2 \eta(7 z)^6 \eta({11} z)^4 + 8 \, \eta(4 z)^6 \eta(5 z)^6 \eta(6 z) \eta({12} z)^5\\[2pt]
						\textbf{Greedy:}\;&
						\texttt{PH}\cdot \eta(z)^2 \eta(2 z)^6 \eta(5 z)^5 \eta({11} z)^3 + \texttt{PH} \cdot \eta(2 z)^3 \eta(6 z)^2  \eta(7 z)^6 \eta({12} z)^5 \\[2pt]
						\textbf{Beam:}\;&
						\begin{cases}
							[1]\;\texttt{PH}\cdot \eta(z)^3  \eta(2 z)^4  \eta(5 z)^5  \eta(9 z)^4 + \texttt{PH}  \cdot \eta(3 z)^5  \eta(4 z)^3  \eta(7 z)^5  \eta({10} z) \,\quad (\log p = -1.83) \\
							[2]\;\texttt{PH} \cdot \eta(z)^2  \eta(2 z)^6  \eta(5 z)^5  \eta({11} z)^3 + \texttt{PH} \cdot \eta(2 z)^3  \eta(6 z)^2  \eta(7 z)^6  \eta({12} z)^5\,\quad (\log p = -1.93) \\
							[3]\;\texttt{PH}\cdot \eta(z)^6  \eta(2 z)^2  \eta(7 z)^6  \eta({11} z)^4 + \texttt{PH}\cdot\eta(4 z)^6  \eta(5 z)^6  \eta(6 z)  \eta({12} z)^5 \,\quad(\log p = -2.02)
						\end{cases}
					\end{aligned}
					\]
					The correct formula is the third beam candidate, with a log-probability close to those of the first two: the network hesitates between neighbouring formulas. The greedy prediction is instructive. All seven distinct arguments it uses appear in the true formula, and several factors are exactly right ($\eta(7z)^6$, $\eta(12z)^5$); the exponents of $\eta(z)$ and $\eta(2z)$ are swapped, and some factors are attached to the wrong summand. Both summands satisfy the mod-$24$ condition and have equal weights, as do those of the first beam candidate, but the weight is $8$ instead of $9$. The valuation at $i\infty$ of the first summand is also off: $3$ instead of $4$. This is precisely the information that is stripped from the input, which starts at the first non-zero coefficient. The candidates are thus close to the truth in the space of formulas, while their $q$-expansions are not close numerically: with the best coefficients $b_i$, the greedy skeleton reproduces at most $2$ of the $100$ input coefficients. Closeness here is structural, and exact verification of the candidates remains essential.
					
					\paragraph{Where the network struggles.}\label{sec:struggles} Three factors control the difficulty of a prediction, and each has a mathematical interpretation.
					
\begin{figure}[ht]
						\centering
						\begin{subfigure}{0.48\textwidth}
							\centering
							\includegraphics[width=\textwidth]{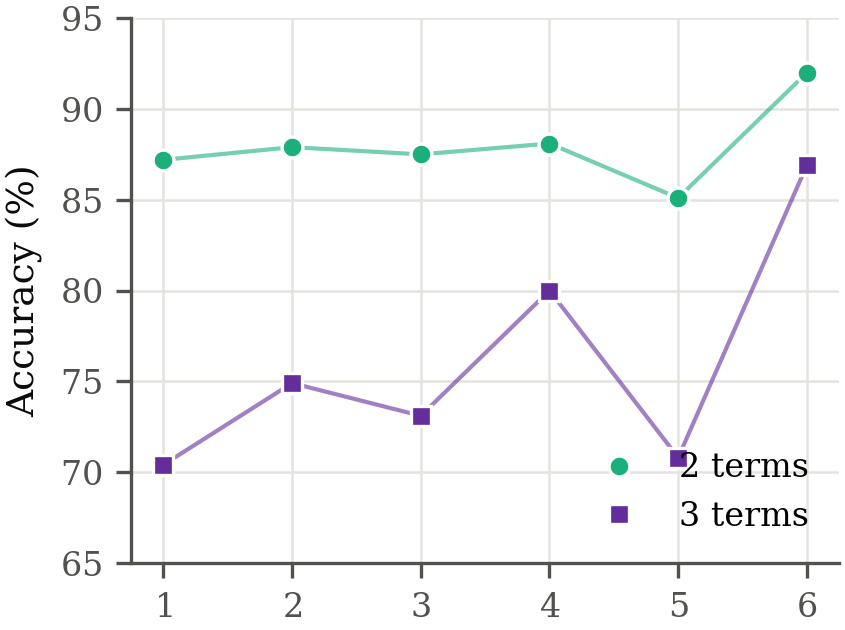}
							\caption{Accuracy of the exponent $r$ in $\eta(\delta z)^r$}
							\label{fig:eta_exponents}
						\end{subfigure}
						\hfill
						\begin{subfigure}{0.48\textwidth}
							\centering
							\includegraphics[width=\textwidth]{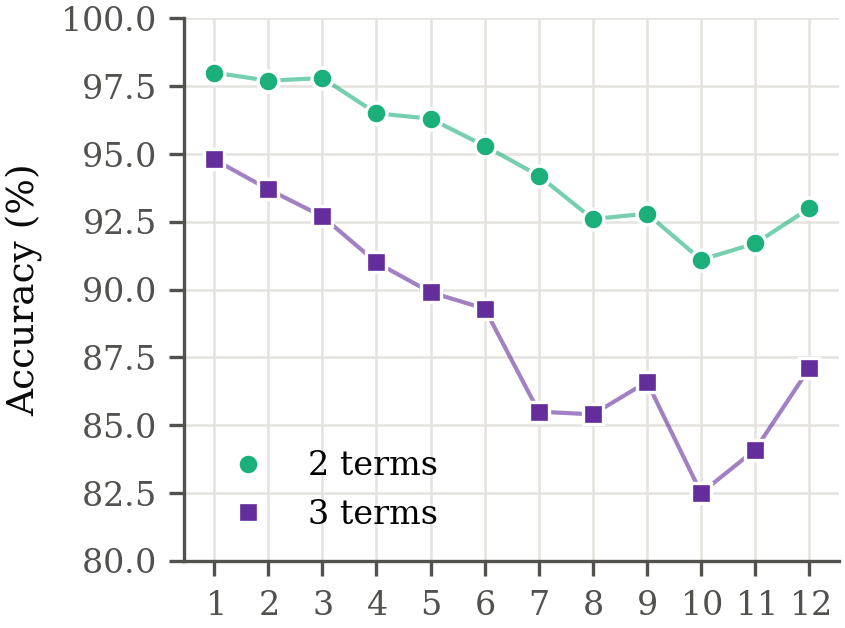}
							\caption{Accuracy of the argument $\delta$ in $\eta(\delta z)^r$}
							\label{fig:eta_q_pow_k_exponents}
						\end{subfigure}
						\caption{Accuracy of the greedy predictions for the exponents and arguments in $\eta(\delta z)^r$, on the first $20{,}000$ formulas of the validation set.}
						\label{fig:eta_comparison}
					\end{figure}

					\emph{Large arguments.} Accuracy decreases with the argument $\delta$ (Figure~\ref{fig:eta_comparison}). A factor $\eta(\delta z)$ with large $\delta$ contributes non-trivially only at powers of $q$ that are multiples of $\delta$ (up to a shift), so it leaves long stretches of unchanged coefficients in the $q$-expansion. With $L=100$ coefficients, such a factor leaves only a few traces from which its presence must be inferred. Consider the $q$-expansion of $\eta(12z)$:
					\begin{equation}
						\label{eq:eta12}
						\eta({12} z) = q^{1/2}\bigl[1,\, \underbrace{0,\ldots,0}_{11},\, -1,\, \underbrace{0,\ldots,0}_{11},\, -1,\, \underbrace{0,\ldots,0}_{23},\, \ldots\bigr],
					\end{equation}
					where only one in every twelve coefficients is non-zero. Multiplying by $\eta(12z)$ therefore modifies the $q$-expansion only at sparse positions. Compare $\eta(3 z)^4$ alone with $\eta(3 z)^4 \, \eta({12} z)$:
					\begin{align}
						\eta(3 z)^4 \;\rightarrow\;& [1, 0, 0, -4, 0, 0, 2, 0, 0, 8, 0, 0, \boldsymbol{-5}, 0, 0, \boldsymbol{-4}, 0, 0, \boldsymbol{-10}, 0, 0, \boldsymbol{8}, 0, 0, \ldots],\\
						\eta(3 z)^4 \, \eta({12} z) \;\rightarrow\;& [1, 0, 0, -4, 0, 0, 2, 0, 0, 8, 0, 0, \boldsymbol{-6}, 0, 0, \phantom{-}\boldsymbol{0}, 0, 0, \boldsymbol{-12}, 0, 0, \boldsymbol{0}, 0, 0, \ldots].
					\end{align}
					The two sequences agree on their first twelve coefficients and differ only at the positions in bold. This is the counterpart, for a truncated expansion, of the Sturm bound. The higher the level, the more coefficients are needed to determine a form, so a fixed number of coefficients separates similar formulas less well. The same mechanism explains why large arguments are confused more broadly than small ones in Figure~\ref{fig:confusion}, and why the bounds $\delta_{\max}=12$ and $L$ must be chosen together.
					
					\emph{Length of the formula.} As discussed above, errors accumulate along the sequence, which is the main reason for the gap between $\ell=2$ and $\ell=3$.
					
					\emph{Valuation at infinity.} Table~\ref{tab:results_by_vinf} breaks down the greedy exact-match rate by the valuation $v_\infty(f)$. For $\ell=2$ it decreases only mildly, from $77.5\%$ at $v_\infty=1$ to $71\%$ at $v_\infty=5$ and $6$; the value at $v_\infty=7$ rests on $12$ examples and is not statistically reliable. For $\ell=3$, the decrease is steeper ($65\%$ to $49\%$ for $v_\infty \leq 3$, and below $25\%$ beyond, on few examples). The valuation is however not an independent variable: in our ranges, a large $v_\infty(f) = \frac1{24}\sum_\alpha \delta_{1,\alpha}r_{1,\alpha}$ requires large arguments and exponents, which are the hardest tokens to predict, and the network does not see $v_\infty$ directly. The point to retain is a comparison with the basis approach of the previous section: there, the dimension of the problem grows by orders of magnitude with $v_\infty$, whereas the learned model's difficulty grows smoothly and is governed mainly by the length of the formula and the size of its arguments.
					
					\begin{table}[ht]
						\centering
						\begin{tabular}{c|cc|cc}
							& \multicolumn{2}{c|}{{$\ell=2$}}
							& \multicolumn{2}{c}{{$\ell=3$}} \\
							$v_\infty$
							& \textbf{Count}
							& \textbf{Skeleton match}
							& \textbf{Count}
							& \textbf{Skeleton match} \\
							\midrule
							1 & $1{,}705$ & $1{,}322\ (77.5\%)$ & $5{,}215$ & $3{,}378\,(64.8\%)$\\
							2 & $6{,}363$ & $4{,}846\ (76.2\%)$ & $8{,}864$ & $4{,}937\,(55.7\%)$\\
							3 & $7{,}198$ & $5{,}321\ (73.9\%)$ & $5{,}097$ & $2{,}511\,(49.3\%)$\\
							4 & $3{,}666$ & $2{,}654\ (72.4\%)$ & $755$ & $165\,(21.9\%)$\\
							5 & $917$     & $654\ (71.3\%)$     & $66$ & $16\,(24.2\%)$\\
							6 & $139$     & $98\ (70.5\%)$      & $3$ & $0\,(0\%)$\\
							7 & $12$      & $5\ (41.7\%)$       & $0$ & $0 \,(\emptyset)$\\
							\midrule
							\textbf{Total}
							& $20{,}000$
							& $14{,}900\, (74.5\%)$
							& $20{,}000$
							& $11{,}007 \,(55.0\%)$ \\
							\bottomrule
						\end{tabular}
						\caption{Number of correctly predicted skeletons by valuation $v_\infty$, for {$\ell=2$ and $\ell=3$}, with greedy decoding, on the standard test set.}
						\label{tab:results_by_vinf}
					\end{table}
					
					\subsection{Limitations and outlook}
					\label{sec:MLlimits}

					Several limitations should be kept in mind. First, the study is restricted to eta products with at most three summands, four factors and small arguments and exponents. Extending it to eta quotients and to wider ranges is a matter of data generation and computing resources rather than of principle, but the difficulty will grow with the length of the formulas. Second, we trained two different networks for $\ell = 2$ and $\ell = 3$. It would be interesting to see to what extent a network could distinguish between different $\ell$. Second, the network alone is not an exact solver. On skeletons it has never seen, greedy decoding recovers $60\%$ ($\ell=2$) and $37\%$ ($\ell=3$) of the formulas, and part of its performance on the training distribution comes from skeletons that occur in the training set with other coefficients. Beam search followed by exact verification raises these rates to 96.9\% and 80.3\% while almost never returning a wrong formula, but the remaining formulas, more numerous for $\ell=3$, are not found within a beam of width $100$. Our aim was not to compete with exact methods but to measure which structure is extracted from the coefficients, and the strict test set is the relevant measure of generalisation. Third, the admissibility of the predictions is a property of the decoder, learned from the training formulas, and it is not enforced at decoding time; constrained decoding, which discards inadmissible prefixes, would be a natural improvement. Fourth, the coefficient embedding discards the signs of the coefficients (Section~\ref{app:embedding}), so the network uses less information than the input contains; a sign-aware embedding is the simplest improvement of the architecture. Fifth, the network is given $L=100$ coefficients without the valuation $v_\infty$. For forms of high level, the Sturm bound exceeds $L$, so the input does not always determine the formula uniquely, and the exact-match rate is a lower bound on the rate of predictions consistent with the data. Supplying $v_\infty$, the signs or more coefficients would remove part of the ambiguity seen in the worked example above.
					
					Within these limits, the experiment supports a clear conclusion. Trained on coefficients alone, the network learns to generate formulas that satisfy Ligozat's criteria, and its encoder represents the weight and the valuation explicitly. On skeletons it has never seen, it recovers fine invariants, such as the set of arguments and the level, far more often than a retrieval of the training set, and its errors stay close to the truth: neighbouring exponents, shared arguments, correct relative valuations. Its output is best understood as a ranked list of structurally plausible candidates that can be checked exactly. On our test sets this check is decisive: among $100$ beam candidates, a candidate that reproduces the input is, up to $2$ exceptions in $80{,}000$ formulas, the true formula, so that beam search and verification recover 98.3\% ($\ell=2$) and 87.0\% ($\ell=3$) of the formulas, and 96.9\% and 80.3\% of those whose skeleton was never seen. This is the regime in which such models are most useful in mathematics: as generators of conjectural closed forms, combined with exact verification. It is also the regime relevant to the original motivation of this work, the $q$-series arising from affine Kac--Moody algebras~\cite{Capolongo:2024gkg}, which are close to, but not exactly, modular. There, the exact tools of Section~\ref{sec:etaprods} and of the previous section do not apply directly, while a learned model can still propose candidates.

					\appendix
					
					\section{Literature survey of related approaches}
					\label{sec:survey}

					{In this appendix, we list and summarize a few approaches for reconstructing modular forms from their Fourier coefficients.}
					
					\begin{itemize}
						\item The Sturm bound \cite{sturm1987} states that a modular form can be determined by a finite number of Fourier coefficients. We recall it in \Cref{thm:sturm}. Sturm's argument is a consequence of the valence formula~\eqref{eq:valence} and applies equally to congruences modulo a prime, and it underlies all exact computations with $q$-expansions.
						\item For \emph{prime coefficients} of eigenforms, the theory of newforms of Atkin and Lehner \cite{atkinlehner1970} shows that a newform is determined by its Hecke eigenvalues $a(p)$ for all but finitely many primes $p$ (strong multiplicity one), see Section~\ref{subsec:hecke}. Knowing the finitely many bad primes allows us to guess the level of the modular form i.e., $\Gamma$, and knowing the growth of Fourier coefficients allows us to determine $k$. From this, it is possible to work backwards and determine eigenforms. Computational methods to do this are already implemented in Pari/GP and a short tutorial can be found on the Github repository hosting the code for this project.
						\\[0.2cm] In fact, Ramakrishnan \cite{ramakrishnan1994} showed that it suffices to know $a(p)$ outside a set of primes of density less than $\frac18$, and this has since been refined further \cite{wong2022}. Effective versions of this problem ask for the smallest $x$ such that two distinct newforms of weight $k$ and level $N$ differ at some prime $p\le x$. Unconditional bounds polynomial in $kN$ follow from the Sturm bound and from the Rankin--Selberg method \cite{moreno1985, goldfeldhoffstein1993}. By assuming the generalised Riemann hypothesis (GRH), one obtains bounds polynomial in $\log(kN)$ \cite{murty1997, ghitza2011, chowghitza2015}. Duke and Kowalski \cite{dukekowalski2000} proved that small primes suffice for all but very few forms. One can also use Serre's Chebotarev density methods \cite{serre1981} to get similar results for primes at which $a(p)$ lies in a prescribed set, for instance $a(p)=0$. See \cite{iwaniec1997}.
						\item For forms of \emph{half-integral weight} the natural data are the coefficients $c(|D|)$ at fundamental discriminants $D$. By Waldspurger's theorem \cite{waldspurger1981}, made explicit by Kohnen and Zagier \cite{kohnenzagier1981}, for a form of weight $k+\frac12$ in Kohnen's plus space, $c(|D|)^2$ is proportional to the central value $L(F,\chi_D,k)$ of the twist of the Shimura lift $F$ of weight $2k$. Luo and Ramakrishnan \cite{luoramakrishnan1997} proved that a newform is determined by these twisted central values, so a form in Kohnen's plus space is determined, up to sign, by its fundamental coefficients. Saha extended the principle that fundamental coefficients determine the form to Siegel cusp forms of degree $2$ \cite{saha2013, saha2012}.
						\item For Hilbert modular forms, Sturm-type bounds are proved in \cite{babachakrabortypetridis2002}. For non-congruence subgroups Sturm-type bounds still hold, since the valence formula is valid for any finite-index subgroup, but the forms have unbounded denominators \cite{atkinswd1971, unboundeddenom} and there is no Hecke theory, so the arithmetic methods above do not apply. A further line of work is to use modular symbols \cite{manin1972} to give an explicit finite presentation of $S_k(\Gamma_0(N),\chi)$ on which the Hecke operators act, from which bases, eigenforms and their $q$-expansions are computed \cite{cremona1997, stein2007}. This is how the \texttt{LMFDB} \cite{lmfdb, bestetal2021} and \texttt{Pari/GP} \cite{pari} identify a newform from its first Hecke eigenvalues. 
						
					\end{itemize} 
					
					\section{Details of various proofs}
					\label{app:proofs}

					\subsection*{Proof of \Cref{prop:etatransf}}
					\label{prf:etatransf}
					\begin{proof}
						Part (1) follows immediately from \eqref{eq:dedeta}. For (2) and (3), we use the
						branch of the square root with $\arg\in(-\pi,\pi]$. We show that \eqref{eq:etamult}
						holds with
						\begin{equation}
							\label{eq:vetaexplicit}
							\vf(\gamma)=
							\begin{cases}
								\exp\Bigl(\pi\I\Bigl(\dfrac{a+d}{12c}-s(d,c)-\dfrac14\Bigr)\Bigr), & c>0,\\[2ex]
								\exp\Bigl(\dfrac{\pi\I b}{12}\Bigr), & c=0,\ d=1,\\[2ex]
								\exp\Bigl(-\pi\I\Bigl(\dfrac{b}{12}+\dfrac12\Bigr)\Bigr), & c=0,\ d=-1,\\[2ex]
								\I\,\vf(-\gamma), & c<0,
							\end{cases}
						\end{equation}
						where, for $c>0$ and $\gcd(c,d)=1$, $s(d,c)$ is the Dedekind sum
						\begin{equation}
							\label{eq:dedekindsum}
							s(d,c)=\sum_{r=1}^{c-1}\frac{r}{c}
							\Bigl(\frac{dr}{c}-\Bigl\lfloor\frac{dr}{c}\Bigr\rfloor-\frac12\Bigr).
						\end{equation}
						
						\emph{Case $c>0$.} Dedekind's functional equation
						\cite[Thm.~3.4]{apostol1990}, \cite{rademachergrosswald1972} states that
						\begin{equation}
							\eta(\gamma z)=\exp\Bigl(\pi\I\Bigl(\frac{a+d}{12c}-s(d,c)\Bigr)\Bigr)
							\bigl(-\I(cz+d)\bigr)^{1/2}\eta(z).
						\end{equation}
						Since $\arg(cz+d)\in(0,\pi)$, we have
						$(-\I(cz+d))^{1/2}=e^{-\pi\I/4}(cz+d)^{1/2}$. Absorbing the constant
						$e^{-\pi\I/4}$ into the multiplier gives the first line of \eqref{eq:vetaexplicit}.
						Part (2) is the case $\gamma=\begin{pmatrix}0&-1\\1&0\end{pmatrix}$, for which
						$a=d=0$, $c=1$ and $s(0,1)=0$.
						
						\emph{Case $c=0$.} Then $a=d=\pm1$. If $d=1$, then $\gamma z=z+b$ and the claim follows
						from (1). If $d=-1$, then $\gamma z=z-b$, so $\eta(\gamma z)=e^{-\pi\I b/12}\eta(z)$
						by (1). Since $(cz+d)^{1/2}=(-1)^{1/2}=\I$, we get
						$\vf(\gamma)=e^{-\pi\I b/12}/\I$, as claimed.
						
						\emph{Case $c<0$.} We have $\gamma z=(-\gamma)z$, and $-\gamma$ has lower left entry
						$-c>0$. Since $cz+d$ lies in the lower half plane,
						$(-cz-d)^{1/2}=\I\,(cz+d)^{1/2}$. The first case applied to $-\gamma$ therefore gives
						$\eta(\gamma z)=\vf(-\gamma)(-cz-d)^{1/2}\eta(z)=\I\,\vf(-\gamma)(cz+d)^{1/2}\eta(z)$.
						
						Finally, $\eta^{24}$ is a modular form of weight $12$ on $\slz$ with trivial
						character. Raising \eqref{eq:etamult} to the $24$th power thus gives
						$\vf(\gamma)^{24}=1$. An equivalent formula for $\vf$ in terms of Kronecker symbols
						can be found in \cite[Chapter~4]{knopp}.
					\end{proof}
					
					\subsection*{Proof of Proposition \ref{prop:etaelementary}}
					\label{sec:etaelementary}
					\begin{proof}
						Holomorphy and non-vanishing follow from \ref{any:eta}. Substituting
						\begin{equation}
							\eta(\delta z)=q^{\delta/24}\prod_{m\ge1}(1-q^{\delta m})
						\end{equation}
						into \eqref{eq:etaquo} and collecting the
						factors $(1-q^{n})$ with $\delta m=n$ gives \eqref{eq:etaproductexp}.
					\end{proof}

					\subsection*{Proof of Lemma \ref{lem:etacong}}
					\label{prf:etacong}
					\begin{proof} 
						Since $\delta\mid c$, the matrix $\gamma_\delta$ has integer entries and
						$\det\gamma_\delta=ad-bc=1$. Moreover
						\begin{equation}
							\gamma_\delta(\delta z)=\frac{a\delta z+\delta b}{(c/\delta)\delta z+d}
							=\delta\,\frac{az+b}{cz+d}=\delta\,\gamma z .
						\end{equation}
						Applying \eqref{eq:etamult} to $\gamma_\delta$ at the point $\delta z$ gives
						$\eta(\delta\gamma z)=\eta(\gamma_\delta(\delta z))
						=\vf(\gamma_\delta)\bigl(\tfrac{c}{\delta}\,\delta z+d\bigr)^{1/2}\eta(\delta z)
						=\vf(\gamma_\delta)(cz+d)^{1/2}\eta(\delta z)$.
						The cocycle relation for $\vf^{(\delta)}$ follows from this identity, since
						$\eta(\delta z)$ is not identically equal to zero. Finally, from \Cref{thm:ordcusps} below
						(with $N=\delta$, $r_\delta=1$), the order of $\eta(\delta z)$ at a cusp $a/c$ of
						$\Gamma_0(\delta)$, $c\mid\delta$, is
						\begin{equation}
							\ord_{a/c}\eta(\delta z)=\frac{\delta}{24}\cdot\frac{\gcd(c,\delta)^2}{\gcd(c,\delta/c)\,c\,\delta}
							=\frac{c}{24\gcd(c,\delta/c)}>0 ,
						\end{equation}
						so $\eta(\delta z)$ vanishes at every cusp of $\Gamma_0(\delta)$.
					\end{proof}

					\subsection*{Proof of \Cref{thm:ordcusps}}
					\label{prf:ordcusps}
					\begin{proof}
						This is due to Ligozat \cite[\S3]{Ligozat1975}. See also
						\cite[Thm.~1.65]{ono2003} and \cite{martin1996}. We sketch the computation.
						Let $\alpha=\begin{pmatrix} a&\beta\\ c&\epsilon\end{pmatrix}\in\slz$, so that $\alpha\infty=a/c$,
						and fix $\delta$. Let $g=\gcd(\delta a,c)=\gcd(\delta,c)$. Completing the
						primitive vector $(\delta a/g,\,c/g)^{\mathsf T}$ to a matrix $\alpha'\in\slz$ we get
						$\begin{pmatrix}\delta&0\\0&1\end{pmatrix}\alpha=\alpha'\begin{pmatrix} g&B\\0&D\end{pmatrix}$ with
						$gD=\delta$ and some $B\in\mathbb{Z}$. Hence, by \eqref{eq:etamult},
						$\eta(\delta\alpha z)$ equals $(cz+\epsilon)^{1/2}$ times a root of unity times
						a constant times $\eta\bigl((gz+B)/D\bigr)$, whose $q$-expansion starts with
						$q^{g/(24D)}=q^{g^2/(24\delta)}$. Multiplying over $\delta$ and multiplying by
						the width $w_N(c)$ from \eqref{eq:width} gives \eqref{eq:ordcusp}.
					\end{proof}
					
					\subsection*{Proof of \Cref{thm:Ligozatcrit}}
					\label{prf:Ligozatcrit}
					\begin{proof}
						This criterion goes back to Newman \cite{newman1957, newman1959} and
						Gordon--Hughes \cite{gordonhughes1993}, and in the form stated here, including
						the character, to Ligozat \cite{Ligozat1975}. See also \cite[Thm.~1.64]{ono2003}.
						For the transformation law \eqref{eq:etaquotransf} see \cite[Thm.~1.64]{ono2003} and \cite{Ligozat1975}. That $d\mapsto\chi_f(d)$ is a character modulo $N$ is
						part of \cite[Thm.~1.64]{ono2003}. The last assertion follows from
						\Cref{def:multiplier}, since $f$ is holomorphic on $\Hup$ by
						\Cref{prop:etaelementary}.
					\end{proof}
					
					\subsection*{Proof of \Cref{thm:halfintegral}}
					\label{prf:halfintegral}
					
					\begin{proof}
						See \cite{cohen2017modular} and \cite{kohler2011}.\footnote{This can also be verified numerically in a computer algebra program, such as \texttt{Pari/GP} \cite{pari}.}
					\end{proof}

					\subsection*{Proof of \Cref{thm:eisensteineta}}
					\label{prf:eisensteineta}
					\begin{proof}
						For (1) and (2), note that each listed eta quotient satisfies the Ligozat criteria of
						\Cref{thm:Ligozatcrit} with $N=2$, resp.\ $N=4$, with trivial character, and
						has non-negative order at all cusps by \eqref{eq:ordcusp}. As $E_4\in
						M_4(\slz)\subseteq M_4(\Gamma_0(2))$ and $E_6\in M_6(\Gamma_0(4))$, both sides of
						\eqref{eq:E4eta} and \eqref{eq:E6eta} lie in a common space $M_k(\Gamma_0(N))$, and
						by \Cref{thm:sturm} it suffices to compare the coefficients of $q^n$ for
						$n\le\lfloor k\psi(N)/12\rfloor$, i.e.\ $n\le1$ for \eqref{eq:E4eta} ($k=4$,
						$\psi(2)=3$) and $n\le3$ for \eqref{eq:E6eta} ($k=6$, $\psi(4)=6$). These identities can
						also be derived from $E_4=\frac12(\theta_2^8+\theta_3^8+\theta_4^8)$ and the
						expressions of the Jacobi theta functions as eta quotients.
						
						For (3), recall that $M_*(\slz)=\mathbb{C}[E_4,E_6]$ and that the monomials $E_4^{a}E_6^{b}$ with
						$4a+6b=k$ form a basis of $M_k(\slz)$ consisting of forms with rational
						coefficients \cite[Ch.~VII, Thm.~4]{serre1973}. If $f\in M_k(\slz)$ has
						rational coefficients, then the coordinates of $f$ in this basis are the unique
						solution of a linear system with rational coefficients, hence are rational.
						Expanding $E_4^aE_6^b$ by \eqref{eq:E4eta}--\eqref{eq:E6eta}, and using that
						products of eta quotients are eta quotients and products of holomorphic forms
						on $\Gamma_0(4)$ are holomorphic, proves the claim.
					\end{proof}

					\subsection*{Proof of \Cref{prop:productexp}}
					\label{prf:productexp}
					\begin{proof}
						We use induction on $n$. If $g\equiv\prod_{m<n}(1-q^m)^{c_m}\cdot(1+e_nq^n)\pmod{q^{n+1}}$,
						then $c_n=-e_n$ is forced, and $e_n$ is a polynomial with integer coefficients
						in $g_1,\dots,g_n,c_1,\dots,c_{n-1}$. If the $g_m$ are integers, so are the $c_m$,
						since $(1-q^m)^{-c}$ has integer coefficients for $c\in\mathbb{Z}$.
					\end{proof}
					
					\subsection*{Proof of \Cref{lem:logder}}
					\label{prf:logder}
					\begin{proof}
						The recursion is the coefficient of $q^K$ in $q\,g'=g\cdot(q\,g'/g)$. Next,
						$\log g=\sum_nc_n\log(1-q^n)=-\sum_nc_n\sum_{m\ge1}q^{nm}/m$, and the coefficient of
						$q^K$ is $-\sum_{n\mid K}c_n\frac nK$. The last formula is M\"obius inversion of
						$K\ell_K=-\sum_{n\mid K}nc_n$.
					\end{proof}
					
					\subsection*{Proof of \Cref{thm:characterisation}}
					\label{prf:characterisation}
					\begin{proof}
						If $f=\prod_\delta\eta(\delta z)^{r_\delta}$, then (i) and (iii) hold by
						\Cref{prop:etaelementary}, and by \eqref{eq:etaproductexp} and the uniqueness in
						\Cref{prop:productexp} we have $c_n=\sum_{\delta\mid n}r_\delta$. M\"obius inversion
						allows us to recover the $r_\delta$, giving (ii). Conversely, under (i)--(iii) the function
						$F=\prod_n\eta(n z)^{r_n}$ is an eta quotient with $h_F=h$ and with the same
						product exponents $c_n$ as $f$, hence $F=f$.
					\end{proof}
					
					\subsection*{Proof of \Cref{thm:sturm}}
					\label{prf:sturm}
					\begin{proof}
						For trivial character and integral $k$ this is Sturm's theorem
						\cite{sturm1987} and it follows from \eqref{eq:valence}, since all terms on the
						left are non-negative and $\ord_\infty f\ge B+1>k\psi(N)/12$. In general,
						$f^m$ with $m=2$ (integral weight) or $m=4$ (half-integral weight, using
						$j(\gamma,z)^4=(cz+d)^2$) lies in $M_{mk}(\Gamma_0(N))$ with trivial character and
						has $\ord_\infty(f^m)=m\ord_\infty(f)>mk\psi(N)/12$, so $f^m=0$. We assume $\chi$ quadratic or trivial only because this covers every character $\chi_f$ of an eta quotient by \Cref{thm:Ligozatcrit,thm:halfintegral}, and this is all this paper needs. The statement holds for any Dirichlet character $\chi$ modulo $N$, because the same argument applies with $m=\operatorname{ord}\chi$ in integral weight and $m=\operatorname{lcm}(4,\operatorname{ord}\chi)$ in half-integral weight, since then $f^m$ has trivial character. See also
						\cite{stein2007}.
					\end{proof}
					
					\subsection*{Proof of \Cref{thm:growthhol}}
					\label{prf:growthhol}
					\begin{proof}
						(1) The function $y^{k/2}|f(z)|$ is $\Gamma$-invariant and, $f$ being cuspidal, bounded on $\Hup$. Since $a(n)=\int_0^1f(x+\I y)e^{-2\pi\I n(x+\I y)}dx$ for every $y>0$, choosing $y=1/n$ gives $|a(n)|\le e^{2\pi}\sup(y^{k/2}|f|)\,n^{k/2}$ \cite{iwaniec1997, diamondshurman}.
						(2) This is the Rankin--Selberg method \cite{rankin1939, selberg1940}. Unfolding the Petersson product of $|f|^2y^k$ with a non-holomorphic Eisenstein series shows that $\sum_n|a(n)|^2n^{-s-k+1}$ has a simple pole at $s=1$ with residue proportional to $\langle f,f\rangle$, and a Tauberian argument gives the asymptotics. The argument only uses $|f|^2y^k$, so it applies to any real weight and unitary multiplier \cite{iwaniec1997}.
						(3) The Eisenstein subspace of $M_k(\Gamma_0(N),\chi)$ (integral $k$) has a basis of series $E_k^{\psi,\phi}(tz)$ whose $n$-th coefficients for $n\ge1$ are, up to a constant, the twisted divisor sums $\sigma_{k-1}^{\psi,\phi}(n/t)=\sum_{d\mid n/t}\psi(n/(td))\phi(d)d^{k-1}$ \cite[Ch.~4]{diamondshurman}. These satisfy $|\sigma^{\psi,\phi}_{k-1}(n)|\le\sigma_{k-1}(n)\le\zeta(k-1)n^{k-1}$ for $k>2$ (and $\ll n^{k-1+\varepsilon}$ in general), and along $n=p\,t$ with $p\equiv1$ modulo the conductors the dominant term $p^{k-1}$ cannot cancel, which gives $|a(n)|\gg n^{k-1}$ for infinitely many $n$ and $Q(E;X)\asymp X^{2k-1}$. By (1) the cusp part only contributes $O(n^{k/2})$, which is smaller since $k/2<k-1$ for $k>2$. For comparison, in half-integral weight the Eisenstein coefficients are, up to bounded factors, values $L(1-k+\frac12,\chi_D)$ of quadratic Dirichlet $L$-functions times divisor sums \cite{cohen2017modular}, which again have size $n^{k-1\pm\varepsilon}$.
					\end{proof}
					
					\subsection*{Proof of \Cref{thm:etagrowth}}
					\label{prf:etagrowth}
					\begin{proof}[Sketch of proof]
						(1) is \Cref{thm:growthhol}. For (2), let $f=q^{h_f}G(q)$ with $G(q)=\prod_\delta(q^\delta;q^\delta)_\infty^{r_\delta}$, and apply the circle method to $G$ \cite{hardyramanujan1918, rademacher1937, zuckerman1939}. Near a root of unity $q\to e^{2\pi\I a/c}$, $q=e^{2\pi\I a/c-t}$ with $t\to0^+$, the transformation law of each factor $\eta(\delta z)$, given in \Cref{prop:etatransf}, gives
						\begin{equation}
							\log|G(q)|=\frac{\pi^2}{6t}\Bigl(-\frac1{c^2}\sum_\delta\frac{\gcd(c,\delta)^2r_\delta}{\delta}\Bigr)+O(\log t^{-1})
							=\frac{4\pi^2}{t}\Bigl(-\frac{\nu_c(f)}{c^2}\Bigr)+O(\log t^{-1}).
						\end{equation}
						Thus the major arcs at denominators $c$ with $-\nu_c/c^2=\mu$ dominate. At $c=1$ one has $G(e^{-t})\sim(2\pi/t)^{k}\prod_\delta\delta^{-r_\delta/2}\exp(4\pi^2\mu/t)$, and the saddle point at $t\approx2\pi\sqrt{\mu/n}$ gives \eqref{eq:etaasymp}. The second form follows from $I_\nu(x)\sim e^x/\sqrt{2\pi x}$. The full convergent Rademacher-type expansion for eta quotients was worked out by Sussman for $k<0$ \cite{sussman2017} and an asymptotic expansion with explicit error terms by Chern for $k\ge0$ \cite{chern2019}, both under a technical hypothesis on the exponents $r_\delta$ (a lower bound on $\min_\delta\gcd(\delta,\ell)^2/\delta$ in terms of $\nu_\ell(f)$) which ensures that the remaining arcs are negligible. All examples below were checked numerically against \eqref{eq:etaasymp}. In their notation $\Delta_1=-k$, $\Delta_3(\ell)=-24\nu_\ell(f)$ and $\Delta_4(1)=\prod_\delta\delta^{-r_\delta/2}$.
					\end{proof}
					
					\subsection*{Proof of \Cref{prop:slowest}}
					\label{prf:slowest}
					\begin{proof}
						(1) $S_k(\Gamma_0(N),\chi)$ is spanned by the forms $g(tz)$ with $g$ a newform of level $M$, $tM\mid N$ \cite{atkinlehner1970}. By \Cref{thm:deligne} and \eqref{eq:heckemult} a newform has $|a_g(n)|\le d(n)\,n^{(k-1)/2}\ll n^{(k-1)/2+\varepsilon}$, hence so does every cusp form. The converse and the second statement are \Cref{thm:growthhol}(3). (2) is \Cref{thm:growthhol}(2) and (3). For (3) let $a(p)=2p^{(k-1)/2}\cos\theta_p$. By the Sato--Tate theorem \cite{blght2011} the proportion of primes with $|\cos\theta_p|\ge\frac12$ is $\frac2\pi\int_{|\cos\theta|\ge1/2}\sin^2\theta\,d\theta=\frac23-\frac{\sqrt3}{2\pi}$.
					\end{proof}
					
					\subsection*{Proof of \Cref{thm:deligne}}
					\label{prf:deligne}
					\begin{proof}
						For $k\ge2$ this is a  consequence of Deligne's proof of the
						Weil conjectures \cite{weil1, deligne1969}. For $k=1$ it is due to
						Deligne--Serre \cite{deligneserre1974}. 
					\end{proof}
					
					\subsection*{Proof of \Cref{prop:kmin}}
					\label{prf:kmin}
					\begin{proof}
						Taking logarithms, $1+2\log(|a(p)|/2)/\log p=k-x_p$ with
						$x_p=-2\log|\cos\theta_p|/\log p\ge0$, and $\lceil k-x_p\rceil=k-\lfloor x_p\rfloor$.
						Then $k_{\min}(p)<k$ iff $x_p\ge1$ iff $|\cos\theta_p|\le p^{-1/2}$.
					\end{proof}

					\section{Transformer architecture: technical details}
					\label{app:transformer_details}
					
					We give here the technical details of the encoder--decoder Transformer~\cite{vaswani2017attention} introduced in Section~\ref{sec:architecture}. The model has three stages: the coefficient embedding of Section~\ref{app:embedding}, which turns the input $q$-series coefficients into a sequence of $n_{\text{tokens}}$ vectors $\mathbf{x}_i\in\mathbb{R}^{d_{\text{model}}}$; an encoder, which turns this sequence into a memory $\mathbf{m}$ (Appendix~\ref{app:self_attention}); and a decoder, which generates the token sequence autoregressively, conditioned on $\mathbf{m}$ (Appendix~\ref{app:decoder_layer}). At each step, the decoder outputs a probability distribution over the vocabulary $\mathcal{V}$; the next token is selected according to one of the decoding strategies of Section~\ref{sec:decoding}, and generation stops when \texttt{END} is produced. The hyperparameters are listed in Tables~\ref{table:architectureTFmainexp} and~\ref{table:trainConfigTFmainexp}.

					\subsection{Encoding formulas as token sequences}
					\label{app:encoding}
					
					To apply a Transformer to the problem at hand, we encode each skeleton as a sequence of tokens drawn from the finite vocabulary
					\begin{equation}
						\mathcal{V} = \{\texttt{PAD}, \texttt{START}, \texttt{END}, \texttt{MUL}, \texttt{POW}, \texttt{ADD}, \texttt{COEFF}, \texttt{SHIFT}, \texttt{PH}\} \cup \mathcal{V}_{b} \cup \mathcal{V}_{s} \cup \mathcal{V}_{\eta} \cup \mathcal{V}_{r}\,,
					\end{equation}
					with $\mathcal{V}_{\eta} = \{\eta(z), \ldots, \eta(\delta_{\max} z)\}$, exponents $\mathcal{V}_r = [\![-r_{\max}, r_{\max}]\!]\setminus\{0\}$, coefficient values $\mathcal{V}_b = [\![1, b_{\max}]\!]$ and shifts $\mathcal{V}_s = [\![0, S_{\max}]\!]$, a shift $s$ standing for a prefactor $q^{s}$. The implementation supports eta quotients and shifts; in the experiments of Section~\ref{sec:MLresults}, only positive exponents occur and $S_{\max}=0$. Since the network predicts skeletons, every coefficient is replaced by \texttt{PH} and the tokens of $\mathcal{V}_b$ never occur as targets; \texttt{PAD} is only used to pad sequences of different lengths within a batch. With $\delta_{\max}=12$, $r_{\max}=6$, $b_{\max}=20$ and $S_{\max}=0$, this gives $|\mathcal{V}|=54$. The grammar is 
					\begin{align}
						\text{FORMULA} &\to \texttt{START}\ \text{SUMMAND}\ \texttt{ADD}\ \text{SUMMAND}\ \cdots\ \texttt{ADD}\ \text{SUMMAND}\ \texttt{END} \,, \\
						\text{SUMMAND} &\to \texttt{COEFF}\ \texttt{PH}\ \texttt{SHIFT}\ s\ \text{PRODUCT} \,, \\
						\text{PRODUCT} &\to \text{FACTOR}\ \texttt{MUL}\ \text{FACTOR}\ \cdots\ \texttt{MUL}\ \text{FACTOR} \,, \\
						\text{FACTOR} &\to \texttt{POW}\ \eta(\delta z)\ r \,.
					\end{align}
					The token \texttt{COEFF} announces a coefficient and \texttt{PH} replaces its value. In our experiments the four tokens \texttt{COEFF}, \texttt{PH}, \texttt{SHIFT}, $0$ are the same for every summand and could be omitted. We keep them because the implementation also supports explicit coefficients and shifts. Powers are thus written in prefix form, while \texttt{MUL} and \texttt{ADD} are written between their operands. For instance, the skeleton $\texttt{PH}\cdot\eta(z)^4\eta(5 z)^4 + \texttt{PH}\cdot\eta(2 z)^4\eta(10 z)^4$ of~\eqref{eq:formulaexample} is encoded as
					\begin{equation*}
						\hspace*{-.5cm}
						\begin{aligned}
							[&\texttt{START}, \texttt{COEFF}, \texttt{PH}, \texttt{SHIFT}, 0, \texttt{POW}, \eta(z), 4, \texttt{MUL}, \texttt{POW}, \eta(5 z), 4,\\
							&\texttt{ADD}, \texttt{COEFF}, \texttt{PH}, \texttt{SHIFT}, 0, \texttt{POW}, \eta(2 z), 4, \texttt{MUL}, \texttt{POW}, \eta(10 z), 4, \texttt{END}].
						\end{aligned}
					\end{equation*}
					
					Let us comment on the uniqueness of the token sequence representing a formula. Because addition and multiplication are commutative, a single eta-product formula admits several equivalent token-sequence representations: the summands can be permuted, and so can the factors within each product. To restore uniqueness, we adopt a canonical ordering at the dataset level: factors within each product are sorted by increasing  argument $\delta_{i,\alpha}$, and summands by increasing valuation $v_\infty(f_i)=\frac1{24}\sum_\alpha \delta_{i,\alpha} r_{i,\alpha}$. The generator only produces formulas whose summands have pairwise distinct valuations, so that this order is strict. Every formula in the training, validation, and test sets is presented to the network in this canonical form. At inference time, however, this canonical ordering is not enforced on the generated sequences: the network may produce non-canonical permutations of the same underlying formula. Detecting such duplicates is straightforward: one canonicalizes each generated sequence and compares, and discarding them would in principle improve the diversity of the candidates returned by beam search. We chose not to implement this filter, for two reasons. First, removing duplicates from a beam of width $m$ effectively reduces the number of distinct candidates, so maintaining a given target diversity would require running beam search with an inflated width and paying the corresponding computational cost. Second, we empirically observed that the network rarely produces equivalent permutations of the same formula within a single beam, presumably because the canonical ordering imposed during training acts as an implicit bias on the generation. In practice, we found that fewer than $5\%$ of generated formulas are duplicates for beam-width $m=50$. 
					
					\subsection{Self-attention mechanism}
					\label{app:self_attention}
					
					The encoder transforms the sequence $(\mathbf{x}_1,\ldots,\mathbf{x}_{n_{\text{tokens}}})$ produced by the embedding into a contextualized memory through a stack of $N_{\text{enc}}$ identical layers, each combining multi-head self-attention with a position-wise feed-forward network. At the input of each layer, every position is represented by a vector $x_i\in\mathbb{R}^{d_{\text{model}}}$; the role of self-attention is to update these representations so that each one incorporates information from the rest of the sequence.
					
					Consider first a single attention head. Every input vector $x_i$ is linearly projected into three distinct vectors: a \emph{query} $q_i = W_Q\, x_i$, a \emph{key} $k_i = W_K\, x_i$, and a \emph{value} $v_i = W_V\, x_i$, with learned projection matrices $W_Q, W_K, W_V \in \mathbb{R}^{d_k \times d_{\text{model}}}$, where $d_k$ is the dimension of the head, specified below. Intuitively, the query encodes what position $i$ is \emph{looking for} in the rest of the sequence, the key encodes what position $i$ \emph{offers} to the others, and the value carries the actual content to be aggregated once relevance has been established. The relevance between two positions $i$ and $j$ is then quantified by the inner product $q_i \cdot k_j$: a large value indicates that position $j$ contains information that is relevant for position $i$, and position $j$ then receives a large weight in the update of position $i$.
					
					Stacking the queries, keys and values of the $n$ positions of the sequence as rows ($n = n_{\text{tokens}}$ in the encoder) gives matrices $Q, K, V \in \mathbb{R}^{n \times d_k}$. The attention weights are computed as the scaled dot-product of queries and keys, normalised row-wise by a softmax, $\mathrm{softmax}(x)_j=e^{x_j}/\sum_{k}e^{x_k}$, so that the weights in each row are positive and sum to one. They are then used to take a weighted sum of the values~\cite{vaswani2017attention}, and used to take a weighted sum of the values:
					\begin{equation}
						\mathrm{Attention}(Q, K, V) = \mathrm{softmax}\!\left(\frac{QK^\top}{\sqrt{d_k}}\right) V \in \mathbb{R}^{n\times d_k}\,.
					\end{equation}
					The scaling factor $\sqrt{d_k}$ prevents the dot products from growing too large in magnitude, which would push the softmax into regions of vanishingly small gradients. In practice, this operation is performed in parallel across $h=n_{\text{head}}$ \emph{attention heads}, each with its own projection matrices and its own dimension $d_k = d_{\text{model}} / h$ ($=256/8=32$ here); their outputs are concatenated into an $n\times d_{\text{model}}$ matrix and linearly recombined by a learned matrix $W_O\in\mathbb{R}^{d_{\text{model}}\times d_{\text{model}}}$, allowing different heads to specialize in different relational patterns.
					
					Each sub-block is wrapped in a residual connection followed by layer normalisation~\cite{ba2016layer}. Writing $X\in\mathbb{R}^{n\times d_{\text{model}}}$ for the input of a layer,
					\begin{equation}
						X' = \mathrm{LayerNorm}\big(X + \mathrm{MultiHead}(X)\big), \qquad
						X'' = \mathrm{LayerNorm}\big(X' + \mathrm{FFN}(X')\big),
					\end{equation}
					where $\mathrm{FFN}(x) = W_2\,\mathrm{ReLU}(W_1 x + u_1) + u_2$ acts on each position independently, with $W_1\in\mathbb{R}^{d_{\text{ff}}\times d_{\text{model}}}$ and $d_{\text{ff}}=1024$; dropout is applied after each sub-block. Each layer applies two operations in turn. The first is the multi-head attention described above, and we write $\mathrm{MultiHead}(X)\in\mathbb{R}^{n\times d_{\text{model}}}$ for its output, i.e.\ the concatenated outputs of the $h$ heads multiplied by $W_O$. It is the only operation that mixes different positions. The second is a feed-forward network $\mathrm{FFN}$ with one hidden layer, which acts on each row $x$ of its input separately, $\mathrm{FFN}(x)=W_2\,\mathrm{ReLU}(W_1x+u_1)+u_2$, with learned vectors $u_1$, $u_2$ and $\mathrm{ReLU}(t)=\max(t,0)$ applied to each component, $W_1\in\mathbb{R}^{d_{\text{ff}}\times d_{\text{model}}}$, $W_2\in\mathbb{R}^{d_{\text{model}}\times d_{\text{ff}}}$ and $d_{\text{ff}}=1024$. These matrices are different from those of Section~\ref{app:embedding}. The output of each operation is added to its input, which is called a residual connection. The operation then only has to learn a correction to $X$, and this makes deep networks easier to train. The sum is finally normalised by $\mathrm{LayerNorm}$, which acts on each row $x$ by subtracting the mean $\mu(x)$ of its components and dividing by their standard deviation $\sigma(x)$, $\mathrm{LayerNorm}(x)=g\odot\frac{x-\mu(x)}{\sigma(x)}+c$, where $g,c\in\mathbb{R}^{d_{\text{model}}}$ are learned and $\odot$ is the componentwise product. In the formulas above, $X$ is the input of the layer, $X'$ the result after the attention step, and $X''$ the output of the layer, which is the input of the next one.
					
					Because every position attends to every other position, each output vector aggregates information from the entire input sequence: each token is represented not in isolation but in the context of all other tokens. After $N_{\text{enc}}$ such layers, the resulting sequence of vectors $\mathbf{m} \in \mathbb{R}^{n_{\text{tokens}} \times d_{\text{model}}}$ constitutes the memory passed to the decoder.
					
					\subsection{Decoder layer}
					\label{app:decoder_layer}
					
					At each decoding step, the partial output sequence $(y_1, \ldots, y_{t-1})$ produced so far is embedded, added to learned positional embeddings, and passed through a stack of $N_{\text{dec}}$ decoder layers. Each layer applies three sub-modules in turn:
					\begin{enumerate}
						\item a \emph{masked self-attention} block, in which each position attends only to earlier positions in the partial sequence: the scores of future positions are set to $-\infty$ before the softmax, so that their attention weights vanish, enforcing the autoregressive constraint that the prediction at step $t$ depends only on $y_{<t}$. This block models the internal coherence of the formula being generated;
						\item a \emph{cross-attention} block, in which the queries come from the decoder's current hidden states while the keys and values come from the encoder memory $\mathbf{m}$. This is the sole channel through which information about the input $q$-series enters the decoder. The mechanism is mathematically identical to self-attention, but applied to two different sources: queries from the decoder, keys and values from the encoder memory;
						\item a position-wise feed-forward network, which applies a nonlinear transformation independently at each position.
					\end{enumerate}
					As in the encoder, each sub-block is followed by a residual connection and layer normalisation. The final hidden state at the last position is projected by a linear layer $\mathbb{R}^{d_{\text{model}}}\to\mathbb{R}^{|\mathcal{V}|}$ followed by a softmax to yield a probability distribution over $\mathcal{V}$, from which the next token $y_t$ is selected according to the decoding strategy of Section~\ref{sec:decoding}.
					
					\subsection{Intuition for the cross-entropy loss}
					\label{app:cross_entropy}
					
					To build intuition for Eq.~\eqref{eq:losscrossentropy}, consider the cross-entropy contribution of a single position $t$. Suppose the ground-truth token at that position is $y_t = \eta(z)$, and the model --- given the correct prefix $y_{<t}$ and the memory $\mathbf{m}$ --- outputs a probability distribution over $\mathcal{V}$ that assigns probability $p(y_t = \eta(z) \mid \cdot)$ $= 0.7$ to the correct token. The loss contribution at this position is $-\log 0.7 \approx 0.36$. Had the model been more confident and assigned probability $0.99$, the contribution would have dropped to $-\log 0.99 \approx 0.01$; conversely, a probability of $0.01$ would have incurred a penalty of $-\log 0.01 \approx 4.6$. Cross-entropy thus penalizes each token by the negative log-probability the model assigned to the correct answer, with very low probabilities incurring disproportionately large losses --- an asymmetry that strongly pushes the model away from confident mistakes. Averaging this quantity over all $T$ positions yields Eq.~\eqref{eq:losscrossentropy}.
					
					\subsection{Data generation and training}
					\label{app:training}
					
					Each summand is generated by drawing $F_i\in[\![2,F_{\max}]\!]$ distinct arguments in $[\![1,\delta_{\max}]\!]$ and exponents in $[\![1,r_{\max}]\!]$; the exponent of one factor is then adjusted so that $\sum_\alpha\delta_{i,\alpha}r_{i,\alpha}\equiv0\pmod{24}$ and, for $i\geq2$, $\kappa_i=\kappa_1$, and draws for which this is impossible are rejected. A new summand is accepted only if its valuation exceeds that of the previous one. We set $b_1=1$ and draw $b_i\in[\![1,b_{\max}]\!]$ for $i\geq2$. The first $L=100$ coefficients, starting from the first non-zero one, are then computed exactly; formulas with fewer than $20$ non-zero coefficients among them are rejected. Duplicate formulas are removed, so that no formula appears in both the training and the validation set; the coefficient lists of the two sets are also distinct. The construction of the test sets is described in Appendix~\ref{app:evaluation}.
					
					The loss~\eqref{eq:losscrossentropy} is averaged over all non-padding tokens of a batch. We use AdamW~\cite{loshchilov2019decoupled} with $(\beta_1,\beta_2)=(0.9,0.98)$, $\epsilon=10^{-9}$ and weight decay $0.01$, gradient clipping at norm $5$, and no label smoothing. An epoch is one full pass over the $2{,}000{,}000$ training formulas, and the batch size is the number of (coefficients, skeleton) pairs used for each gradient update. Training runs in three consecutive phases of $1000$, $500$ and $100$ epochs. During the first $500$ epochs (the warmup), the learning rate increases linearly from $0$ to its peak value $10^{-4}$, which stabilises the beginning of training. It keeps this value until the end of the first phase, and is then lowered to $\approx2.6\times10^{-5}$ for the second phase and to $\approx1.3\times10^{-5}$ for the third (Figure~\ref{fig:training_curves}, right). The number of coefficients $L$ is counted from the first non-zero one.'' The values are those of the former caption, and they agree with the training logs.
					
					\subsection{Evaluation protocol, baselines and probes}
					\label{app:evaluation}
					
					\paragraph{Test sets.} For each $\ell$, we run the generator of Appendix~\ref{app:training} with the parameters of the training set and a new random seed, and generate $120{,}000$ formulas. We discard those whose formula (skeleton and coefficients $b_i$) or coefficient list occurs in the training or validation set. For $\ell=2$, this removes $52{,}347$ formulas, all of them because the formula itself is already known; for $\ell=3$, it removes $5{,}499$. Among the remaining ones, the skeleton occurs in the training or validation set for $35{,}305$ ($\ell=2$) and $41{,}160$ ($\ell=3$) formulas. The standard test set consists of the first $20{,}000$ remaining formulas; the strict test set of the first $20{,}000$ whose skeleton occurs in neither set. In the validation set, $51.6\%$ ($\ell=2$) and $35.7\%$ ($\ell=3$) of the first $20{,}000$ formulas have a skeleton that occurs in the training set; this is the origin of the split between seen and unseen skeletons quoted in Section~\ref{sec:MLresults}.
					
					\paragraph{Metrics.} All metrics compare skeletons as sets of eta products, so that the order of the summands and of the factors is irrelevant. A prediction that cannot be parsed into a formula counts as wrong for every metric. The confidence intervals are Wilson score intervals at $95\%$.
					
					\paragraph{Beam search and verification.} The beam search keeps the $m$ partial sequences of highest cumulative log-probability; a sequence that emits \texttt{END} leaves the beam and is stored, and the beam is refilled from the expansions of the remaining sequences. At the end, the stored sequences are ranked by log-probability, without length normalisation, and the first $m$ distinct ones are returned. The top-$k$ rates of Table~\ref{tab:results} are computed from the first $k$ candidates of a single beam of width $m=100$. For each candidate, we expand every summand exactly to the order needed, align the expansions on the smallest valuation, and solve the $100\times\ell$ linear system for the $b_i$ by least squares. The candidate is verified if the rounded solution has no vanishing entry and reproduces the $100$ coefficients exactly in integer arithmetic. The beam may return non-canonical sequences in which the same argument $\delta$ occurs twice in a product; such a sequence represents the same function as the product with the exponents merged. When the true skeleton is in the beam, its non-canonical rewritings are also verified, and they rank below it in all but a handful of cases. We count them neither as hits nor as distinct identities. In $0.1\%$ of cases, the first candidate is itself non-canonical.
					
					\paragraph{Uninformative inputs.} The prior of the decoder is measured with three kinds of inputs: the coefficient list of another formula of the same test set (each formula receives the list of a different one), lists whose coefficient at each position $n$ is taken from an independently chosen test formula, and the list $(1,0,0,\ldots)$.
					
					\paragraph{Nearest neighbour.} Each coefficient list is mapped to $\big(\operatorname{sign}(c_n)\log(1+|c_n|)\big)_{0\leq n<L}$, and we search exhaustively for the closest of the $2{,}000{,}000$ training lists in Euclidean distance. Dropping the signs, as the network does, gives slightly worse results.
					
					\paragraph{Linear probes.} A probe is a multinomial logistic regression on a standardised representation, trained with AdamW for $30$ epochs on $100{,}000$ formulas of the training set and evaluated on the strict test set. The memory $\mathbf{m}\in\mathbb{R}^{n_{\text{tokens}}\times d_{\text{model}}}$ is flattened. The untrained network has the architecture of Table~\ref{table:architectureTFmainexp} and random initial weights. The targets are the weight $\kappa$, the valuation $v_\infty(f)$, the relative valuations $v_\infty(f_i)-v_\infty(f_1)$, the level, the number of factors of the first summand, the number of distinct arguments, and, for each $\delta\in[\![1,12]\!]$, whether $\delta$ occurs among the arguments.

\providecommand{\bysame}{\leavevmode\hbox to3em{\hrulefill}\thinspace}
\providecommand{\MR}{\relax\ifhmode\unskip\space\fi MR }
\providecommand{\MRhref}[2]{%
  \href{http://www.ams.org/mathscinet-getitem?mr=#1}{#2}
}
\providecommand{\href}[2]{#2}

\end{document}